\documentclass{article}

\usepackage[T1]{fontenc}
\usepackage{lmodern}
\IfFileExists{babel.sty}{\usepackage[english]{babel}}{}
\usepackage{amsthm}
\usepackage{amsmath}
\usepackage{amssymb}

\usepackage{enumitem}
\usepackage{graphicx,xcolor}
\definecolor{refblue}{RGB}{22,69,110}
\usepackage[colorlinks,allcolors=refblue,bookmarksnumbered]{hyperref}
\makeatletter
\IfFileExists{indentfirst.sty}{\usepackage{indentfirst}}{%
  \let\@afterindentfalse\@afterindenttrue
  \@afterindenttrue}
\makeatother
\IfFileExists{ts1-lmr8.tfm}{}{}
\hypersetup{pdftitle={Two lower bounds on the average degree of edge-chromatic critical graphs},
  pdfauthor={Guantao Chen, Yuying Ma, Yimo Su, Shengze Wang}}
\makeatletter
\IfFileExists{ec-lmtt8.tfm}{}{%
  \input{t1lmr.fd}\input{t1lmtt.fd}\input{ot1lmr.fd}%
  \input{omllmm.fd}\input{omslmsy.fd}%
  \DeclareFontShape{T1}{lmr}{m}{n}{<-6.5>ec-lmr6<6.5-7.5>ec-lmr8<7.5-8.5>ec-lmr8<8.5-11>ec-lmr10<11-15>ec-lmr12<15->ec-lmr17}{}%
  \DeclareFontShape{T1}{lmr}{m}{it}{<->ec-lmri10}{}%
  \DeclareFontShape{T1}{lmr}{bx}{n}{<-11>ec-lmbx10<11->ec-lmbx12}{}%
  \DeclareFontShape{T1}{lmtt}{m}{n}{<->ec-lmtt10}{}%
  \DeclareFontShape{OT1}{lmr}{m}{n}{<-6.5>rm-lmr6<6.5-7.5>rm-lmr7<7.5-8.5>rm-lmr8<8.5-11>rm-lmr10<11->rm-lmr12}{}%
  \DeclareFontShape{OT1}{lmr}{bx}{n}{<->rm-lmbx10}{}%
  \DeclareFontShape{OML}{lmm}{m}{it}{<-6.5>lmmi6<6.5-7.5>lmmi7<7.5-8.5>lmmi8<8.5-11>lmmi10<11->lmmi12}{}%
  \DeclareFontShape{OMS}{lmsy}{m}{n}{<-6.5>lmsy6<6.5-7.5>lmsy7<7.5-8.5>lmsy8<8.5->lmsy10}{}%
}
\makeatother

\newtheorem{theorem}{Theorem}
\newtheorem{lemma}{Lemma}[section]
\newtheorem{proposition}[lemma]{Proposition}
\newtheorem{claim}[lemma]{Claim}
\hypersetup{bookmarksopen=true,bookmarksopenlevel=1}
\newcommand{\resultbookmark}[3][3]{%
  \pdfbookmark[#1]{#2 \thelemma\space #3}{result.\thelemma}}
\newtheorem{conjecture}{Conjecture}
\numberwithin{equation}{section}
\allowdisplaybreaks[2]

\title{Two lower bounds on the average degree\\of edge-chromatic critical graphs}
\date{\relax}
\author{
Guantao Chen\thanks{
Department of Mathematics and Statistics, Georgia State University, Atlanta, GA 30303.
Email addresses: \texttt{\{gchen, yma29, ysu12, swang85\}@gsu.edu}.}
\and
Yuying Ma\footnotemark[1]
\and
Yimo Su\footnotemark[1]
\and
Shengze Wang\footnotemark[1]
}

\begin{document}
\maketitle

\begin{abstract}
Let $G$ be a simple graph of order $n$ with maximum degree $\Delta$ and chromatic index $\chi'(G)$. We call $G$ \emph{edge-$\Delta$-critical} if $\chi'(G)=\Delta+1$ and $\chi'(H)\le\Delta$ for every proper subgraph $H$ of $G$. Vizing conjectured that every edge-$\Delta$-critical graph $G$ with $\Delta\ge3$ has average degree $\overline d(G)\ge\Delta-1+3/n$. We prove that $\overline d(G)>\Delta-11.5$ for all $\Delta$ and that $\overline d(G)>\Delta-5$ for all sufficiently large $\Delta$.

\vspace{0.3cm}
\end{abstract}

\section{Introduction}\label{sec:intro}

All graphs in this paper are finite and simple. Let $G$ be a graph of order $n$ with vertex set $V(G)$ and edge set $E(G)$. We denote the maximum degree, minimum degree and average degree of $G$ by $\Delta=\Delta(G)$, $\delta=\delta(G)$ and $\overline d(G)$, respectively. For $x\in V(G)$, let $N(x)$ be the set of neighbors of $x$ and let $d(x)=|N(x)|$. We write $x\sim y$ if $y\in N(x)$.

For a positive integer $k$, let $[k]=\{1,\ldots,k\}$. A \emph{proper $k$-edge-coloring} of $G$ is a mapping $\varphi:E(G)\to[k]$ that assigns distinct colors to adjacent edges. We denote the set of all such colorings by $\mathcal C^k(G)$. The \emph{chromatic index} $\chi'(G)$ is the minimum number of colors needed for a proper edge-coloring of $G$. By Vizing's theorem~\cite{V64}, $\chi'(G)$ is either $\Delta$ or $\Delta+1$. A graph $G$ is \emph{edge-$\Delta$-critical}, or simply \emph{$\Delta$-critical}, if $\chi'(G)=\Delta+1$ and $\chi'(H)\le\Delta$ for every proper subgraph $H$ of $G$.

In 1968, Vizing~\cite{V68} proposed the following conjecture.

\begin{conjecture}[Vizing's Average Degree Conjecture]
Let $G$ be a $\Delta$-critical graph of order $n$ with $\Delta\ge3$. Then
\[
    \overline d(G)\ge\Delta-1+\frac{3}{n}.
\]
\end{conjecture}

In terms of the number of edges, the conjecture states that $2|E(G)|\ge(\Delta-1)n+3$. It was verified for $\Delta=3,4,5$ and $6$ by Jakobsen~\cite{Jakobsen}, Fiorini and Wilson~\cite{FW}, Kayathri~\cite{Kayathri}, and Luo, Miao and Zhao~\cite{LMZ}, respectively. For $\Delta=7$, Cao, Luo, Miao and Zhao~\cite{CLMZ} proved that $\overline d(G)\ge6$. For $\Delta=8$, Miao and Sun~\cite{MS} proved that $\overline d(G)\ge13/2$.

For each fixed $0<c<1$, Chen, Folz and Shan~\cite[Corollary~12.1]{CFS} verified the conjecture for $\Delta$-critical graphs of sufficiently large order $n$ with $\Delta\ge n/(5-c)$.

For general $\Delta$, lower bounds on the average degree of $\Delta$-critical graphs were obtained by Fiorini~\cite{Fiorini}, Clark and Haile~\cite{ClarkHaile}, Haile~\cite{Haile}, Sanders and Zhao~\cite{SZ}, and Woodall~\cite{WoodallI,Woodall}.

Cao, Chen, Jiang, Liu and Lu~\cite{CCJLL} proved that
\[
    \overline d(G)\ge\min\left\{ \frac{2\sqrt{2}\Delta-3-\sqrt{2}}{2\sqrt{2}+1}, \frac{3\Delta}{4}-2\right\}.
\]
Cao and Chen~\cite{CC} showed that $\overline d(G)\ge3\Delta/4-8$. They also proved in~\cite{CCII} that $\overline d(G)\ge\Delta-o(\Delta)$ as $\Delta\to\infty$.

In this paper, we show that the term $o(\Delta)$ in the last bound can be replaced by an absolute constant. For $x\in V(G)$, let $p(x):=\Delta-d(x)$ be the \emph{deficiency} of $x$. Since
\[
    \sum_{x\in V(G)}p(x)=n\big(\Delta-\overline d(G)\big),
\]
Vizing's conjecture is equivalent to the assertion that the total deficiency of $G$ is at most $n-3$. Our first result bounds the total deficiency of an arbitrary set of vertices in terms of the number of vertices within distance two of the set. For $U\subseteq V(G)$ and an integer $i\ge0$, let $B_i(U)$ denote the set of vertices at distance at most $i$ from $U$.

\begin{theorem}\label{thm:uniform}%
\pdfbookmark[2]{Theorem \thetheorem\space The uniform bound}{result.main.\thetheorem}%
Let $G$ be a $\Delta$-critical graph and let $U$ be a nonempty subset of $V(G)$. Then
\[
    \sum_{x\in U}p(x)<\frac{23}{2}|B_2(U)|.
\]
In particular, we have $\overline d(G)>\Delta-11.5$.
\end{theorem}

We use the case $U=V(G)$ of Theorem~\ref{thm:uniform} to obtain the following stronger bound for large $\Delta$.

\begin{theorem}\label{thm:asym}%
\pdfbookmark[2]{Theorem \thetheorem\space Large maximum degree}{result.main.\thetheorem}%
If $G$ is a $\Delta$-critical graph and $\Delta$ is sufficiently large, then $\overline d(G)>\Delta-5.$
\end{theorem}

We briefly outline the proofs of our main results. By Vizing's Adjacency Lemma, each neighbor of a vertex $x$ has at least $p(x)+1$ neighbors of degree $\Delta$ other than $x$. Thus, vertices of large deficiency give rise to many walks of length two. The main difficulty is that walks starting at different vertices may share intermediate vertices or endvertices. We use edge-coloring and recoloring arguments to control these overlaps. We assign suitable weights to the walks and estimate their total contributions at intermediate vertices and endvertices separately.

In the proof of Theorem~\ref{thm:uniform}, we apply these estimates to walks that start in $U$. Since all such walks lie in $B_2(U)$, we obtain an upper bound on the total deficiency of $U$ in terms of $|B_2(U)|$. In the proof of Theorem~\ref{thm:asym}, we first apply Theorem~\ref{thm:uniform} with $U=V(G)$ to obtain $\sum_{x\in V(G)}p(x)=O(n)$. This ensures that a uniform error of $o(1)$ per unit of deficiency contributes only $o(n)$ in total. We then refine the counting arguments by distinguishing between vertices of bounded and unbounded deficiency.

The remainder of this paper is organized as follows. In Sections~\ref{sec:prelim} and~\ref{sec:lowsquare}, we introduce some notation and present several lemmas used in both proofs. In Section~\ref{sec:uswitch}, we prove Theorem~\ref{thm:uniform} using several counting lemmas, which are proved in Section~\ref{sec:ucount}. Similarly, in Section~\ref{as:local}, we prove Theorem~\ref{thm:asym} using counting estimates established in Sections~\ref{as:jointproof} and~\ref{as:failuresection}. In Appendices~\ref{sec:numbers} and~\ref{num:all}, we choose the weights and verify that they satisfy the required inequalities for Theorems~\ref{thm:uniform} and~\ref{thm:asym}, respectively.

\section{Preliminaries}\label{sec:prelim}

Throughout the remainder of this paper, let $G$ be a $\Delta$-critical graph of order $n$.  For $x\in V(G)$, let $s_x:=d(x)/\Delta$. Whenever $x$ is fixed, we write
\[
    m:=p(x)=\Delta-d(x), \qquad s:=s_x,\qquad k:=m+1.
\]
For a real number $b$, let $b_+:=\max\{b,0\}$. For a set $S$, let $\mathbf{1}_S$ denote its indicator function, that is, $\mathbf{1}_S(x)=1$ if $x\in S$ and $\mathbf{1}_S(x)=0$ otherwise.

\subsection{Edge-coloring tools}\label{sec:partition}

Fix an edge $xy$ and $\varphi\in\mathcal C^\Delta(G-xy)$. We call $xy$ the \emph{blank}. Write $\varphi(v)$ for the colors on the edges incident with $v$ and $M(v)=[\Delta]\setminus\varphi(v)$ for the colors missing at $v$. Put
\[
    A=M(x),\qquad B=M(y).
\]
A common missing color would color $xy$. Thus $p(x)+p(y)+2=|A|+|B|\le\Delta$, giving $d(x)+d(y)\ge\Delta+2$ and $\delta\ge2$.

The components of the spanning subgraph formed by two color classes are called \emph{chains}. They are paths, even cycles or isolated vertices. Interchanging the two colors on a chain is a \emph{Kempe change}. For $\lambda\in A$ and $\eta\in B$ the $(\lambda,\eta)$-chain from $x$ ends at $y$, since otherwise interchanging on this chain would free $\eta$ at both ends of $xy$.

A \emph{fan} at $y$ consists of distinct edges $yx_1,\ldots,yx_j$ with $x_1=x$ and $\varphi(yx_i)\in M(x_h)$ for some $h<i$ whenever $i>1$. We use the multifan lemma and Vizing's Adjacency Lemma~\cite{CC,V65}.

\begin{lemma}\label{lem:fan}%
\resultbookmark{Lemma}{Fans and adjacency}%
Let $yx_1,\ldots,yx_j$ be a fan at $y$. Then the sets $M(y),M(x_1),\ldots,M(x_j)$ are pairwise disjoint. Moreover, $y$ has at least $p(x)+1$ neighbors of degree $\Delta$ other than $x$.
\end{lemma}

For $w\in V(G)$ and $a\ge0$, Lemma~\ref{lem:fan} gives
\begin{equation}\label{eq:neigh}
    \sum_{t\sim w}(p(t)-a)_+\le \tfrac14(d(w)-1-a)_+^2.
\end{equation}
Indeed, if $M=\max_{t\sim w}p(t)>a$, at least $M+1$ neighbors of $w$ have degree $\Delta$. The sum is at most $(M-a)(d(w)-1-M)$, giving \eqref{eq:neigh} by AM--GM.

\medskip
\noindent\emph{Random colorings and sweeps.} Prescribe any realizable sets $A,B$ and choose the coloring uniformly among those realizing them. Call the $k$ colors of $A$ \emph{inside} and the rest \emph{outside}. Fix $\eta\in B$ and put
\[
    O=[\Delta]\setminus(A\cup\{\eta\}),\qquad |O|=d(x)-2.
\]
For $\lambda\in A$ and $\gamma\notin A$, a \emph{sweep} interchanges $\lambda,\gamma$ on every chain except the path from $x$, called the \emph{protected path}. It fixes the edges at $x$ and preserves $B$, since $y$ lies on the protected path or sees both colors. We also use sweeps with $x,y$ interchanged.

A sweep is an involution, so a fixed sequence preserves the uniform law. For choices depending on the coloring we fix the labels, count inverse images by reversing the sweeps, then sum over labels.

A \emph{move} to $v\sim x$ recolors $G-xy$ to give a coloring of $G-xv$. Its \emph{palette} includes the old and new colors of all changed edges, including $xv,xy$. It \emph{avoids} any set disjoint from the palette, so the same move works after interchanges within that set.

We assign each color either a \emph{destination} in $V\subseteq N(x)$ or a \emph{failure} in $Z\subseteq N(y)$ according to the table.
\[
\begin{array}{c|c|l}
\text{color }a&\text{edges of color }a\text{ at }x,y&\text{vertex recorded}\\ \hline
a\in A&yz&z\in Z\text{ (a mark)}\\
a\in B&xv&v\in V\text{ (a direct destination)}\\
a\notin A\cup B&xv,\ yz&v\in V\text{ or }z\in Z
\end{array}
\]

For $a\in B$ transfer $a$ from $xv$ to $xy$. In the last row record $v$ if a move allowed by the count exists, and $z$ otherwise. Include $a,\eta$ in the palette of each such move. Let $\mathcal M$ be the set of marks. Vertices are distinct within each set, though $V,Z$ may intersect. Thus
\begin{equation}\label{eq:partition}
    |V|+|Z|=\Delta,\qquad |\mathcal M|=k,\qquad 1\le |B|\le |V|\le d(x)-1.
\end{equation}

In the second proof we write $Z^+$ for the full set of failures when we count the marks separately. Write $\mathcal M_{xy}=\mathcal M$ and, for any fixed function $D$, put
\[
    \langle D\rangle_{xy}=\frac1k\,\mathbb E\sum_{z\in\mathcal M_{xy}}D(z).
\]

\medskip
\noindent\emph{Preparing the last edge of a walk.} For each $\delta$ missing at the end $t\ne x$ of a walk through $w$, we try to put an inside color $\lambda$ on $wt$ and make another inside color $\mu$ missing at $t$. If a move to $w$ avoids the test colors, success followed by the move gives a fan $wx,wt$ with $\mu$ missing at both $x$ and $t$, contrary to Lemma~\ref{lem:fan}.

Write $\gamma=\varphi(wt)$. In the table an asterisk denotes a free choice in $A\setminus\{\gamma,\delta\}$, with the free choices distinct. Perform the sweeps from left to right.
\begin{center}
\begin{tabular}{cccccl}
\hline
$\gamma\in A$ & $\delta\in A$ & $\lambda$ & $\mu$ &
maximum losses & sweeps\\ \hline
yes & yes & $\gamma$ & $\delta$ & 0 & none\\
yes & no  & $\gamma$ & $*$ & 1 & $(\delta,\mu)$\\
no  & yes & $\delta$ & $*$ & 2 & $(\gamma,\lambda),(\gamma,\mu)$\\
no  & no  & $*$ & $*$ & 3 & $(\delta,\lambda),(\gamma,\lambda),(\gamma,\mu)$\\
\hline
\end{tabular}
\end{center}
In the last row $t$ successively misses $\lambda,\gamma,\mu$, and the middle sweep puts $\lambda$ on $wt$. The third row starts with this sweep. A terminal missing both colors needs no change. For fixed labels a sweep can fail only at the other end of the protected path. Count a test at its first failure.

For the two middle rows together, fix $c\notin A$ and $A'\subseteq A$ of size at least two. Use both orders of $c,i$ for each $i\in A'$, choosing $*$ uniformly in $A'\setminus\{i\}$. Each $i$ thus has weight one as a free entry. On the protected $(c,i)$-path, the third row with $\delta=i$ can lose at the first sweep only if the other end misses $i$, and the second row with $\mu=i$ only if it misses $c$. These losses cost at most $|A'|$ in total. The last sweep in the third row costs at most another $|A'|$. The same bound $2|A'|$ applies to sublists.

\medskip
\noindent\emph{Common ends of two-colored paths.} For $\xi\notin A$ and $i\in A$ write $a_x(\xi,i)$ for the other end of the $(\xi,i)$-path from $x$ if it misses $\xi$, and $*$ otherwise. Say $\xi$ is \emph{linked} on $i,j$ if $a_x(\xi,i)=a_x(\xi,j)\ne *$. This common endpoint saves one loss when we sweep with $\xi$ twice.

For $D\subseteq A$ of size $d\ge2$, let $f_{\xi t}$ be the fraction of $i\in D$ with $a_x(\xi,i)=t$. Let $C_D$ be the expected number of linked outside colors for a uniform ordered pair of distinct members of $D$, with the coloring fixed. Counting pairs at each vertex $t$ gives
\begin{equation}\label{as:pairidentity}
    \sum_{\xi\notin A}\sum_t(f_{\xi t}^2-f_{\xi t}/d)=(1-1/d)C_D .
\end{equation}
If $D$ is a uniform $d$-subset independent of the coloring, then $\mathbb E C_D=\mathbb E C_A$.

\begin{lemma}\label{as:sweeps}%
\resultbookmark{Lemma}{Two successive sweeps}%
Fix $D\subseteq A$ of size $d\ge2$ and $\xi\notin A$. Choose distinct $i,j\in D$ uniformly in order. At a terminal $t\ne x$ missing $i$, sweep $\xi,i$ and then $\xi,j$, requiring $t$ to miss first $\xi$, then $j$. Count only the first loss. For fixed labels assume a lost endpoint has at most $H$ inverse images in the coloring just before either sweep, with $H$ the same function of that coloring in both cases, independent of $\xi,i,j$. Under the uniform law with $A,B$ prescribed, the expected number of losses for $\xi$ is at most
\[
    \mathbb E\left[H\left(1-\sum_t \frac{d f_{\xi t}(d f_{\xi t}-1)}{d(d-1)}\right)\right].
\]
Summed over $\xi\notin A$, the bound is $\mathbb E[H(\Delta-k-C_D)]$.
\end{lemma}
\begin{proof}
For fixed labels the coloring just before each sweep is uniform. Thus we may count both sets of inverse images in one coloring. A first loss requires $a_x(\xi,i)=*$. For a second loss $a_x(\xi,j)\ne *$ and $a_x(\xi,j)\ne a_x(\xi,i)$, since the surviving terminal lies off the protected $(\xi,i)$-path. Hence a linked pair gives no losses. In the two orders of an unlinked pair, each entry costs at most $H$, in the first position if its endpoint misses the inside color and in the second if it misses $\xi$. Average over the two orders and use \eqref{as:pairidentity}.
\end{proof}

A missing color at a failure often determines the ends of many protected paths.

\begin{lemma}\label{lem:free}%
\resultbookmark{Lemma}{Missing colors and endpoints}%
Let $a=\varphi(yz)$ and $F\subseteq[\Delta]\setminus\{a,\eta\}$. At a mark take $F=\varnothing$. Otherwise let $\varphi(xv)=a$ and suppose we cannot make $\eta$ missing at $z$ by at most two sweeps avoiding $F\cup\{a\}$ and using at most one inside color and one outside color besides $\eta$. Then $z$ sees $\eta$, and for every $\xi\in M(z)\setminus F$,
\[
    \xi\in O,\qquad a_x(\xi,i)=z \quad\text{for each } i\in A\setminus(F\cup\{a\}).
\]
For $k\ge3$, $\sum_{z\in\mathcal M}p(z)\le |O|$.
\end{lemma}
\begin{proof}
Making $\eta$ missing at $z$ suffices. If $a\notin A$, erase $xv$. In either case give $yz,xy$ the colors $\eta,a$. This colors $G$ at a mark and gives a move avoiding $F$ otherwise. Thus $z$ sees $\eta$.

If $z$ misses $i\in A\setminus(F\cup\{a\})$, sweeping $i,\eta$ suffices, since its protected path ends at $y$. Thus every $\xi\in M(z)\setminus F$ belongs to $O$. If $a_x(\xi,i)\ne z$, first sweep $\xi,i$ to make $i$ missing at $z$ and then proceed as above. Both sweeps fix $yz$ and avoid $F$. The resulting move uses at most one inside and three outside colors, including $a,\eta$ when $a\notin A$.

At a mark missing $\xi$, at least $k-1$ of the $k$ paths from $x$ for $\xi$ end there. For $k\ge3$ this is more than half, so distinct marks have disjoint missing sets contained in $O$.
\end{proof}

\subsection{Weighted walks}\label{sec:weighted}

For real functions on $V(G)$ use the usual inner product $\langle b,c\rangle=\sum_x b(x)c(x)$ and the associated norm. Let
\[
    (Tb)(y)=\frac1\Delta\sum_{x\sim y} b(x).
\]
Then $T$ is symmetric and $\|Tb\|\le\|b\|$ by Cauchy's inequality. If $b$ is supported on $U\subseteq V(G)$, then
\[
    \|Tb\|^2=\langle b,T^2b\rangle =\Delta^{-2}\sum_{x\in U}\sum_{y\sim x}\sum_{t\sim y}b(x)b(t),
\]
including returns $t=x$. For real functions $D,F$ put
\begin{equation}\label{eq:square}
    \mathcal E(D,F):=2\langle D,F\rangle-\|F\|^2 =\|D\|^2-\|D-F\|^2\le\|D\|^2.
\end{equation}
When $F$ counts weight received, the square counts ordered pairs with a common end. For example, if $N=B_2(U)$ and $b$ is supported on $U$,
\[
    |N|\ge\mathcal E(\mathbf1_N,cTb) =\sum_{x\in U}b(x)\big[2cs_x-c^2(T^2b)(x)\big].
\]
Thus bounding the walks from above bounds $|N|$ from below. We add the marks in both proofs by the identity
\[
    \mathcal E(D,F+K)=\mathcal E(D,F)+\mathcal E(D-F,K).
\]

\medskip
\noindent\emph{Weights from a root.} Give each vertex a nonnegative weight $\ell(x)$ and call $\mathcal X=\{x:\ell(x)>0\}$ the set of \emph{roots}. At $x\in\mathcal X$ let $0\le\pi_x\le\mathbf1_{N(x)}$ weight the destinations and let $Z_{xy}\subseteq N(y)$ be the random set of failures counted at $xy$. The two proofs use different choices of $\ell,\pi_x,Z_{xy}$. Put
\begin{equation}\label{eq:walkweights}
\begin{aligned}
 q_x&=\Delta^{-1}\sum_v\pi_x(v),&
 M_x(v)&=\Delta^{-1}\ell(x)\pi_x(v),\\
 J_x&=T^2(\ell(x)\mathbf1_{\{x\}}),&
 H_x(t)&=\Delta^{-2}\ell(x)\sum_{y\sim x}\Pr(t\in Z_{xy}).
\end{aligned}
\end{equation}
Thus $M_x$ measures the weight at the intermediate vertices, $H_x$ the weight at the failures, and $J_x$ the weight at the ends of all walks of length two from $x$. In particular,
\begin{equation}\label{eq:twowalks}
    \sum_v M_x(v)=\ell(x)q_x,\qquad \sum_{x\in\mathcal X} M_x\le T\ell,\qquad H_x\le J_x,\qquad \sum_{x\in\mathcal X}J_x=T^2\ell .
\end{equation}

For weights $\mu_x\ge0$ and $v_x>0$ we write
\[
    M_\mu=\sum_{x\in\mathcal X}\mu_x M_x,\qquad P'=\sum_{x\in\mathcal X}v_x H_x .
\]
By Cauchy's inequality and \eqref{eq:twowalks}, pointwise
\begin{equation}\label{eq:weightedM}
    M_\mu^2\le (T\ell)\sum_{x\in\mathcal X}\mu_x^2M_x .
\end{equation}
For $(P')^2$ we use the difference between the weights of two roots whose walks have the same end. In particular, if $v_t\ge2v_x$, the entire contribution of the pair can be assigned to $t$.

\begin{lemma}\label{lem:mixed}%
\resultbookmark{Lemma}{Walks with a common end}%
Let $v_x>0$ for $x\in\mathcal X$. If $[1-(v_t/v_x-1)_+^2]_+\le a_{xt}\le1$ for every ordered pair of roots, then pointwise
\[
    (P')^2 \le \sum_{x\in\mathcal X}v_x^2H_x \sum_{t\in\mathcal X}a_{xt}H_t .
\]
\end{lemma}
\begin{proof}
If $v_t\ge v_x$, then $a_{tx}=1$ and $(1-a_{xt})v_x^2\le(v_t-v_x)^2$. Hence $2v_xv_t\le a_{xt}v_x^2+a_{tx}v_t^2$ in either order. Multiply by $H_xH_t$ and sum over all ordered pairs.
\end{proof}

\section{Structural lemmas}\label{sec:lowsquare}

Two walks starting at $z$ may have the same first edge or different first edges. In Section~\ref{sec:twoends} we give a recoloring for each case. Together they bound the number of paths from a mark to vertices of small degree (Lemma~\ref{lem:fivepaths}), which in turn bounds the sum of squares at the marks (Lemma~\ref{lem:low}).

\subsection{Recoloring two paths}\label{sec:twoends}

Here other edges may be blank, since at an unmarked failure we may first erase $xv$. If we cannot fill $xy$ with a given set of colors while leaving all other blanks in place, any two colors in the set missing at $x,y$, respectively, are distinct and their chain joins $x$ to $y$. Otherwise a Kempe change would suffice. This also holds after moving the blank.

In both recolorings $x$ sees just one color $e$ of the set and $y$ misses $e$. Let $a$ be the color of $yz$ in the set. For any $p\ne e$ in the set there are two useful interchanges of $e,p$.
\begin{itemize}[nosep]
 \item A \emph{step} to $p$ interchanges them on the path from $x$ to $y$. It replaces $e$ by $p$, transposes $e,p$ on $yz$ and preserves every missing set away from $x,y$.
 \item A sweep interchanges them off the path. It fixes $e,a$ and transposes $e,p$ in all missing sets away from $x,y$.
\end{itemize}
We update the notation after every interchange.

\medskip
\noindent\emph{A common first edge.} The following argument is related to one of Cao, Luo, Miao and Zhao~\cite{CLMZ}.
\begin{lemma}\label{lem:twoends}%
\resultbookmark{Lemma}{A common initial segment}%
Let $x,y,z,w,t_1,t_2$ be distinct vertices. Let $xy$ be uncolored, and suppose that $yz,zw,wt_1,wt_2$ have colors in a set $K$ of at least seven colors. Suppose further that $x$ sees only one color $e$ of $K$, and $y$ misses $e$. If there exist disjoint two-element sets $T_i\subseteq K\cap M(t_i)$ for $i=1,2$, then we can color $xy$ using only colors in $K$, recoloring only edges initially colored in $K$ and leaving all other blanks in place.
\end{lemma}

\begin{center}
\setlength{\unitlength}{1pt}
\begin{picture}(264,70)
\linethickness{0.65pt}
\multiput(14,35)(7,0){8}{\rule{4pt}{.65pt}}
\put(70,35){\rule{56pt}{.65pt}}
\put(126,35){\rule{56pt}{.65pt}}
\put(182,35){\rotatebox{26.565}{\rule{53.67pt}{.65pt}}}
\put(182,35){\rotatebox{-26.565}{\rule{53.67pt}{.65pt}}}
\multiput(14,35)(56,0){4}{\makebox(0,0){$\bullet$}}
\put(230,59){\makebox(0,0){$\bullet$}}\put(230,11){\makebox(0,0){$\bullet$}}
\put(14,23){\makebox(0,0){$x$}}\put(70,23){\makebox(0,0){$y$}}
\put(126,23){\makebox(0,0){$z$}}\put(182,23){\makebox(0,0){$w$}}
\put(242,59){\makebox(0,0){$t_1$}}\put(242,11){\makebox(0,0){$t_2$}}
\put(42,46){\makebox(0,0){\small blank}}\put(98,46){\makebox(0,0){$a$}}
\put(154,46){\makebox(0,0){$b$}}\put(203,57){\makebox(0,0){$c$}}
\put(203,12){\makebox(0,0){$d$}}
\end{picture}
\end{center}
\begin{proof}
Suppose otherwise. Write $a,b,c,d$ for the current colors of $yz,zw,wt_1,wt_2$, respectively, and $T,U$ for the two missing pairs. We shall arrange, up to interchanging the terminals, that
\begin{equation}\label{eq:twowin}
    e=b\in T,\qquad \big[a=c\quad\text{or}\quad (a=d\text{ and }c\in U)\big].
\end{equation}
Indeed, give $xy,yz,zw,wt_1$ colors $a,e,a,b$, respectively, and in the second alternative give $wt_2$ color $c$.

\medskip
\noindent\emph{The initial coloring.} Sweeps act on $T,U$ by the transpositions $(e,p)$, which generate all permutations of $K$. Thus we may take $T=\{e,a\}$. Sweep with the current $c$, then with $a$. Since $t_1$ misses $e,a$ initially, $wt_1$ takes colors $e,a$ in turn. If necessary sweep with a member of $U\setminus\{a\}$ to make $e$ missing at $t_2$, then sweep with the current $d$. This fixes $wt_1$ and gives
\begin{equation}\label{eq:twostart}
    \{e,a\}=\{c,d\}.
\end{equation}

\medskip
\noindent\emph{Moving $e$ and $a$.} We now use only steps, so $T,U$ stay fixed. There are two ways to control what happens at $w$.

First, if $e\ne b$, we can exchange $b$ at $w$ with one of $e,a$. Step to $b$. If the path avoids $w$, step next to $a$. This second path must use $yz,zw$.

Second, some steps allow us to position $e,a$ without changing $b,c,d$. Put $N=K\setminus\{b,c,d\}$. Form a graph on $K$ by making $N$ a clique and joining $c$ to $T$ and $d$ to $U$. Steps along these edges fix $b,c,d$. For instance, a path through $w$ using $c$ and a member of $T$ would end at $t_1$. In any 2-connected subgraph containing $e,a$ we can place them at any two distinct vertices. Indeed, to move $a$ one edge, take $e$ to its other end avoiding $a$, then step to $a$. Repeat and finally position $e$.

\medskip
\noindent\emph{Two cases that give a coloring.} First suppose $b\in T$ and $c\in U$. We seek $e=c,a=d$, since a step to $b$ then gives \eqref{eq:twowin}. Under \eqref{eq:twostart} this uses at most the step between $c,d$. If $d\notin T$, the same conclusion holds without \eqref{eq:twostart}. Indeed $K\setminus\{b\}$ is 2-connected by the path through $c,d$ between the distinct members of $T\cap N,U\cap N$. If $e=b$, first step to $c$ unless \eqref{eq:twowin} already holds.

Next suppose $b\notin T\cup U$, $e\ne b$ and one of $d\in T,c\in U$ holds, say $d\in T$. Again $K\setminus\{b\}$ is 2-connected. Each of $c,d$ has two neighbors in $N$ or they are adjacent with distinct neighbors in $N$. Arrange $\{e,a\}=U$ when $c\notin U$ and $e=c,a=d$ otherwise. Force the exchange at $w$ described above. In the former situation the new $b$ is in $U$ and $d\in T$ is unchanged. In the latter, $b$ exchanges with $c$ or $d$. If $b,c$ exchange, the new $b$ belongs to $U$ but the new $c$ does not. Exchanging $b,d$ gives the symmetric outcome. Thus the preceding paragraph applies in each case, up to symmetry.

\medskip
\noindent\emph{The remaining case.} In \eqref{eq:twostart}, if $b$ belongs to a pair, say $T$, then $c\notin U$. If $b\notin T\cup U$, the preceding case and its symmetric version give $c\notin U$ and $d\notin T$. In this last case $c,d$ each have two neighbors in the clique $N$, so $K\setminus\{b\}$ is again 2-connected. We can then place $e,a$ at the two members of $T$ and force the exchange at $w$. In either event write $T=\{b,p\}$, $U\subseteq N$. We have either \eqref{eq:twostart} or, after the exchange, $e,a\in N$ or $e=b,a\in N\setminus\{p\}$.

Put $H=N\cup\{d\}$, a 2-connected subgraph. We claim that we can arrange $a=c,e\in H$. If $a=c$ this already holds. If $p=d$, we have \eqref{eq:twostart}, so use the edge $cd$. In the remaining positions $a\in H\setminus\{p\}$ or both $e,a\in H$. Bring $e$ into $H$ along $b,c,p$ if necessary, avoiding $a$. Arrange $e=p,a=q\in U$ and step to $c$, then to $q$. Visiting $w$ on the last step gives $c\in U$ with $d\notin T$, already excluded. Otherwise $a=c,e=q$.

Finally set $e=d$ if $p\ne d$, and $e\in U$ if $p=d$. Step to $b$. Avoiding $w$ gives \eqref{eq:twowin}. Visiting $w$ gives either $b\notin T\cup U$, $d\in T$, $e\ne b$, or $b\in U$, $d\in T$, $c\notin U$, both excluded above.
\end{proof}

\medskip
\noindent\emph{Changing the first edge of a row.} Fix $\varphi\in\mathcal C^\Delta(G-xy)$, $\eta\in B$ and $yz$ of color $a$. Group the walks $zwt$ by $w$, calling each group a row. Assume $x,y,z,w,t$ distinct. Write $\beta=\varphi(zw)$ and forbid a set $F$ disjoint from $\{a,\eta,\beta\}$. If $\beta\in A\cup\{\eta\}$ the row is already open, with palette $\{\beta\}$ or $\varnothing$, respectively. Otherwise an \emph{opening} gives $zw$ an inside color by interchanges off $x$ avoiding $F\cup\{a,\eta\}$ with at most two inside and three outside colors. Palettes may include unused colors.

\begin{samepage}
\begin{lemma}\label{lem:row}%
\resultbookmark{Lemma}{Opening a row}%
\leavevmode
\begin{enumerate}[label=\textup{(\roman*)}]
\item If the row is not already open, prepare $wt$ by the table in Section~\ref{sec:partition} avoiding $F\cup\{a,\eta,\beta\}$. On success sweep $(\beta,\mu)$ then $(\beta,\lambda)$, stopping at an opening or a loss as in Lemma~\ref{as:sweeps}. If the second sweep opens the row, then
\begin{equation}\label{as:opened}
    \varphi'(wt)=\beta,\quad \varphi'(zw)=\lambda,\quad t\text{ misses }\lambda \text{ and lies off the }(\beta,\lambda)\text{-path from }x.
\end{equation}
\item Suppose $|A\setminus(F\cup\{a\})|\ge5$. After an opening, allow further sweeps for two distinct terminals $t_1,t_2$, avoiding $F\cup\{a,\eta\}$ and fixing $zw$, with at most three inside and three outside colors per terminal. Suppose the two final edge colors and all four colors in disjoint pairs $T_i\subseteq M(t_i)$ belong to the union of the inside palettes and $\{a,\eta\}$. Then $z$ is unmarked and there is a move to $v$ with $\varphi(xv)=a$ avoiding $F$ and using at most eight inside and eleven outside colors.
\end{enumerate}
\end{lemma}
\end{samepage}
\begin{proof}
In (i) write $\gamma=\varphi(wt)$ and $\delta\in M(t)$ for the test colors. Only $\lambda,\mu$ inside and at most $\beta,\gamma,\delta$ outside are used. If the first further sweep leaves the row unopened and $t$ survives, then $t$ misses $\beta$ and the $\beta,\lambda$-path starts $t,w,z$. Unless it meets $x$, the second sweep interchanges it, giving \eqref{as:opened}.

In (ii) take $K$ to consist of $a,\eta$ and all inside colors in the three palettes. Pad to size seven from $A\setminus F$ if needed. If $a\notin A$, erase the $a$-edge $xv$, which can only add absences. Now $x$ sees only $\eta$ in $K$ and $y$ misses it. Lemma~\ref{lem:twoends} colors $xy$, impossible at a mark. Otherwise the move uses at most $2+2\cdot3$ inside colors and $2+3+2\cdot3$ outside colors, as claimed.
\end{proof}

\medskip
\noindent\emph{Paths through distinct neighbors.} For paths $zw_it_i$ through distinct neighbors of $z$ we use the following lemma, both at marks in Lemma~\ref{lem:fivepaths} and at failures in Lemma~\ref{lem:arms}.

\begin{lemma}\label{lem:forkcommon}%
\resultbookmark{Lemma}{Two paths through distinct neighbors}%
Let $xy$ be blank in a partial coloring $\varphi$. In a set $P$ of colors, $x$ sees only $e$ and $y$ misses only $e$. Suppose all five edges of $yzw_it_i$ $(i=1,2)$ have colors in $P$, where $x,y,z,w_1,w_2$ are distinct and $t_1,t_2$ lie outside this set. Assume the terminals $t_1,t_2$ miss at least four common colors of $P$, or that they miss at least three common colors of $P$ and see no common color of $P$. If $xy$ cannot be colored using $P$ with all other blanks left in place, then $t_1\ne t_2$, the colors of $w_1t_1,w_2t_2$ are distinct and $t_i$ sees the color of $w_jt_j$ for some $i\ne j$.
\end{lemma}
\begin{proof}
Assume $xy$ cannot be colored as required, but the conclusion fails. Thus $t_1=t_2$, $c_1=c_2$ or each terminal misses the last color of the other path, where
\[
    a=\varphi(yz),\quad b_i=\varphi(zw_i),\quad c_i=\varphi(w_it_i), \quad D=\{a,b_1,b_2\},\quad J=P\cap M(t_1)\cap M(t_2).
\]
Steps preserve the terminal missing sets and sweeps apply the same transposition to both. In particular $|J|\ge3$ persists, as does disjointness of the colors seen in $P$ when $|J|=3$.

\medskip
\noindent\textit{Choice of the initial colors.} Our first aim is to make both terminals miss the colors of $yz,zw_1,zw_2$, that is, $D\subseteq J$. If this fails, $J\setminus D\ne\varnothing$. If $e\in D\cap J$, then $e=b_i$ for some $i$. Step to $c_i$. The component from $t_i$ starts with $t_iw_iz$, so the path from $x$ to $y$ avoids $z$ and $c_i\ne a$. Now $e\notin J$. Whenever $e\notin J$, step to a color in $J\setminus D$. Either $e$ now belongs to $J\setminus D$ or one more edge $zw_i$ has color in $J$. These steps preserve the colors of $zw_i$ already in $J$ and both last edges, since both terminals miss one color of each step.

Thus we reach $e\in J\setminus D$ unless $D\subseteq J$ already. If $a\notin J$, interchange $e,a$ off the path joining $x$ to $y$. This puts $a$ in $J$ and preserves our assumption by a common transposition at the terminals. Restore $e\in J\setminus D$ if necessary. If $b_i\notin J$, step to $b_i$. If the path visits $z$, then $zw_i$ gets the old $e\in J$. Otherwise $e=b_i$ now, and a step to $a$ uses $yz,zw_i$, giving $zw_i$ the old $a\in J$. Neither step changes the last edges. Restoring $a\in J$ as needed, each round increases the number of edges $zw_i$ with color in $J$, giving $D\subseteq J$.

Next arrange $e=c_1$, relabeling if necessary. Suppose $e$ is not a last color. If $e=b_i$, step to $c_i$ as above. For $e\notin D$ and $|J|\ge4$, take $e$ into $J\setminus D$ if necessary, then step to $c_1$. For $e\notin D$ and $|J|=3$, we have $J=D$. Some $t_i$ misses $e$ and the other terminal misses $c_i$, since no color is seen at both. Step to $c_i$. In each case all five edges keep their colors.

Thus $e=c_1$ and both terminals miss $a,b_1,b_2$. In the following two cases $a,b_i,c_i$ refer to these colors.

\medskip
\noindent\textit{Case 1.} $c_1=c_2=f$. The terminals are distinct. Step to $b_1$, avoiding $z$ since the component from $t_1$ starts with $t_1w_1z$. The $b_1,b_2$-path joining $x$ to $y$ must now visit $z$. Otherwise we could choose either $b_i$ as $e$ without changing the five edges or the $a,f$-subgraph. Give $xy,yz$ colors $a,b_i$ and erase $zw_i$. Temporarily giving $w_it_i$ color $b_i$ forces an $a,f$-path from $z$ to $w_i$. Since $t_i$ misses $a$, restoring $f$ extends the path to $t_i$. For either choice of $i$ the only change in the $a,f$-subgraph is that $xy$ replaces $yz$. The path from $z$ cannot end at both $t_1$ and $t_2$.

On the $b_1,b_2$-path from $x$ to $y$, let $zw_i$ be the edge from $z$ towards $y$ and let $j\ne i$. Erase $zw_i$, interchange $b_1,b_2$ on the segment from $w_i$ to $y$, and give $xy$ color $b_2$. Now $z$ misses $b_i$, $w_i$ misses $b_j$, and both terminals miss $b_1,b_2$. The $b_i,f$-component of $z$ therefore contains at most one terminal. Interchange $b_i,f$ at a terminal outside it. If it is $t_i$, give $w_it_i$ color $b_j$ and fill $zw_i$ with $b_i$. Otherwise the $b_j,b_i$-path from $z$ is $zw_jt_j$, contradicting the forced linkage of $z$ and $w_i$.

\medskip
\noindent\textit{Case 2.} $c_1\ne c_2$, and either $t_1=t_2$ or $t_1,t_2$ miss $c_2,c_1$, respectively. Interchange $e,a$ off the path from $x$ to $y$, giving $w_1t_1$ color $a$. Step to $c_2$, then to $b_2$, avoiding $z$ on the second step since $t_2$ misses $b_2$. Interchange $e,a$ off the path from $x$ to $y$ again, giving $w_1t_1$ color $b_2$. Step to $b_1$, avoiding $z$ since $t_1$ misses $b_1$. Now $e=b_1$, the last colors are $b_2,c_2$ and $t_1$ misses $a,b_1$. If $t_1\ne t_2$, then $t_1$ also misses $c_2$ and $t_2$ misses $a,b_1,b_2$.

Give $xy$ color $a$, give $yz$ color $b_1$ and erase $zw_1$. Whenever $z,t_1$ both miss $h\in P$, the $h,b_2$-path from $z$ ends at $t_1$, provided $t_1$ still misses $b_1$ and $w_1t_1$ has color $b_2$. Indeed, temporarily giving $w_1t_1$ color $b_1$ forces the path from $z$ to $w_1$, and restoring $b_2$ extends it to $t_1$.

Apply this with $h=a$. Interchange $a,b_2$ then $a,b_1$ at $x$, avoiding respectively the path from $z$ to $t_1$ and the path from $z$ to $w_1$ forced by the blank. Now $\varphi(xy)=b_2$ and $x$ sees just $a,b_2$ in $P$. If $t_2$ lies outside the $a,c_2$-component of $z$, interchange $a,c_2$ at $t_2$ and give $w_1t_1$ color $b_1$. This frees $b_2$ at $t_2$ even if $t_1=t_2$. Interchange $a,b_2$ on $t_2w_2z$ and fill $zw_1$ with $b_2$.

Otherwise interchange $a,c_2$ on the path from $z$ to $t_2$. Now $z,t_1$ both miss $c_2$, also when $t_1=t_2$. The observation with $h=c_2$ gives a $c_2,b_2$-path joining $z$ to $t_1$. Thus interchanging $c_2,b_2$ at $x$ puts $c_2$ on $xy$. Interchange $c_2,b_1$ on $xyz$ and fill $zw_1$ with $b_1$.
\end{proof}

\subsection{Walks from marked vertices}\label{sec:marksum}

For the rest of this subsection suppose $\Delta\ge34$. We bound the overlap among the marks by counting paths $zwt$ from a mark $z$ to a vertex $t$ of degree less than $\Delta/3$. Fix $xy\in E(G)$ with $d(x)<\Delta/3$ and $\varphi\in\mathcal C^\Delta(G-xy)$, and let $z$ be a mark, so $\varphi(yz)\in A=M(x)$. Fix $\eta\in B=M(y)$ and put $P=A\cup\{\eta\}$.

\begin{lemma}\label{lem:fivepaths}%
\resultbookmark{Lemma}{At most five paths}%
At most five paths $zwt$ with $w,t\notin\{x,y,z\}$ have both colors in $P$ and $d(t)<\Delta/3$.
\end{lemma}

The edges $xy,yz$ and the distinct edges $zw_i$ form a short broom. Chen and Cao~\cite[Theorem~1.1]{ChenCao} proved that at most one color is missing at two vertices of a short broom, and none at three. We also use the last edges $w_it_i$. For seven distinct vertices this is a branch as in Qi, Ge and Feng~\cite{QGF}. For equal last colors their Lemma~2.10 gives $|(A\cup B)\cap M(t_1)\cap M(t_2)|\le4$. See also the kite lemma of Cao, Chen, Jing and Shan~\cite[Lemma~2.8]{CCJS}. Here four common missing colors in $P$ already exclude equal last colors.

\begin{proof}[Proof of Lemma~\ref{lem:fivepaths}]
Consider two distinct paths $zw_it_i$, $i=1,2$. We have $w_i\ne t_j$ for all $i,j$, since $d(w_i)+d(t_i)\ge\Delta+2$. We first show that
\begin{equation}\label{lem:lowfork}
    w_1\ne w_2,\quad t_1\ne t_2,\quad c_1\ne c_2,\qquad c_i\in\varphi(t_j)\ \text{for some }i\ne j,
\end{equation}
where $c_i=\varphi(w_it_i)$. If $w_1=w_2$, then $t_1\ne t_2$ and each terminal misses at least four colors of $P$. Choosing disjoint missing pairs contradicts Lemma~\ref{lem:twoends}. Otherwise, since $d(x)+d(t_1)+d(t_2)\le\Delta-1$,
\[
    |P\cap M(t_1)\cap M(t_2)|\ge |P|-d(t_1)-d(t_2)\ge3.
\]
Equality forces the colors of $P$ seen at the terminals to be disjoint. Lemma~\ref{lem:forkcommon} gives \eqref{lem:lowfork}.

Suppose six paths exist. Put $s_0=|P|$ and $J_i=P\cap M(t_i)$. For each pair $i,j$ charge $\lambda\in J_i\cap J_j$ to $i$ or $j$ if the $(c_i,\lambda)$- or $(c_j,\lambda)$-path, respectively, joins $t_i,t_j$. Choose one charge if both are possible. Since the terminals are distinct, each color is charged at most once at $i$.

If distinct $\lambda,\mu$ remain uncharged for the same pair, interchange $c_i,\lambda$ at $t_j$ and $c_j,\mu$ at $t_i$. The color pairs are disjoint. Each interchange avoids the opposite terminal, so both last edges keep their colors. If both colors are in $A$, then $x$ is isolated and $y$ sees both. Otherwise the path joining $x$ to $y$ is disjoint from the interchange. Thus $A,B$ stay fixed, $z$ remains a mark, and both paths still use $P$. Each terminal now misses the other's last color, contrary to \eqref{lem:lowfork}.

A color in $j$ sets contributes $\binom j2\ge3j-6$ to the pairwise intersections. Thus
\[
    3\sum_i|J_i|-6s_0\le\sum_{i<j}|J_i\cap J_j| \le\sum_i|J_i|+15.
\]
By integrality $\sum_i|J_i|\le3s_0+7$. Since $|J_i|\ge s_0-d(t_i)$ and $s_0=\Delta-d(x)+2$,
\[
    \sum_{i=1}^6 d(t_i)\ge3s_0-7\ge 3\Delta-3d(x)-1\ge2\Delta,
\]
contrary to $d(t_i)<\Delta/3$ for every $i$.
\end{proof}

\medskip
\noindent\emph{The sum of squares at the marks.} Let $U\subseteq V(G)$ and $\mathcal T=\{x\in U:d(x)<\Delta/3\}$. For every $x\in\mathcal T$ and $y\sim x$ take a uniform coloring at $xy$ with prescribed realizable $A,B$. Thus $|\mathcal M_{xy}|=f_x=\Delta-d(x)+1$. Put $g_0(r)=(1-3r)/(1-r)$. For a constant $c_0>0$ let
\[
    K_0(z)=c_0\sum_{x\in\mathcal T}\frac{g_0(s_x)}{d(x)} \sum_{y\sim x}\Pr(z\in\mathcal M_{xy}).
\]
This function is supported on $B_2(U)$. The total weight sent from $x$ is $c_0 f_xg_0(s_x)$, where
\[
    f_xg_0(s_x)=\Delta-3d(x)+g_0(s_x) =3(p(x)-2\Delta/3)+g_0(s_x).
\]
Thus the marks account for the excess of the deficiency over $2\Delta/3$. In the two proofs we take $c_0=1/2$ and $3/8$, respectively.

\begin{lemma}\label{lem:low}%
\resultbookmark{Lemma}{Two bounds for the marks}%
For $2/\Delta\le r<1/3$ put $a=r/(1-2r)$ and $h_0(r)=(1-6r)_+$. Let
\begin{align*}
 L(r)&=3-a-2a^3+\tfrac1{16}
                   +\tfrac98 h_0(r)^2+\frac{40}{\Delta},\\
 L_*(r)&=2(1-r)+\tfrac32 h_0(r).
\end{align*}
There is an absolute constant $C_0$ such that, for $\Lambda=L$ and $\Lambda=L_*+C_0/\sqrt\Delta$,
\[
    \|K_0\|^2\le c_0^2\sum_{x\in\mathcal T}f_x g_0(s_x)\Lambda(s_x).
\]
\end{lemma}

The two bounds differ only in how we count images of the last interchange.
\begin{proof}
Each product in $K_0(z)^2$ comes from two blanks $xy,tw$. We split it between $x$ and $t$, giving the larger share to the vertex of smaller degree. For $r=s_x$, $v=s_t$ put
\[
    \Omega(v)=\frac{v(1-2v)}{1-3v},\qquad \theta(r,v)=\frac{\Omega(v)^2}{\Omega(r)^2+\Omega(v)^2}, \qquad F(v)=\frac rv g_0(v)\theta(r,v).
\]
By symmetry the two shares have equal sums. In the share assigned to $x$, bound $\Pr(z\in\mathcal M_{tw})$ by $\mathbf1_{\{w\sim z\}}$. For $d=d(x)$ and $f=f_x$ it suffices to prove at each $xy$ that
\begin{equation}\label{eq:lowrow}
    \frac{1}{df}\mathbb E\sum_{z\in\mathcal M_{xy}} \sum_{w\sim z}\sum_{t\in\mathcal T\cap N(w)}2F(v) \le\Lambda(r).
\end{equation}
Indeed, multiply by $f c_0^2g_0(r)/d$ and sum over $x,y$, using $F(v)/d=g_0(v)\theta(r,v)/d(t)$. The terms with $t=x$ in \eqref{eq:lowrow} contribute at most $g_0(r)$ since $2F(r)=g_0(r)$ and there are at most $d$ choices of $w$.

\medskip
\noindent\emph{Counting the remaining triples.} As above, fix $\eta\in B$ and put $P=A\cup\{\eta\}$, $b=|O|=d-2$. For $t\ne x$ write $\alpha=\varphi(yz)$, $\beta=\varphi(zw)$, $\gamma=\varphi(wt)$. The type of $z,w,t$ is $(\mathbf1_{\beta\in P},\mathbf1_{\gamma\in P})$. We have $w\ne x$ by the degree sum at $wt$ and $z\ne t$ by Lemma~\ref{lem:fan}. If $w=y$ then $\gamma\notin P$ since $t$ cannot be a mark. For fixed $t$ let $N_{ij}$ count triples of type $(i,j)$ in expectation. By Lemma~\ref{lem:fivepaths},
\begin{equation}\label{eq:low11}
    \sum_{t\ne x} N_{11}\le5f .
\end{equation}
All sums over $t$ below are over $\mathcal T\setminus\{x\}$.

We reduce the other three types to $(1,1)$ and to endpoints of protected paths. For $\xi\in O$ let $p_{\xi t}$ count the $i\in A$ for which the $(\xi,i)$-path from $x$ ends at $t$ missing $i$. Put $C_t=\mathbb E\sum_{\xi\in O}p_{\xi t}$. Among triples of type $(0,1)$ count in expectation those with $\gamma\ne\alpha$ by $J_t$, and those with $\gamma\ne\alpha$ and $\beta$ missing at $t$ by $I_t$.

Put $\tau=1/(\Delta h)$, where $h=1-r-v$, and write
\[
    U_0=1+v/h,\quad V_0=1+r/h,\quad W=b\tau,\quad H=1+\tau .
\]
Thus $U_0,V_0\le2$, $1+W=V_0-2\tau$ and $f\tau=U_0+\tau$. We claim that
\begin{align}
 N_{10}+N_{00}&\le W(N_{11}+N_{01})+f\tau C_t,
                  \label{eq:low10}\\
 (1+W)N_{01}&\le H V_0 J_t,\label{eq:low01}\\
 J_t&\le U_0 I_t+W N_{11}+(v/h)C_t.\label{eq:lowJ}
\end{align}
All interchanges are at $t$. For $\xi\in O$ and $i\in A$ an interchange avoiding $x$ preserves $A,B$, since $y$ sees both colors or lies on the path through $x$. We count inverse images under the uniform law.

For \eqref{eq:low10} interchange $\gamma\in O$ with a color $i\in A\cap M(t)$ other than $\alpha,\beta$. Since $t$ sees $\gamma\notin A$, it misses at least $f-d(t)+1$ colors of $A$. After the exclusions at least $f-d(t)-1=\Delta h$ choices remain. Reject paths through $x$. Each rejected pair counted by $C_t$ determines $w$ and allows at most $f$ marks. Each remaining choice preserves $\beta$ and $yz$. An image allows at most $b$ inverses, one for each old $\gamma$. In particular, restricting to $\beta\in P$ gives $N_{10}\le WN_{11}+f\tau C_t$.

For \eqref{eq:low01} take a triple of type $(0,1)$ with $\gamma=\alpha$. If $t$ sees $\eta$, interchange it with any of at least $f-d(t)+1$ colors in $A\cap M(t)$. This avoids the path from $x$ to $y$ and has at most $d(t)-1$ inverses. Thus the expected count with $\gamma=\alpha$ is at most $1+(d(t)-1)/(f-d(t)+1)\le U_0$ times the count with $\eta$ also missing at $t$. In this part interchange $\alpha,\eta$ at $t$, fixing $yz$ on the path from $x$ to $y$. Then interchange $\eta$ with any $i\in(A\cap M(t))\setminus\{\alpha\}$, in at least $f-d(t)$ ways. The image is counted in $J_t$ and $i$ determines the inverse of both steps. Hence $N_{01}\le(1+U_0\tau)J_t$ and \eqref{eq:low01} follows from $(V_0-2\tau)(1+2\tau)\le H V_0$.

For \eqref{eq:lowJ} start with the triples counted by $J_t-I_t$. Interchange $\beta$ with $i\in(A\cap M(t))\setminus\{\alpha\}$, in at least $\Delta h$ ways before rejecting paths through $x$. Each rejected pair allows at most $d(t)$ choices of $w$, which determines $z$ by $\beta$. If $zw$ changes, the image has type $(1,1)$ with at most $b$ inverses. Otherwise it contributes to $I_t$ with at most $d(t)$ inverses. Use $U_0=1+v/h$.

Now $\tau\le1/d$, so $HW\le r/h$ and $f\tau\le HU_0$. Put $\epsilon=U_0-V_0=(v-r)/h$. Adding the four types gives
\begin{equation}\label{eq:lowsum}
    \sum_{i,j}N_{ij}\le V_0^2 N_{11} +H\big[U_0V_0 I_t+(U_0V_0+\epsilon) C_t\big].
\end{equation}
Here $U_0+(v/h)V_0=U_0V_0+\epsilon$.

To estimate $I_t$, interchange $\beta,\gamma$ on the path starting with $twz$ unless its other end is $x$ or $y$. An internal visit to either vertex preserves its missing colors. Also $yz$ keeps its color, since $\beta\notin P$ and $\gamma\ne\alpha$. Let $E_t$ be the expected number of exceptions.

If $\gamma\in A$, the only possible exceptional end is $x$. Indeed, if $\beta\in B$ the path joining $x$ to $y$ is disjoint from the path with end $t$, and otherwise $y$ sees both colors. The exceptional path from $x$ ends at $t$ missing $\beta$, so this pair of colors contributes to none of the $C_t$. If $\gamma=\eta$, then $x$ sees both colors, so the only possible exceptional end is $y$. Each exceptional path determines the triple. All other interchanges give distinct images of type $(1,0)$, with the inverse specified by the two edge colors. Thus
\begin{equation}\label{eq:lowI}
    I_t\le E_t+N_{10}\le E_t+W N_{11}+f\tau C_t, \qquad \sum_t(C_t+E_t)\le b(f+1).
\end{equation}

\medskip
\noindent\emph{The weights.} All three coefficients in \eqref{eq:lowsum}, apart from $H$, are at most $(1+|\epsilon|)U_0V_0$, since $V_0^2=U_0V_0-\epsilon V_0$. This explains the choice of $\theta$. It gives
\begin{equation}\label{eq:lowweights}
    2FU_0V_0=(1-a^2)(1-\epsilon^2)T_0,\qquad T_0=\frac{2\Omega(r)\Omega(v)}{\Omega(r)^2+\Omega(v)^2}.
\end{equation}
We claim $(1+|\epsilon|)T_0\le c:=1+1/48$. Put $p=1/r-3$ and $q=1/v-3$. Then
\[
    \frac{|\Omega(v)-\Omega(r)|}{\sqrt{\Omega(v)\Omega(r)}} =\frac{|v-r|}{\sqrt{(1-2r)(1-2v)}}\, \frac{pq+p+q+3}{\sqrt{pq}} \ge 5|\epsilon|.
\]
Indeed the first denominator is at most $h$, and $pq+3\ge2\sqrt{3pq}$ and $p+q\ge2\sqrt{pq}$. Thus $T_0^{-1}\ge1+12\epsilon^2$. The claim follows from $|\epsilon|\le12\epsilon^2+1/48$.

\medskip
\noindent\emph{The uniform bound.} Substitute \eqref{eq:lowI} in \eqref{eq:lowsum}. Since
\[
    HW\le r/h=a(1+\epsilon),\qquad f\tau=U_0+\tau=(1+a)(1+\epsilon)+\tau ,
\]
the coefficients of $N_{11}$ and $C_t$, divided by $U_0V_0$ and $HU_0V_0$ respectively, are at most $V_0/U_0+HW$ and $1+f\tau+\epsilon/(U_0V_0)$. These are bounded by $(1+a)(1+|\epsilon|)$ and $(2+a+\tau)(1+|\epsilon|)$, respectively. Thus \eqref{eq:lowweights} gives
\[
    2F\sum_{i,j}N_{ij} \le c(1-a^2)\big[(1+a)N_{11}+H(2+a+\tau)(C_t+E_t)\big].
\]
Put $P(a)=(1-a^2)(2+a)$ and $Q(a)=(1-a^2)(1+a)$. By \eqref{eq:low11} and \eqref{eq:lowI} the left side of \eqref{eq:lowrow} is at most
\begin{equation}\label{eq:lowsup}
    g_0(r)+\frac{5c}d Q(a)+\left(1-\frac3{d^2}\right)cP(a).
\end{equation}
Indeed, since $f\ge2d+1$ and $\tau\le1/d$, $(1+1/f)(1+\tau/2)\le1+1/d$, and $(1-2/d)(1+1/d)^2\le1-3/d^2$.

Now $P(a)\le3$, so
\[
    g_0(r)+cP(a)\le 3-a-a^3\left(1+\frac2{1+a}\right) +\tfrac1{16}.
\]
Also $Q(a)-1\le a(1-a)=r(1+2a)(1-a)\le3r/2$. Thus $5cQ(a)-40r\le5c(1-6r)$. If the left side is positive, then $a<1/4$ and $P(a)\ge2$. Completing the square in $1/d$ gives
\[
    \frac{5cQ(a)-40r}{d}-\frac{3cP(a)}{d^2} \le \frac{(5c)^2}{24}h_0(r)^2\le\frac98 h_0(r)^2.
\]
Since $r/d=1/\Delta$ and $a\le1$, this proves the bound with $L$.

\medskip
\noindent\emph{The bound for large $\Delta$.} We improve \eqref{eq:lowI} by counting only those triples of type $(1,0)$ that can occur as images. We claim
\begin{equation}\label{as:allmarksRU}
    \sum_t(C_t+I_t)\le bf+O(b\sqrt f).
\end{equation}
For fixed $\xi\in O$ and $t$ put $l_t=|A\cap M(t)|$ and $u=l_t-p_{\xi t}$. In a given coloring, let $m_{\xi t}$ count the triples of type $(1,0)$ with last color $\xi$. At most $u+1$ are images. Indeed, $\xi$ determines $w$ and the color of $zw$ determines $z$. This color is missing at $t$ and is either $\eta$ or one of the $u$ inside colors whose inverse path does not end at $x$.

On the other hand, each such triple allows at least $(u-2)_+$ interchanges into type $(1,1)$ by the proof of \eqref{eq:low10}. Hence
\[
    \mathbb E\sum_{\xi,t}m_{\xi t}(u-2)_+ \le b\sum_t N_{11}\le5bf .
\]
Thus pairs with $u>2+\sqrt f$ give at most $5b\sqrt f$ images in expectation. Otherwise $p_{\xi t}=l_t-u>f/3$ for large $\Delta$, since $l_t\ge f-\Delta/3$. For each $\xi$ at most two terminals satisfy this, each giving at most $3+\sqrt f$ images. Adding the exceptions by \eqref{eq:lowI} proves \eqref{as:allmarksRU}.

Now apply \eqref{eq:lowsum} without replacing $I_t$. After multiplication by $2F$ the coefficients of $I_t,C_t$ are at most $cH=c+O(1/\Delta)$ by \eqref{eq:lowweights}, while $2FV_0^2\le V_0/U_0\le1+O(r)$. Since $r/d=1/\Delta$, \eqref{eq:low11} and \eqref{as:allmarksRU} bound the left side of \eqref{eq:lowrow} by
\[
    g_0(r)+c+\frac{5-2c}{d}+O(\Delta^{-1/2}).
\]
For $r\ge1/8$ we have $1/d\le8/\Delta$ and $2(1-r)-g_0(r)=1+2r^2/(1-r)\ge c$. For $r<1/8$ use $1/d=(1-8r)/d+8/\Delta$ and $d\ge2$. Then $g_0(r)\le1-2r$ and $4(5-2c)\ge9$ give the upper bound $7/2-11r+O(\Delta^{-1/2})$. The larger of the two lines $2(1-r)$ and $7/2-11r$ is $L_*(r)$. This proves the estimate up to $O(\Delta^{-1/2})$. We may enlarge $C_0$ to cover the bounded values of $\Delta$.
\end{proof}

For a fixed function $D$, Lemma~\ref{lem:low} and the definition of $\langle D\rangle_{xy}$ in Section~\ref{sec:partition} give
\begin{equation}\label{eq:markcommon}
    \mathcal E(D,K_0) \ge\sum_{x\in\mathcal T}\frac{f_x g_0(s_x)}{d(x)} \sum_{y\sim x}\big[2c_0\langle D\rangle_{xy} -c_0^2\Lambda(s_x)\big].
\end{equation}

\section{Proof of Theorem~\ref{thm:uniform}}\label{sec:uswitch}

We first dispose of the range $\Delta\le35$ by counting neighbors of maximum degree. Let $U\subseteq V(G)$ be nonempty and let $F$ consist of the vertices $w\in B_1(U)$ of degree $\Delta$ with $\sum_{t\sim w}p(t)\le\Delta-1$. By Zatesko, Zorzi, Carmo and Guedes~\cite[Theorem~1(ii)]{ZZCG}, every $x\in U$ has at least two neighbors in $F$. Since $p$ vanishes on $F$,
\begin{equation}\label{eq:first}
    3\sum_{x\in U}p(x) \le\sum_{x\in U\setminus F}p(x)+\sum_{w\in F}\sum_{x\sim w}p(x) \le(\Delta-1)|B_1(U)|.
\end{equation}

As $B_1(U)\subseteq B_2(U)$, this proves the theorem for $\Delta\le35$. Henceforth $\Delta\ge36$ in this proof.

\subsection{The counting lemmas}\label{sec:rules}

Keep $U$ fixed. Put $N=B_2(U)$, $\widehat p=p\mathbf1_U$, $u=1/\Delta$, $H=ku$ and $r=s-2u$. Thus $H=|A|/\Delta$ and $r=|O|/\Delta$. Set
\[
    b=\min\{(\widehat p-2)_+,9\},\qquad \ell=\min\{(\widehat p-11)_+,2\Delta/3-11\},\qquad J=T^2\ell.
\]
For $x\in U$ we have
\begin{equation}\label{eq:split}
    p(x)=\min\{p(x),11\}+\ell(x)+\tfrac13(\Delta-3d(x))_+ .
\end{equation}

Here $\mathcal X=\{x\in U:p(x)\ge12\}$. We estimate the first two terms of \eqref{eq:split} by counting walks with weights $b$ and $\ell$, and the last term by Lemma~\ref{lem:low}. The cutoff $11$ allows us to exclude five colors and set aside six more at a failure. We state the three counting lemmas with their bounds here. We prove Lemmas~\ref{lem:dest} and~\ref{lem:short} in Section~\ref{sec:de} and Lemma~\ref{lem:fail} in Section~\ref{sec:ufail}.

Use the partition of Section~\ref{sec:partition} at $xy$. For $z\in N(y)\setminus\{x\}$ put $a=\varphi(yz)$. At an unmarked $z$ let $\varphi(xv)=a$. We use two rules for accepting $v$. The first counts $xvt$ through destinations, the second all walks with weight $b(t)$. Moves may depend on the forbidden set $F$.

\begin{enumerate}
\item For $m\ge12$, call $z$ successful if for each set $F\subseteq[\Delta]\setminus\{a,\eta\}$ of size at most two, there is a move to $v$ avoiding $F$ with at most eight colors in $A$ and eleven outside $A$.
\item For $m\ge3$, call $z$ successful for the short moves if for each such $F$ with $|F\cap A|\le1$ we can make $\eta$ missing at $z$ by sweeps avoiding $F\cup\{a\}$ using at most one color in $A$ and at most one color outside $A$ in addition to $\eta$. We then erase $xv$, put $a$ on $xy$ and give $yz$ color $\eta$.
\end{enumerate}

For each rule separately, the failures are the marks and the unsuccessful unmarked vertices. At each unmarked failure choose a set $F_z$ witnessing failure of the rule under consideration. Take $F_z=\varnothing$ at marks and put $C_z=F_z\cup\{a,\eta\}$.

For $c\in O$ put $C_{ct}=\{i\in A:a_x(c,i)=t\}$, $n_{ct}=|C_{ct}|$ and $C_{c*}=\{i\in A:a_x(c,i)=*\}$. Under either rule, Lemma~\ref{lem:free} with $F=F_z$ gives
\[
    c\in M(z)\setminus F_z \quad\Longrightarrow\quad c\in O,\qquad A\setminus C_z\subseteq C_{cz}.
\]

Under the first rule call an absence at an unmarked failure \emph{free} if it belongs to $A$ or is a $c\in O$ with $n_{cz}\le k-3$. By Lemma~\ref{lem:free} every free absence lies in $F_z$. If there are two, replace $z$ by destination $v$. Indeed, any ordered pair avoiding $a,\eta$, except the two orders of these absences, leaves one absence available. If inside, use the sweep with $\eta$ in Lemma~\ref{lem:free}. If outside, the first sweep has at least three inside choices, so one avoids the pair. The move uses at most one inside color.

Let $V$ consist of the direct, successful and added destinations, and $Z$ the remaining failures with their original witnesses. Each replacement preserves \eqref{eq:partition}, so $q=u\mathbb E|V|\in[u,s-u]$ and $h=s-q-u=u\mathbb E|Z\setminus\mathcal M|$. Let $V_0$ consist of the short and direct destinations, without enlargement.

\medskip
\noindent\emph{Walks through destinations.} At a root $x$ we count walks $xvt$ with $v\in V$. The bound $D_w$ in \eqref{eq:destcost} is affine in $q$. We give its formula in Section~\ref{sec:de}, together with the proof. We use $w=b+\lambda\ell$, $0\le\lambda\le1$.

\begin{lemma}\label{lem:dest}%
\resultbookmark{Lemma}{Destinations}%
Let $x$ be a root. For every weight function $w$ independent of the coloring with $0\le w(t)\le b(t)+\ell(t)$, we have
\[
    u^2\mathbb E\sum_{v\in V}\sum_{t\sim v}w(t) \le D_w.
\]
\end{lemma}

\medskip
\noindent\emph{Short moves.} We also need to count walks through all neighbors of $x$. The lighter weight $b$ allows a simpler bound.

\begin{lemma}\label{lem:short}%
\resultbookmark{Lemma}{Short moves}%
For $x\in U$ with $m\ge3$ we have
\begin{equation}\label{eq:shortcost}
 (T^2b)(x)\le E=\begin{cases}
 5s,& m\le11,\\
 s+(9s^2+13/m)/4,&m\ge12.
 \end{cases}
\end{equation}
\end{lemma}

\medskip
\noindent\emph{Failures and marks.} Recall that $Z$ consists of the failures under the first rule and $\mathcal M\subseteq Z$ consists of the marks. At a failure $z$ we need to bound both the weight of walks starting at $z$ and the deficiency of $z$. Most missing colors at $z$ force many paths from $x$ to end at $z$, reducing the first count. We therefore estimate a weighted sum of the two quantities.

For $11u\le\alpha\le2/3$ let $0\le\ell'\le\min\{\ell,\alpha\Delta-11\}$ be independent of the coloring, and put $J'=T^2\ell'$. We give the formulas for $X(q)$ and $J_M$ in \eqref{eq:fcost} at the start of Section~\ref{sec:ufail}. Here we need only that $X$ is affine in $q$ and that $J_M$ is independent of $q$.

\begin{lemma}\label{lem:fail}%
\resultbookmark{Lemma}{Failures and marks}%
Let $x$ be a root. For $1/4\le\beta_0\le1-5u$,
\begin{equation}\label{eq:allfail}
    u\,\mathbb E\sum_{z\in Z}\big[J'(z)+\beta_0p(z)\big] \le X(q)+\beta_0h .
\end{equation}
For the marks, if $s\le1/3$, take $\ell'=\ell$ and $\alpha=2/3$. Then
\begin{equation}\label{eq:markfail}
    \langle J+p/4\rangle_{xy}\le J_M .
\end{equation}
\end{lemma}

When $x$ is fixed and the weights and $\alpha$ do not depend on $y$, the bounds in Lemmas~\ref{lem:dest} and~\ref{lem:fail} can be averaged over $y\sim x$ simply by replacing $q,h$ by their means.

\subsection{The two sums of squares}\label{sec:squares}

How much of the deficiency must the walks from $x$ account for? If we use $Y$ and $W$ in the two applications of \eqref{eq:square}, then $Y(x)^2+W(x)^2$ is already charged to $x$. The walks must account for the amount by which this charge and $p(x)$ together exceed $23/2$. We use positive constants $Y_0,W_0,a,c,c_0,v_{\max}$, with $4a\le v_{\max}\le8a$. Their values will be chosen in Appendix~\ref{sec:numbers}. Put $Y=Y_0$ and $W=(W_0-a\widehat p)_+$ on $N=B_2(U)$ and zero elsewhere. For $m\ge0$ put
\begin{equation}\label{eq:vertexgoal}
    B_{\mathrm u}(m)=m+Y_0^2+(W_0-am)_+^2-\tfrac{23}{2}.
\end{equation}
We will have $B_{\mathrm u}(0)<0$. Thus vertices of $N\setminus U$ can be omitted, and it suffices to prove
\begin{equation}\label{eq:sumgoal}
    \sum_{x\in U} B_{\mathrm u}(p(x))<\|Y\|^2+\|W\|^2 .
\end{equation}

For each blank $xy$ with $x\in\mathcal X$, let $V_{xy},Z_{xy}$ be the sets $V,Z$ from the first rule after the replacements. Use the same $A,B,\eta$ for both sets and the same $A,B$ for the marks at $xy$. In \eqref{eq:walkweights} take
\[
    \pi_x(v)=\frac1{d(x)}\sum_{y\sim x}\Pr(v\in V_{xy}).
\]
Thus $q_x$ is the mean of $u\mathbb E|V_{xy}|$ over $y\sim x$. For the rest of this section write $q=q_x$ and $h=s-q-u$. By \eqref{eq:partition} and \eqref{eq:twowalks},
\begin{equation}\label{eq:totals}
    \sum_v M_x(v)=\ell(x)q,\qquad \sum_z H_x(z)=s\ell(x)(1-q).
\end{equation}

We keep the same $q$ in both estimates. Below, sums with no range indicated are over roots, so $\sum_x J_x=J$.

Choose $\mu_x=2c\lambda_x$ with $0\le\lambda_x\le1$ and $v_x\in(0,v_{\max}]$ depending only on $m$ and $\Delta$. Use $M_\mu,P'$ from Section~\ref{sec:weighted} and $K_0$ from Lemma~\ref{lem:low} with the above $c_0$. In particular, $P'\le v_{\max}J$. By \eqref{eq:square}, to prove \eqref{eq:sumgoal} it suffices to choose the weights so that
\begin{equation}\label{eq:frontuniform}
    \mathcal E(Y,cTb+M_\mu)+\mathcal E(W,P'+K_0) >\sum_{x\in U} B_{\mathrm u}(p(x)).
\end{equation}
The first term counts contributions at intermediate vertices and the second counts those at failures and marks.

\medskip
\noindent\emph{Intermediate vertices.} Put $w_x=b+\lambda_x\ell$. With $E$ as in Lemma~\ref{lem:short}, put
\begin{equation}\label{eq:BM}
    b_m=b(x)(2cY_0s-c^2 E),\qquad P_x=2\mu_x(Y_0q-cD_{w_x}).
\end{equation}

Here $b_m=0$ for $m\le2$ and $P_x$ is needed only at roots. By \eqref{eq:weightedM} and Lemma~\ref{lem:dest} averaged over $y\sim x$,
\begin{align*}
 \|M_\mu\|^2+2c\langle Tb,M_\mu\rangle
 &\le \sum_x2c\mu_x\langle M_x,Tw_x\rangle
 \le\sum_x2c\mu_x\ell(x)D_{w_x}.
\end{align*}

Moreover $\langle Y,M_\mu\rangle=Y_0\sum_x\mu_x\ell(x)q_x$ by \eqref{eq:totals}, and $\|Tb\|^2=\langle b,T^2b\rangle$. Expanding $\mathcal E(Y,cTb+M_\mu)$ and using $\langle Y,Tb\rangle=Y_0\sum_{x\in U}s_xb(x)$ and Lemma~\ref{lem:short}, we obtain
\begin{equation}\label{eq:Ybound}
    \mathcal E(Y,cTb+M_\mu)\ge\sum_{x\in U}b_{p(x)}+\sum_x\ell(x)P_x .
\end{equation}

\medskip
\noindent\emph{Walks ending at a failure.} For the mixed products in $(P')^2$ put
\[
    a_{xt}=[1-(v_t/v_x-1)_+^2]_+,\qquad J'_x=\sum_ta_{xt}J_t.
\]

Applying Lemma~\ref{lem:mixed} and using $H_t\le J_t$ gives
\begin{equation}\label{eq:cross}
    (P')^2\le\sum_xv_x^2 H_xJ'_x .
\end{equation}

The factor $a_{xt}$ reduces the weight of a terminal $t$ when $v_t>v_x$. This will allow us to use a smaller upper bound on the terminal weights for roots of higher degree. For each $x$ we choose $v_x$ and $11u\le\alpha_x\le2/3$ so that
\begin{equation}\label{eq:rootcap}
    v_x(1-5u)\ge2a,\qquad a_{xt}\ell(t)\le\alpha_x\Delta-11\quad\text{for each root }t.
\end{equation}

Apply Lemma~\ref{lem:fail} with $\ell'(t)=a_{xt}\ell(t)$ at roots and zero elsewhere. Then $T^2\ell'=J'_x$. Put $v=v_x$. The choice $\beta_0=2a/v$ is allowed by \eqref{eq:rootcap} and $v\le v_{\max}\le8a$. Averaging \eqref{eq:allfail} gives
\[
    \frac{\langle J'_x+(2a/v)p,H_x\rangle}{s\ell(x)} \le X(q)+(2a/v)h .
\]
Since $W\ge W_0-ap$ on $N$, \eqref{eq:totals} gives $2v\langle W,H_x\rangle-v^2\langle J'_x,H_x\rangle \ge\ell(x)Q_x$, where
\begin{equation}\label{eq:Qroot}
    Q_x=sv\left[2\big(W_0(1-q)-ah\big)-vX(q)\right].
\end{equation}

Summing over $x$ and using \eqref{eq:cross} gives
\begin{equation}\label{eq:failureinner}
    \mathcal E(W,P')\ge\sum_x\ell(x)Q_x .
\end{equation}

\medskip
\noindent\emph{The marks.} Each vertex $x$ of degree less than $\Delta/3$ contributes at least $(1-s)(\Delta-3d(x))$ through its marks. Indeed, Appendix~\ref{sec:numbers} gives
\begin{equation}\label{eq:marktarget}
    2c_0(W_0-v_{\max}J_M)-c_0^2L(s)\ge 1-s \qquad(s<1/3).
\end{equation}
We use the bound $\Lambda=L$ in Lemma~\ref{lem:low}. Since $P'\le v_{\max}J$ and $a\le v_{\max}/4$, for every $x\in\mathcal T$ and $y\sim x$ we have by \eqref{eq:markfail}
\[
    \langle W-P'\rangle_{xy} \ge W_0-v_{\max}\langle J+p/4\rangle_{xy} \ge W_0-v_{\max}J_M .
\]
By \eqref{eq:markcommon}, \eqref{eq:marktarget} and $f_xg_0(s_x)\ge\Delta-3d(x)$,
\[
    \mathcal E(W-P',K_0) \ge\sum_{x\in\mathcal T}(\Delta-3d(x))(1-s_x).
\]
Adding \eqref{eq:failureinner} and using the identity in Section~\ref{sec:weighted} gives
\begin{equation}\label{eq:Wbound}
    \mathcal E(W,P'+K_0)\ge\sum_x\ell(x)Q_x+ \sum_{t\in U}(\Delta-3d(t))_+(1-s_t).
\end{equation}

\medskip
\noindent\emph{Comparison with the deficiency.} The remaining inequality involves only $s,m$ and $q$. We prove it in Appendix~\ref{sec:numbers}.

\begin{lemma}\label{lem:num}%
\resultbookmark{Lemma}{Weights for Theorem 1}%
The constants and weights above can be chosen to satisfy \eqref{eq:rootcap} and \eqref{eq:marktarget} so that
\[
    b_m+\ell(x)(P_x+Q_x)+(\Delta-3d(x))_+(1-s)>B_{\mathrm u}(m)
\]
for every $x\in U$ and $u\le q\le s-u$, with the middle term omitted for $m\le11$. Moreover $B_{\mathrm u}(0)<0$.
\end{lemma}

\begin{proof}[Proof of Theorem~\ref{thm:uniform}]
Use the weights of Lemma~\ref{lem:num}. Summing its inequality over $U$ and applying \eqref{eq:Ybound} and \eqref{eq:Wbound} gives \eqref{eq:frontuniform}. Now \eqref{eq:square} yields \eqref{eq:sumgoal}, as required.
\end{proof}

\section{Counting walks for Theorem~\ref{thm:uniform}}\label{sec:ucount}

Recall that at a blank $xy$ we have $k=|A|=m+1$, $u=1/\Delta$, $H=ku$ and $r=|O|u=s-2u$. We count at this blank unless we explicitly choose a neighbor $y$ of $x$.

\subsection{Walks through destinations}\label{sec:de}

For Lemmas~\ref{lem:dest} and~\ref{lem:short} we first count ordered pairs of colors. Recall that $b+\ell=(\min\{\widehat p,2\Delta/3\}-2)_+$. For Lemma~\ref{lem:dest} we use the bound below. Its four terms account for mixed pairs, exceptional pairs, omitted edges and outside pairs, respectively. Put
\[
    \nu_k=\left\lfloor\frac{k}{k-9}\right\rfloor,\qquad e_k=16\nu_k,\qquad D_k=1+\frac{\nu_k(18-k)_+}k,\qquad \theta_k=\frac{\nu_k\min\{9,k-9\}}k.
\]

For $w$ as in Lemma~\ref{lem:dest} define
\begin{equation}\label{eq:destcost}
    D_w=r(H+e_ku)+2uq+qu\bigl(w(x)+\max_t w(t)\bigr) +\frac{kr}{k-8}\big((s-3u)D_k+\theta_k q\big).
\end{equation}
Let $\mathcal V$ be $V$ or $V_0$. At $v\in\mathcal V$ omit $vx$ and any $\eta$-edge. On each remaining $vt$ test $\gamma=\varphi(vt)$ with every $\delta\in M(t)\setminus\{a,\eta\}$, where $a=\varphi(xv)$. The ordered pair determines the test at $v$.

By the table in Section~\ref{sec:partition}, the labels $\gamma,\delta$ together with the free colors of a successful preparation meet the palette of every move to $v$, even when $t=y$.

In $V$ only added destinations can lack an avoiding move, for at most two ordered pairs each. In $V_0$ both colors of such a pair lie in $A$. It must hit a fixed palette in its only inside color, then a palette avoiding this hit in its only inside color. Thus again at most two orders are exceptional. All other inside pairs are impossible by the first row of the table.

Take $j_0=8$ for $V$ and $j_0=1$ for $V_0$. Fix $c\in O$. Call $C_{ct}$ large if $n_{ct}\ge k-1-j_0$. Consider mixed pairs $i\in A,c$ with an avoiding move. For $\gamma=i,\delta=c$, every $\mu\in A\setminus\{i\}$ outside its palette must fail, so $C_{ct}$ is large. At equality $i\notin C_{ct}$, since otherwise $n_{ct}\ge k-j_0$. As $t,i$ determine the edge, such a class gives at most $1+j_0$ tests and a larger one at most $k$.

For $\gamma=c,\delta=i$ the first sweep loses at most $|C_{c*}|$ tests over all $i$. In the image each survivor has $vt$ colored $i$ and $t$ missing $c$. Since the change was off $x$, $i\notin C_{ct}$. Every admissible final choice must fail, so $C_{ct}$ is large. For fixed $i$ the sweep is bijective and the $i$-edge at $t$ determines the test. Dropping preimage restrictions gives at most $\mathbb E\sum_{t:\, C_{ct}\text{ large}}(k-n_{ct})$ expected survivors. Combining the two orders under the common uniform law and using $|C_{c*}|=k-\sum_t n_{ct}$, the expected excess over $k$ is at most the expected sum over large classes of
\[
 \begin{cases}
 3(1+j_0)-k,&n_{ct}=k-1-j_0,\\
 2(k-n_{ct}),&n_{ct}>k-1-j_0.
 \end{cases}
\]
Each term is at most $2j_0$ since $k\ge j_0+3$. Thus the excess is at most $2j_0\lfloor k/(k-1-j_0)\rfloor$, which is $e_k$ for $V$ and $4$ or $2$ for $V_0$ according as $k=4$ or $k\ge5$.

For two labels in $O$ draw $\lambda$ uniformly in $A$ and count tests admitting a move avoiding $\gamma,\delta,\lambda$. There are none for $|O|\le1$. Otherwise put $L_0=\min\{|\mathcal V|,|O|-1\}$ and $p_0=L_0/(|O|-1)$. Fix $c\in O$. For $\delta=c$ a first loss requires $\lambda\in C_{ct}$. At most $L_0$ tested edges at $t$ lead to $\mathcal V$ with colors in $O\setminus\{c\}$, giving at most $\mathbb E[L_0\sum_t n_{ct}/k]$ expected first losses.

For $\gamma=c$ apply the first two sweeps for fixed $\delta,\lambda$ to the whole space. A second loss requires $\lambda\in C_{c*}$ in the image since the protected path is unchanged. At most one terminal is lost. For each survivor $vt$ now has color $\lambda\notin C_{ct}$ and $C_{ct}$ is large by the final-choice argument. The terminal and fixed labels recover the test by inverse sweeps. Hence expected second losses and survivors together number at most
\[
    (|O|-1)\mathbb E\left[1-\sum_t\frac{n_{ct}}k +\sum_{t:\, C_{ct}\text{ large}}\frac{k-n_{ct}}k\right].
\]
Adding first losses and dropping nonpositive terms gives, in units of $|O|-1$,
\begin{equation}\label{eq:epcount}
    \mathbb E\left[1+\frac1k \sum_{t:\, C_{ct}\text{ large}}\big(k-(2-p_0)n_{ct}\big)\right].
\end{equation}
Sum over $c$, indexing first losses by $\delta=c$ and later losses by $\gamma=c$. No independence is needed.

\begin{proof}[Proof of Lemma~\ref{lem:dest}]
The number of tests on each nonomitted edge is at least $w(t)$. The direct cost of $vx$, the exceptional pairs and the mixed pairs, after normalization by $u^2$, is at most $quw(x)+2uq+r(H+e_ku)$. For the tests in \eqref{eq:epcount} there are at most $\nu_k$ large classes. Its integrand is at most
\[
    1+\frac{\nu_k}{k}\big(18-k+(k-9)p_0\big)_+ \le D_k+\theta_k p_0
\]
by the chord on $[0,1]$. Summing and using $L_0\le |V|$, the normalized expectation is at most $r((s-3u)D_k+\theta_k q)$. This also holds for $|O|\le1$, since $r=0$ when $s=2u$.

For each nonexceptional outside pair fix a move avoiding $\gamma,\delta$ before drawing $\lambda$. It avoids $\lambda$ with probability at least $(k-8)/k$, so these tests contribute at most the last term of \eqref{eq:destcost}. The omitted $\eta$-edges other than $vx$ cost at most $qu\max_t w(t)$.
\end{proof}
\begin{proof}[Proof of Lemma~\ref{lem:short}]
Choose $y\sim x$ maximizing $(Tb)(y)$. For short moves put $l=u|V_0|$ and $R_0=u|\bigcup_z(M(z)\setminus F_z)|$, over failures. Each such color $c$ lies in $O$ and has $n_{cz}\ge k-1$ by Lemma~\ref{lem:free}, hence occurs once. As $b(t)\le(p(t)-2)_+$, failures contribute at most $R_0$. Each successful unmarked vertex and $x$ contribute at most $9u$ apiece, with at least one direct destination to cover $x$. Thus $0\le R_0\le r$ and $(Tb)(y)\le9l+R_0$ in every coloring.

Put $w_0=11+b(x)+6/k$ and $Z_0=9s+w_0u$. Use $(e,\tau)=(4,1)$ for $k=4$ and $(e,\tau)=(2,2/k)$ otherwise. Each test has unit weight, covering $b(t)$ on nonomitted edges. Per destination the two omitted edges cost at most $b(x)+9$ and at most two pairs lack an avoiding move. At most six triples $\gamma,\delta\in O$, $\lambda\in A$ meet every allowed palette. Indeed, take a first hit in a fixed palette, a second in one avoiding the first, and a third in one avoiding both. Any two labels include at most one inside color, so these palettes exist. In each of six orders the hits are forced since a short move uses at most one extra color of each type. These costs total at most $w_0ul$ after normalization. Mixed pairs cost at most $r[1-s+(1+e)u]$.

For $k\ge5$ at most one class in \eqref{eq:epcount} has size at least $k-2$, giving at most $1+2p_0/k$ since $4-k+(k-2)p_0\le2p_0$. For $k=4$ at most two such classes give the bound $1+p_0$. Each of the $R_0\Delta$ colors has a unique large class of size at least $k-1$, giving $p_0+(2-p_0)/k$. Apply these bounds inside the expectation with $R_0,p_0$ from the same coloring. Using $(|O|-1)p_0\le|V_0|$ and $(Tb)(v)\le(Tb)(y)$ off $V_0$ gives
\begin{align*}
 T^2b(x)\le{}& r[1-s+(1+e)u]\\
 &+\mathbb E\big[(r-R_0)(s-3u+\tau l)
       +R_0((1-1/k)l+2(s-3u)/k)\\
 &\hspace{4.7em}{}+(s-l)(9l+R_0)+w_0ul\big].
\end{align*}
For $|O|\le1$ there are no outside pairs, and the bound holds since $s\ge3u$ or $r=R_0=0$. The integrand is affine in $R_0$. At $R_0=0,r$ respectively, completing the square in $l$ gives
\[
    r(s-3u)+\frac{(Z_0+r\tau)^2}{36},\qquad r\left(s+\frac{2(s-3u)}k\right)+\frac{(Z_0-r/k)^2}{36}
\]
as upper bounds for the integrand.

Suppose $3\le m\le11$. Then $22u\le s$ and $w_0\le22$, so $Z_0+r\tau\le11s$. Adding the mixed pairs and using $k\ge4$ gives
\[
    T^2b(x)\le s(1-s+5u)+\left(\frac32+\frac{121}{36}\right)s^2 \le 5s,
\]
where $3u\le1-s$.

For $m\ge12$ write $t=1/m$ and $w=1-s$, so $u=wt$. Adding the mixed pairs to the two bounds gives at most
\[
    r+\frac{[9s+(21w+2s)t]^2}{36},\qquad r(1+3u+2st)+\frac{[9s+(21w-9s/10)t]^2}{36},
\]
respectively, since $1/k=t/(1+t)$ and $w_0=20+6/k$. Expanding and using $t\le1/12$, both are at most
\[
    s+\tfrac94s^2+ t\left[-2w+\tfrac{27}2sw+\tfrac85s^2+\tfrac{49}{48}w^2\right].
\]
The bracket is at most $13/4$ by completing the square in $s$.
\end{proof}

\subsection{Walks through failures}\label{sec:ufail}

We give the bounds used in Lemma~\ref{lem:fail}. Recall that $u=1/\Delta$, $s=d(x)/\Delta$, $H=ku$, $r=s-2u$ and $h=s-q-u$. For all failures $S=Z$ we use $J'=T^2\ell'$. For the marks alone we use $J=T^2\ell$ with $\alpha=2/3$.

In both cases the parameters below give $|S|\le d_0\Delta$ and $\mathbb E|S|=b_0d_0\Delta$.
\[
\begin{array}{c|cccc}
 S & j &d_0& b_0& R_S\\ \hline
 Z &2&1&1-q&R\\
 \mathcal M&1&H&1&R_M
\end{array}
\]
For each $z\in S$ at least $n_0=k-j$ colors of $A$ lie outside $C_z$. The first two lines below bound the extra tests caused by forbidden colors. The factors $\omega,\omega'$ account for choosing two or one inside colors after exclusions. We use $\sigma$ only in the last count, when $m\ge18$. Put $f=(1-2u)(1-3u)$ and evaluate the quantities for each row.
\begin{equation}\label{eq:failparam}
\begin{aligned}
 T_1&=\left\lfloor\frac{n_0-1}{n_0-7}\right\rfloor,&
 T_2&=\left\lfloor\frac{(2+T_1)n_0}{n_0-6}\right\rfloor,\\
 F_1&=\frac{12T_1}{n_0-1}+\frac{2}{n_0-3},&
 F_2&=\frac{6T_2}{n_0}+\frac{6T_1}{n_0-1},\\
 \omega&=\frac{k(k-1)}{n_0(n_0-1)},&
 \omega'&=\frac{k-1}{n_0-3},\\
 \sigma&=\frac{(n_0+2)^2}{8(n_0-1)^2}.
\end{aligned}
\end{equation}
In both rows $\omega'\ge\omega$ and $f\ge1-5u$. The term $A_j$ pays for the walks excluded before testing. The term $\epsilon_j$ pays for forbidden choices in the table, and $I_j$ for the two subsequent sweeps. Put
\begin{align*}
 A_j&=(\alpha-11u)(1+r)+s\big(\min\{1-s,2/3\}-11u\big)
                +\alpha u+\frac{2k}{n_0-6}su,\\
 \epsilon_j&=r b_0[HF_1+(s-3u)F_2],\qquad I_j=\omega'f r/d_0 .
\end{align*}
We use the direct count for $m\le17$. For larger $m$ we also count pairs of paths with a common end. Accordingly, let
\begin{equation}\label{eq:failN}
 N_j=\begin{cases}
 I_j+\epsilon_j+r b_0[2H+3(s-3u)],&m\le17,\\[3pt]
 \displaystyle\frac{I_j+\epsilon_j+\omega(1-2u)r}{1-\sigma},&m\ge18.
 \end{cases}
\end{equation}
For $j=2$ the bound depends on $q$, while for $j=1$ it is independent of $q$ since $b_0=1$. Put
\begin{equation}\label{eq:fcost}
\begin{aligned}
 X(q)&=A_2(1-q)+\big[2(\alpha-10u)+1/4\big]h+ru+N_2,\\
 J_M&=A_1+ru/H+N_1.
\end{aligned}
\end{equation}

\medskip
\noindent\emph{Counting the missing colors.} We normalize sums over $S$ by $d_0\Delta$. Let $\mathcal R_S$ contain exactly the $c\in O$ with $n_{cz}\ge n_0$ at some $z\in S$. This $z$ is unique and misses $c$. Indeed $n_0>k/2$ and a path from $x$ has only one other end. At marks every missing color has $n_{cz}\ge k-1$. At unmarked failures we count all nonfree absences, including those in $F_z$. Put $R_S=u\mathbb E|\mathcal R_S|$. In particular $R_M=u\mathbb E\sum_{z\in\mathcal M}p(z)$. We also put
\[
    \mathcal B=u(\mathbb E C_A-1) =u\mathbb E\sum_{c\in O}\sum_t\frac{n_{ct}(n_{ct}-1)}{k(k-1)}.
\]

Indeed, $\eta$ is linked on every pair, with common endpoint $y$. Each $c\in\mathcal R_S$ contributes at least $n_0(n_0-1)/[k(k-1)]=1/\omega$ to the sum before normalization. Hence $\mathcal B\ge R_S/\omega$.

Every unmarked failure has at most one free absence and it belongs to $F_z$. Thus the number of free absences times $\beta_0$, plus $|F_z\setminus M(z)|/4$, is at most $\max\{1/2,\beta_0+1/4\}=\beta_0+1/4$. Summing gives
\begin{equation}\label{eq:freegap}
    u\,\mathbb E\sum_{z\in Z} \left[\beta_0p(z)+\tfrac14|F_z\setminus M(z)|\right] \le\beta_0 R+(\beta_0+1/4)h.
\end{equation}
\begin{proof}[Proof of Lemma~\ref{lem:fail}]
The proof has two parts. First we reduce the count to tests on individual edges, paying directly for at most two retained edges in each row. Then we count the tests at the first sweep where they fail. The saving from common endpoints will pay for the term in $p$ in both inequalities. For $z\in S$ group the walks $zwt$ of $\Delta^2J'(z)$ into rows indexed by $w$. Keep only positive weights $\ell'(t)$, so $p(t)\ge12$. Write $a=\varphi(yz)$, $C=C_z$, $F=F_z$, $B_0=\alpha\Delta-11$, $\beta=\varphi(zw)$ and $\gamma=\varphi(wt)$ when defined.

\medskip
\noindent\textit{Initial exclusions.} Allow $B_0$ per row. As $\ell'(t)\le(p(t)-11)_+$, \eqref{eq:neigh} with $a=11$ gives
\begin{equation}\label{eq:ellrow}
    \sum_{t\sim w}\ell'(t)\le(\Delta-12)^2/4 .
\end{equation}

Discard rows $w\ne y$ with $\beta\in F$ at cost at most $|F\setminus M(z)|(\Delta-12)^2/4$. Discard $t=x$, $\gamma\in F$ and $t=z$ at respective costs at most $d(x)\ell(x)$, $|F|\Delta B_0$ and $\Delta p(z)$. In row $w=x$ discard $xy$ and $\gamma\in\{a,\eta\}$, using the allowances for $w=x,y$ and at most one further $B_0$. For $w=y$ or $t=y$ the remaining $\gamma$ avoid $C$ by properness and the absence of $\eta$.

For $w=x,y$ or $t=y$ test all $\delta\in M(t)\setminus C$, covering the weight. Each preparation of Section~\ref{sec:partition} avoiding $C$ must fail. For $w=x$ the star at $x$ stays fixed, for $w=y$ success contradicts the fan starting at $yx$, and for $t=y$ it gives a common absence at the blank. Row $w=y$ needs no further allowance. Elsewhere $x,y,z,w,t$ are distinct.

\medskip
\noindent\textit{Two edges in a row.} Give a second allowance $B_0$ to rows with $\beta\notin A\cup\{\eta\}$, at most $r\Delta$ per $z$. Use the openings of Lemma~\ref{lem:row} with forbidden set $F=F_z$ and palette $P$. For $\beta\notin A\cup\{\eta\}$ pad $P$ to exactly two inside colors, avoiding $C$ and any one or two specified edge colors that the opening is required to avoid. This is possible since $k\ge13$.

Call $wt$ special if $\gamma\in\{a,\eta\}$ and ordinary otherwise. For each opening avoiding $\gamma$ put
\[
    L_0=(P\cap A)\cup\{a,\eta\},\qquad D_t=M(t)\setminus(C\cup P),
\]
using the original $M(t)$. A color in $L_0$ is automatic if missing at $t$ after opening. Call $\delta\in D_t$ flexible if the following preparation in the original coloring can avoid $C\cup P$ and any four or fewer additional inside colors other than $\gamma,\delta$. Use the full table on ordinary edges. On special edges require only an inside absence, keeping $\delta$ if inside and sweeping $\delta,\mu$ with a free inside $\mu$ otherwise. Retain $wt$ if every such opening gives at least seven automatic and flexible colors combined. This includes edges for which no opening avoids $\gamma$.

For each discarded edge fix a witnessing opening. Absences outside $C\cup P$ are unchanged. Since $|(C\cup P)\setminus L_0|\le5$, the number of automatic colors plus $|D_t|$ is at least $p(t)-5$. At most six of these colors are automatic or flexible, leaving at least $p(t)-5-6\ge\ell'(t)$ nonflexible tests in $D_t$. On a special edge each such $\delta$ is outside $A$, and for at least $n_0-6$ choices of $\mu$ the $(\delta,\mu)$-path from $x$ must end at $t$. Otherwise a sweep gives the desired absence. For fixed $z,\gamma, \delta$ the terminal determines the edge, giving at most $k/(n_0-6)$ tests. The two special colors and at most $s\Delta$ outside labels therefore cost at most $2ks\Delta/(n_0-6)$ per $z$.

\begin{claim}\label{cl:onerow}%
\resultbookmark{Claim}{Two edges in a row}%
Suppose an opening avoids the colors of $wt_1,wt_2$. We cannot choose at each end one flexible color and a second color, automatic or flexible, with all four distinct and the flexible colors avoiding both edge colors.
\end{claim}

\noindent\emph{Proof.} Reserve the edge colors and the chosen labels throughout. At each end use the second color to obtain one inside absence or keep its automatic absence. For a flexible color this takes only the first conversion if outside and no sweep if inside. Then use the first color for the full table on an ordinary edge or a single absence on a special edge. The latter edge keeps its color in $\{a,\eta\}$.

These choices can be made with disjoint sweep palettes. At each step avoid at most one further inside color at the same end and three inside colors at the opposite end. Indeed the full preparation requires at most two inside colors, including any prescribed inside labels, and the single absence at most one. For a single conversion on an ordinary edge use the initial step of an admissible full preparation so that its own edge is fixed. Outside colors are all prescribed, and automatic absences lie in the protected palette. Thus the four extra bans suffice. The preparations commute with the opening and use at most three inside and three outside colors per terminal. Lemma~\ref{lem:row}(ii) gives the contradiction.\hfill$\lozenge$

Consequently no opening avoids two retained colors. Indeed, after deleting the opposite edge color from each flexible list, each end has at least six choices, including at least two flexible ones since $|L_0|\le4$. Choose distinct flexible colors first, then two more distinct colors.

\medskip
\noindent\textit{The remaining entries.} One allowance suffices when at most one edge is retained, always the case for $\beta\in A\cup\{\eta\}$. Otherwise pay for two retained edges, preferring special edges, then ordinary edges colored outside $A$. No opening avoids their color set $Q$. For every other retained edge test all $\delta\in M(t)\setminus(C\cup Q\cup\{\beta\})$, at least $\ell'(t)$ choices. Such edges are ordinary, and $\gamma\in A$ whenever $(Q\setminus C)\cap A\ne\varnothing$ by our priority rule.

Apply Lemma~\ref{lem:row}(i) forbidding $(F_z\cup Q)\setminus\{a,\eta\}$. Since $\beta\notin A\cup\{\gamma,\delta\}$ the table fixes $zw$. An opening avoiding $Q$ is impossible, so each test fails in the table or the two further sweeps.

\medskip
\noindent\textit{Summing the allowances.} Divide the expected weighted sum by $d_0\Delta^3$. The row allowances, returns to $x$, the extra entry at $w=x$ and the special tests cost at most $b_0 A_j$. For $S=Z$, \eqref{eq:ellrow} and \eqref{eq:freegap} show that the discarded rows with $\beta\in F_z$, together with the term $\beta_0p(z)$ of \eqref{eq:allfail}, cost at most $\beta_0 R+(\beta_0+1/4)h$. Edges with $\gamma\in F_z$ cost at most $2(\alpha-11u)h$. Returns to $z$ cost at most $ru+uh$ since $R\le r$. For marks $F_z=\varnothing$, the returns cost at most $ru/H$, and the added deficiency in \eqref{eq:markfail} costs $R_M/(4H)$. Let $N^*$ count the remaining tests in expectation divided by $d_0\Delta^3$, including the initial tests for $w=x,y$ or $t=y$, nonflexible tests on discarded ordinary edges and tests on unpaid retained edges. It suffices to prove
\begin{equation}\label{eq:nstar}
    N^*\le N_j-fR_S/d_0,
\end{equation}
since $f\ge1-5u\ge\beta_0\ge1/4$ and $2(\alpha-11u)h+uh\le2(\alpha-10u)h$. Thus we need to save $fR_S/d_0$ by counting common endpoints. The first estimate in \eqref{eq:failN} counts common endpoints in the two sweeps after the table. For $m\ge18$ the second uses common endpoints within the table as well.

\medskip
\noindent\textit{Counting the losses in the table.} Draw free colors uniformly without replacement from $A\setminus\{\gamma,\delta\}$, sharing choices across identical labels. Condition first on avoiding $C_z$. Unpaid retained edges must also avoid $Q$, relevant only for $\gamma\in A,\delta\in O$ since otherwise $Q$ adds no inside bans or no choice is free. Run the sweeps even for forbidden choices, recording eligible losses. The sets $C_z$ and $Q$ can depend on the coloring. For each fixed tuple of labels we bound the number of inverse images first and then drop the restrictions on the original coloring before using invariance of the uniform law.

Fix $z,\gamma,\delta$ and put $m'=|A\setminus C_z|\ge n_0$. Each terminal determines $w$ by $\gamma$, hence at most one test. Count all table losses under the first conditioning. For nonflexible tests add the probability of escaping these losses. Escape requires hitting one of at most six inside colors, two in the witnessing $P$ and at most four from the definition of flexibility. Two inside labels always succeed, so never give nonflexible tests.

The final free entry has $m'-1$ choices in either mixed order or after fixing $\lambda$ in the last row. Each surviving nonflexible test avoiding its bans so far must fail for at least $m'-7$ choices. Each choice loses at most one terminal, leaving at most $\lfloor(m'-1)/(m'-7)\rfloor\le T_1$ such tests. Each escapes with probability at most $6/(n_0-1)$, adding at most $12kT_1/(n_0-1)$ per outside color in the mixed orders. Conditioning also on avoiding $Q$ on retained edges multiplies the relevant loss probabilities by at most $(m'-1)/(m'-3)$. They previously summed to at most one per $z,\gamma,\delta$ in that row, adding at most $2k/(n_0-3)$ per outside color. The total correction is at most $kF_1$.

For two outside colors let $d$ count the nonflexible tests with these fixed labels. For each $\lambda$ at most two tests avoiding their bans on $\lambda$ are lost in the first two sweeps and at most $T_1$ survive. Averaging gives $d(1-6/m')\le 2+T_1$, whence $d\le T_2$. Escapes through the first or second free choice cost at most $6T_2/n_0+6T_1/(n_0-1)=F_2$. As all outside labels belong to $O$, the total correction after averaging over $z$ and normalizing is at most $\epsilon_j$.

For all $m\ge12$ actual table losses cost at most $r b_0[2H+3(s-3u)]$. The two mixed orders cost at most $2k$ per outside color by Section~\ref{sec:partition} with $A'=A\setminus C_z$, and two outside labels cost at most three losses per ordered pair. Both vanish for empty $O$.

\medskip
\noindent\textit{Two successive sweeps.} For $c\in O$ apply Lemma~\ref{as:sweeps} with $\xi=c$, $D=A$ and multiplicity one whenever the labels and terminal recover the test. Write $(i,i')$ for the ordered pair in the lemma. Since $kf_{ct}=n_{ct}$, the bound is the expectation of
\begin{equation}\label{eq:twosw}
    1-\sum_t\frac{n_{ct}(n_{ct}-1)}{k(k-1)} .
\end{equation}
To average over unrestricted labels, bound each conditional expectation of a nonnegative quantity by its expectation divided by the conditioning probability. For two free colors avoiding $C_z$ the reciprocal is at most $\omega$, and for one at most $(k-1)/(n_0-1)\le\omega$. Avoiding $Q$ as well costs at most $\omega'\ge\omega$ by the mixed-order observation above.

Apply \eqref{eq:twosw} after the table with $c=\beta$, $i=\mu$, $i'=\lambda$. For fixed labels the terminal recovers $w$ by the original $\gamma$ and $z$ by $\beta$. A first loss requires $t$ to see $\beta$ and miss $\mu$. If it misses both it already has the required absence. Every survivor still needing an opening misses $\beta$. Extend to all $(\Delta-2)(\Delta-3)$ ordered pairs $\gamma,\delta$ avoiding $\eta,\beta$. By symmetry over $A$, $\mu,\lambda$ are uniform ordered distinct labels within each membership pattern. Applying $\omega'$ before summing gives cost at most $I_j-\omega'f\mathcal B/d_0$. With the direct estimate and $\mathcal B\ge R_S/\omega$ this proves \eqref{eq:nstar} when $m\le17$.

\medskip
\noindent\textit{Using common endpoints in the table.} For $m\ge18$ and $\gamma\in O$ apply \eqref{eq:twosw} in the table with $c=\gamma$, $i=\lambda$, $i'=\mu$. There are $\Delta-2$ choices of $\delta$ avoiding $\eta,\gamma$. For fixed $z$ and labels the terminal determines the walk. The unrestricted indicator bound is independent of $z$, so use $|S|\le d_0\Delta$ in each original state before changing variables. Symmetry and uniformity give cost at most $\omega(1-2u)(r-\mathcal B)$.

For the remaining sweep, with $\delta\in O$, the loss probability at $t$ under the first conditioning is bounded by $\min\{1,n_{\delta t}/(n_0-1)\}$. For every $a_*\ge0$,
\[
    \frac{a_*}{n_0-1}\le \sigma+2\omega\frac{a_*(a_*-1)}{k(k-1)} .
\]
Indeed subtracting the quadratic term gives $a_*(n_0+2-2a_*)/[n_0(n_0-1)]\le\sigma$. For fixed $\delta,t$ there are at most $d_0\Delta(\Delta-12)$ tests, since $z,\gamma$ determine a walk and $p(t)\ge12$. Using $1-12u\le f$, the constant and quadratic parts therefore cost at most $\sigma N^*+2\omega f\mathcal B$.

For $\delta\in\mathcal R_S$ only half the quadratic term is needed. Indeed, if $n_{\delta t}\ge n_0$, this half alone is at least one. Otherwise $n_{\delta t}\le j$ and $j/(n_0-1)\le\sigma$ since $n_0\ge17$. Summing first over terminals in each original state, each such label saves at least $1/\omega$ in the unnormalized pair count. Thus this sweep costs at most $\sigma N^*+2\omega f\mathcal B-fR_S$.

The two applications of \eqref{eq:twosw} together save at least $\omega f(1+1/d_0)\mathcal B$. Since $\omega\mathcal B\ge R_S$ and $d_0\le1$, the net saving is at least
\[
    \omega f(1/d_0-1)\mathcal B+fR_S\ge fR_S/d_0.
\]
We conclude that
\[
    (1-\sigma)N^*\le I_j+\epsilon_j+\omega(1-2u)r-fR_S/d_0 .
\]
Dividing by $1-\sigma$ proves \eqref{eq:nstar}.
\end{proof}

\section{Proof of Theorem~\ref{thm:asym}}\label{as:local}

Take $U=V(G)$ and let $\Delta$ tend to infinity. Recall that $p(x)=\Delta-d(x)$ and $(Tp)(y)=\Delta^{-1}\sum_{x\sim y}p(x)$. We use Theorem~\ref{thm:uniform} only through the estimate
\begin{equation}\label{as:sum}
    \sum_x(Tp)(x)=\sum_xs_xp(x)\le\sum_xp(x)=O(n).
\end{equation}
Consequently, an error of $o(1)$ uniform in $x$, multiplied by $p(x)$ and summed over all $x$, is $o(n)$.

\subsection{Choice of destinations and estimates for failures}\label{as:rules}

A vertex of deficiency at most two will need no walks of its own. Put
\[
    \mathcal Y=\{x:3\le p(x)\le12\},\qquad \mathcal X=\{x:p(x)\ge13\}.
\]
As before we call the vertices in $\mathcal X$ roots. Let $u_s=\min\{1-s,2/3\}$ and put
\[
    L_0=\min\{p,2\Delta/3\},\qquad R=(p-1)\mathbf1_{\mathcal Y},\qquad \ell=(L_0-1)\mathbf1_{\mathcal X},\qquad L=R+\ell .
\]
At a vertex of $\mathcal X\cup\mathcal Y$ we have
\begin{equation}\label{as:split}
    p(x)=1+L(x)+\tfrac13(\Delta-3d(x))_+ .
\end{equation}
We use the same choice of destinations for both sets. At a vertex of $\mathcal Y$ we count all walks of length two with weight $R(x)$. At a root we distinguish the walks that end at failures from the others. As in Section~\ref{sec:squares}, marks account for the excess in \eqref{as:split}. Write $J=T^2 L$.

Call a vertex $y$ good if $(Tp)(y)\le\log\Delta$ and a terminal $t$ small if $p(t)\le D_0=(\log\Delta)^2$. Other terminals are large. Thus we may omit $O(\log\Delta)$ colors at a large terminal at relative cost $o(1)$.

We distinguish the \emph{fixed range} $m\le m_0$ from the \emph{unbounded range} $m>m_0$, where $m=p(x)$ and $m_0$ tends to infinity sufficiently slowly. Indeed, for each $j$ choose an increasing threshold for $\Delta$ beyond which the errors in the fixed range for $m\le j$ are less than $j^{-2}$. Take $m_0$ to be the largest eligible $j\le\sqrt{\log\Delta}$. Estimates valid along every sequence with $m\to\infty$ are uniform above this cutoff. Call a root in the fixed range a fixed root and any other root an unbounded root.

For $x\in\mathcal X\cup\mathcal Y$ and $y\sim x$ call $xy$ \emph{active} if $m>m_0$ or $y$ is good. At each such blank choose the coloring uniformly with $A,B$ prescribed. We first estimate the number of neighbors missing a given color and then specify the moves in the partition of Section~\ref{sec:partition}.

\medskip
\noindent\emph{The distribution of missing colors.} Recall that $C_A$ is the expected number of linked outside colors for two distinct colors chosen uniformly from $A$, with the coloring fixed. Put $t'=\mathbb E C_A/\Delta\le s$. We will often omit a color chosen after the coloring is known. We need estimates that hold for all colors at once.

\begin{lemma}\label{as:concentration}%
\resultbookmark{Lemma}{Concentration of missing colors}%
Fix $w$ and let $N_i$ count the small neighbors of $w$, other than $x,y$, missing $i$. Then $\mathbb E\max_i N_i=O(D_0)$. If we count all neighbors other than $x,y$, then $\mathbb E|N_i-N_j|=O(\sqrt\Delta)$ and, except with probability $O(\Delta^{-6})$,
\[
    \max_{i,j}|N_i-N_j|\le\Delta^{2/3}.
\]
\end{lemma}
\begin{proof}
Fix $i,j$. Condition on the orbit under interchanges on the $(i,j)$-chains disjoint from $\{x,y\}$. Only endpoints contribute to the difference. Chains meeting $x,y$ account for at most four. On the remaining chains the contributions have independent fair signs, absolute values at most two and sum of squares at most $2(N_i+N_j)$. The sum $N_i+N_j$ is invariant. The expectation bound for the difference follows by variance.

The exponential inequality for sums of independent signs gives
\[
    |N_i-N_j|\le4+\sqrt{32(N_i+N_j)\log\Delta}
\]
simultaneously for all pairs except with probability $O(\Delta^{-6})$, by a union bound. For all neighbors the right side is at most $\Delta^{2/3}$ for large $\Delta$. For small neighbors take $i,j$ attaining the maximum and minimum. The minimum is at most the average, which is at most $D_0$. Since $\log\Delta=o(D_0)$, the maximum is $O(D_0)$. On the exceptional event use the bound $\Delta$.
\end{proof}

\medskip
\noindent\emph{Choosing the moves.} For $u\in N(y)\setminus\{x\}$ put $a=\varphi(yu)$, with $a=\varphi(xv)$ when $u$ is unmarked.

For fixed $m$ reserve a uniform three-element subset $P\subseteq A$ for tests at destinations, independently of the coloring. Put $I=A\setminus P$ for tests at failures. Thus $M=|I|=m-2\ge1$, and $M\ge11$ at roots. Expectations include the choice of $P$ unless we condition on it. By symmetry $\mathbb E C_P=\mathbb E C_A$, and $\mathbb E C_I=\mathbb E C_A$ when $M\ge2$. Take $l=\lfloor\log\Delta\rfloor$. In the unbounded range take $P=\varnothing$, $I=A$ and $l=\lfloor\min\{\sqrt m,\log\Delta\}\rfloor$. At level $0\le j\le l$ every move must avoid $P$ and use at most $11+2j$ outside colors and, in the unbounded range, $8+j$ inside colors.

An unmarked $u$ succeeds if a move exists and each required color is avoided by some move. Require every color except $a,\eta$ at unbounded roots. For fixed $m$ require each outside $\xi\ne a,\eta$ seen at $u$ or missing there with $a_x(\xi,i)=u$ for all $i\in I$. Let $V$ consist of the direct destinations and those obtained from successful moves. Let $Z^+$ consist of the remaining failures, including the marks. Put $Z=Z^+\setminus\mathcal M$ for fixed $m$ and $Z=Z^+$ otherwise.

Let $V_0$ be the set of retained destinations. Take $V_0=V$ except for fixed $m$, where we omit nondirect destinations whose corresponding $u$ misses an inside color. For fixed $m$ and good $y$, Lemma~\ref{as:concentration} averaged over the second color bounds the expected number of such neighbors per inside color by $(Tp)(y)+O(\sqrt\Delta)$. Hence $\mathbb E|V-V_0|=o(\Delta)$.

For each active blank and $P$, fix a level in the upper half with expected drop in $|Z|$ from the preceding level at most $2\Delta/l$ under the uniform law, by telescoping. Write
\[
    q_{xy}=\Delta^{-1}\mathbb E|V|,\qquad T_{xy}(t)=\Pr(t\in N(y)\setminus Z^+).
\]
At an inactive blank we set $q_{xy}=T_{xy}(t)=0$ and count no failures. At an active blank, $|Z^+|=\Delta-|V|$, whence
\begin{equation}\label{as:survive}
    \sum_t T_{xy}(t)=\Delta q_{xy}-p(y).
\end{equation}

At an active blank, for each failure $u$ put $C_u=\{a,\eta\}$, adding one witnessing forbidden color if $u$ is unmarked and a move exists. Otherwise the witness is empty. Put
\[
    q'=q_{xy},\qquad B_1=\Delta^{-1}\mathbb E|\{u\in Z:\ u\text{ sees its witness}\}|.
\]
Then $B_1\le s-q'$. In the preparation of Section~\ref{sec:partition} with outside $\gamma$, a prefix before either of the last two sweeps uses at most one inside and two outside colors. If it avoids $C_u\cup P$, it can precede a move at the previous level avoiding the old witness. Thus failure persists there unless the witness ceases to be required, possible only for a missing witness at fixed deficiency.

\medskip
\noindent\emph{Colors missing at failures.} An outside color missing at $u\in Z$ is \emph{forced} if it lies outside $C_u$ or is a witness in the fixed range. Let $t_f$ be the expected number of forced colors divided by $\Delta$. For $0\le\beta_0\le1$ put
\[
    p_{\beta_0}=(p-1)_++\beta_0\mathbf1_{\{p>0\}}.
\]
We distinguish the first missing color because at most one absence at a failure can be its witness.

\begin{lemma}\label{as:failure}%
\resultbookmark{Lemma}{Forced colors}%
Each forced color $\xi$ determines its failure $u$. We have $a_x(\xi,i)=u$ for all $i\in I$ at fixed $m$ and all but at most three $i\in A$ at unbounded $m$. At roots $t_f\le t'+o(1)$. Moreover
\[
 \frac1\Delta\mathbb E\sum_{u\in Z}p_{\beta_0}(u)
 \le t_f+\begin{cases}
 o(1)&\text{for fixed }m,\\
 \beta_0(s-q'-B_1)+o(1)&\text{for }m\to\infty.
 \end{cases}
\]
For the marks alone at unbounded $m$ the bound is $t_f+o(1)$.
\end{lemma}
\begin{proof}
Apply Lemma~\ref{lem:free} at $z=u$ with $F=P\cup(C_u\setminus\{a,\eta\})$ at an unmarked failure and $F=\varnothing$ at a mark. Its short reassignment would respect the level bounds. This gives the endpoint assertion outside $C_u$. For a missing witness in the fixed range it follows from the definition of a required color. Two claimants have a common choice of $i$ and hence coincide. A uniform pair of distinct inside colors avoids the exceptions with probability $1-o(1)$ in the unbounded range. At a fixed root take the pair in $I$ and use $\mathbb E C_I=\mathbb E C_A$. Thus $t_f\le t'+o(1)$.

No failure misses $\eta$. At fixed $m$ the expected number of inside absences is $o(\Delta)$ by the choice of the good center and Lemma~\ref{as:concentration}. All outside absences are forced. At unbounded $m$ every absence is forced except possibly the witness, by Lemma~\ref{lem:free}. Count this one first, at cost $\beta_0$. There are at most $\Delta(s-q'-B_1)$ such witnesses in expectation and none at marks.
\end{proof}

\subsection{The main counting estimates}\label{as:bounds}

At an active blank with $x\in\mathcal X\cup\mathcal Y$ put
\[
 V'=\begin{cases}
 \{v\in V_0:\ p(v)\le\log\Delta,\ (Tp)(v)\le\log\Delta\}
                                      &\text{for fixed }m,\\
 V_0                                  &\text{for }m\to\infty,
 \end{cases}
 \qquad \widehat q =|V'|/\Delta .
\]
We count missing colors both at $V'$ and at neighbors of $V'$. If an edge from $V'$ to a neighbor with many possible interchanges uses a color, we can exclude this color from the first count and from most of the second. The key point is that the same $z$ works in both inequalities below. Their weighted sum is then bounded by the larger of its values at $z=0$ and $z=1$. We prove the lemma in Section~\ref{as:jointproof}.

\begin{lemma}\label{new:joint}%
\resultbookmark{Lemma}{A joint bound at destinations}%
Let $0\le K\le g$ and let $b$ be a nonnegative function satisfying
\[
    b\le g L_0,\qquad b\le K L_0+O(1).
\]
With probability $1-o(1)$ there exists $z\in[0,1]$ such that
\begin{align}
 \frac1{s\Delta}\sum_{v\in V'}p(v)&\le 1-z+o(1),\label{new:destination-first}\\
 \frac1{s\Delta^2}\sum_{v\in V'}\sum_{t\in N(v)\setminus\{x\}} b(t)
    &\le (1-z)\widehat q g+\tfrac23 zK+o(1).\label{new:destination-second}
\end{align}
The event and $z$ may be chosen simultaneously for all such functions with $g$ and the additive constant bounded. In particular, for bounded $h\ge0$, on this event
\begin{equation}\label{new:destination-convex}
    \frac{h}{s\Delta}\sum_{v\in V'}p(v)+ \frac1{s\Delta^2}\sum_{v\in V'}\sum_{t\in N(v)\setminus\{x\}} b(t) \le\max\{\widehat q g+h,2K/3\}+o(1).
\end{equation}
\end{lemma}

\medskip
\noindent\emph{Choice of destinations.} In Lemma~\ref{new:joint} fix bounds on $g$ and the additive constant large enough for $L_0$ and the weights used below. At each active blank at $x$, retain the realizations satisfying the lemma simultaneously for those weights. Among the retained realizations at all these blanks choose one maximizing $|V'|$. For this choice put $\pi_x=\mathbf1_{V'}$ and $q=q_x=\widehat q$. Put both equal to zero if there is no such choice. Thus $0\le q\le s$ and $\sum_y\pi_x(y)=\Delta q$.

For fixed $m$ let $e_x$ be the number of neighbors $v$ for which $p(v)$ or $(Tp)(v)$ exceeds $\log\Delta$, divided by $\Delta$. Otherwise put $e_x=0$. Since $|V|/\Delta\le1$, $\mathbb E|V\setminus V_0|=o(\Delta)$, and the exceptional probability in Lemma~\ref{new:joint} is $o(1)$, we have
\begin{equation}\label{as:qerror}
    q_{xy}\le q+e_x+o(1),\qquad \sum_x L(x)e_x=O(m_0 n/\log\Delta)=o(n).
\end{equation}
For the sum, use \eqref{as:sum} and count each excluded vertex at most $\Delta$ times. This also shows that discarding the inactive blanks costs $o(n)$ in sums of bounded quantities averaged over neighbors and weighted by $L(x)$. Thus one chosen set at $x$ controls the expected number of destinations at every active blank $xy$.

\medskip
\noindent\emph{Walks from failures and marks.} The remaining estimates concern roots only. We prove both in Section~\ref{as:failuresection}. For unbounded $m$ take $0\le\alpha\le2/3$ and put
\begin{equation}\label{as:unboundedX}
    c(s)=\frac{4s}{11+3s},\qquad X(s,q')=s\big[1+(u_s+1+c(s))(1-q')\big].
\end{equation}
For fixed $m$ take $0\le\alpha\le1/2$. Choose $B,\omega,R_0$ satisfying the conditions at \eqref{as:pairtests} in Section~\ref{as:failuresection}, including $2B\le3\omega$. The choice depends only on $M=m-2$ and is given in Appendix~\ref{num:all}. Since $s=1-o(1)$, put
\[
    X_f(q')=\left[\alpha(3-\alpha)+\frac{2-\omega}{R_0}\right](1-q') +\frac B{R_0}.
\]
\begin{proposition}\label{as:walkbound}%
\resultbookmark{Proposition}{Walks through failures}%
At an active blank with $x\in\mathcal X$ take $\alpha$ as above and let $0\le\beta_0\le1$. For any deterministic $0\le L'\le\min\{L,\alpha\Delta\}$ put $J'=T^2L'$. Then
\[
    \frac1\Delta\mathbb E\sum_{u\in Z}\big[J'(u)+p_{\beta_0}(u)\big] \le \mathcal B_x(q')+o(1),
\]
where
\[
 \mathcal B_x(q')=
 \begin{cases}
  X_f(q') &\text{for fixed }m,\\
  X(s,q')+\max\{\beta_0,1/4\}(s-q')&\text{for }m\to\infty .
 \end{cases}
\]
\end{proposition}

At the marks there is no witness cost. For $0\le r\le1/3$ put
\[
    J_0(r)=\tfrac83 r+\tfrac{11}6 r^2 .
\]
\begin{lemma}\label{as:marks}%
\resultbookmark{Lemma}{Walks from marks}%
For $s\le1/3$ we have
\[
    \langle J+p\rangle_{xy}\le J_0(s)+o(1).
\]
\end{lemma}

\subsection{The two sums of squares}\label{as:squares}

As in Section~\ref{sec:squares}, we use one square for the ends of walks and one for their intermediate vertices. We leave the choice of constants and all numerical comparisons to Appendix~\ref{num:all}.

For the ends take $W=2-\psi$, where $0\le\psi\le2$ is a function of $p$ with $\psi(0)=0$. For the intermediate vertices take
\[
    I_+=\mathbf1_{\{p>0\}},\quad D_1=\max\{\lambda,d_0-bp\}, \qquad D'=D_1-\lambda TI_+,\qquad D_c=D_1-\lambda I_+,
\]
where $d_0>\lambda>0$ and $b>0$. We count walks with $D'$, but compare the resulting bound with the deficiency using $D_c$. Indeed,
\begin{equation}\label{as:shift}
    \|D'\|^2\le\|D_c\|^2+o(n).
\end{equation}
To see this, use $\|TI_+\|\le\|I_+\|$ and $\sum_x(I_+-TI_+)(x)\le\sum_xp(x)/\Delta=o(n)$. Since $TI_+\le I_+$ wherever $D_1<d_0$, we have $\langle D_1,I_+-TI_+\rangle\le o(n)$, proving \eqref{as:shift}.

For the contributions from $\mathcal Y$ take $\rho>0$ and put
\[
    N_x=\Delta^{-1}R(x)\pi_x\quad(x\in\mathcal Y),\qquad N=\sum_{x\in\mathcal Y}N_x\le TR, \qquad Q=\rho T^2R .
\]
For $x\in\mathcal X$ use $M_x,H_x,J_x$ from \eqref{eq:walkweights} with the chosen $\pi_x$ and the random failure sets $Z_{xy}=Z$. At a chosen destination $y$ we can also use the walks $xyt$ that were not counted as failures. Their weights are
\[
    E_x(t)=\Delta^{-1}\sum_{y\sim x}M_x(y)T_{xy}(t).
\]
Recall that $T_{xy}(t)$ is the probability of $t\in N(y)\setminus Z^+$ at an active blank and is zero otherwise. Hence
\begin{equation}\label{as:three}
    H_x+E_x\le J_x,\qquad \sum_{x\in\mathcal X}M_x\le T\ell .
\end{equation}

Set $v_f=2\rho$. At each root choose weights $v_f\le v_x\le2$, $0<j_x\le v_f$, $0<\mu_x\le1$ depending only on $m,\Delta$, with $v_x=j_x=v_f$ in the fixed range. Put
\[
    P'=\sum_xv_x H_x,\qquad E=\sum_xj_x E_x,\qquad P_0=P'+E/2+Q,\qquad M_\mu=\sum_x\mu_xM_x .
\]
Here and below sums indexed by roots are over $\mathcal X$. We suppress subscripts such as $x$ in $v_x,j_x,\mu_x,q_x$. By \eqref{as:three}, $P_0\le2J$. With $K_0$ as in Lemma~\ref{lem:low} for a constant $c_0>0$, our two expressions are
\begin{equation}\label{eq:frontlarge}
    \mathcal E(W,P_0+K_0)+\mathcal E(D',M_\mu+\lambda N).
\end{equation}
Their sum is at most $\|W\|^2+\|D_c\|^2+o(n)$ by \eqref{eq:square} and \eqref{as:shift}. Thus it will suffice to obtain a contribution of at least $p(x)+W(x)^2+D_c(x)^2-C$ at each $x$, up to errors summing to $o(n)$, for some constant $C<5$. To do this we use the identity $\mathcal E(D,F+K)=\mathcal E(D,F)+\mathcal E(D-F,K)$. We first separate the marks, then count $P'$ and $E$ together.

\medskip
\noindent\emph{Marks.} Since $W-P_0\ge2-2(J+p)$, Lemma~\ref{as:marks} gives $\langle W-P_0\rangle_{xy}\ge2-2J_0(s)-o(1)$ for $s<1/3$. By \eqref{eq:markcommon},
\begin{equation}\label{as:markend}
    \mathcal E(W-P_0,K_0)\ge \sum_{x\in\mathcal T}(\Delta-3d(x))\,Z_0(s_x)-o(n), \quad Z_0(s)=4c_0(1-J_0(s))-c_0^2 L_*(s).
\end{equation}
Here $\mathcal T=\{x:d(x)<\Delta/3\}$ has size $O(n/\Delta)$ by \eqref{as:sum}, and $f_xg_0(s_x)=\Delta-3d(x)+O(1)$.

\medskip
\noindent\emph{Failures.} For roots $x,t$ put
\[
    a_{xt}=\max\{j_t/v_x,\,1-(v_t/v_x-1)_+^2\},\qquad J'_x=\sum_t a_{xt}J_t+T^2R .
\]
By Lemma~\ref{lem:mixed} and \eqref{as:three},
\begin{equation}\label{as:cross}
    (P')^2+P'E+2P'Q\le\sum_xv_x^2 H_xJ'_x .
\end{equation}
Indeed the terms with $H_xH_t$ cover $(P')^2$, those with $H_xE_t$ cover $P'E$ since $v_xa_{xt}\ge j_t$, and the remaining terms cover $2P'Q$ since $v_x\ge2\rho$.

At an unbounded root use $\alpha=2/3$ in Proposition~\ref{as:walkbound}. At a fixed root we may use $0<\alpha_f\le1/2$ provided that for every unbounded root $t$, with $s=d(t)/\Delta$,
\begin{equation}\label{as:cap}
    u_s\max\{j_t/v_f,\,1-(v_t/v_f-1)^2\}\le\alpha_f .
\end{equation}
Indeed $J'_x=T^2L'$ with $L'(t)=a_{xt}\ell(t)+R(t)$, taking $a_{xt}=0$ off the roots. This weight is $o(\Delta)$ in the fixed range and is at most $a_{xt}u_s\Delta$ at unbounded roots.

Choose $0<2a\le v_f$ so that
\begin{equation}\label{as:psi}
    2\psi\le 2aI_+ + v_f(p-1)_+ .
\end{equation}
This is where it helps to count the first missing color separately. We may give a vertex of deficiency two the same value of $\psi$ as one of deficiency three. It will then need no separate count. Taking $\beta_0=2a/v$ gives $2\psi\le v p_{\beta_0}$. With $\mathcal B_x$ from Proposition~\ref{as:walkbound}, put
\[
    \Phi_x(t)=4v(1-t)-v^2\mathcal B_x(t).
\]
At an active blank $\mathbb E|Z|/\Delta=1-q_{xy}+o(1)$. Since $2vW-v^2J'_x\ge4v-v^2(J'_x+p_{\beta_0})$, the proposition gives
\begin{equation}\label{as:failuregain}
    \frac1\Delta\mathbb E\sum_{t\in Z_{xy}} \big[2vW(t)-v^2J'_x(t)\big]\ge\Phi_x(q_{xy})-o(1).
\end{equation}

\medskip
\noindent\emph{Combining the two counts at $xy$.} If $y$ is a chosen destination, the walks in $E_x$ give a second term at this blank. By \eqref{as:survive},
\[
    \frac1\Delta\sum_t W(t)T_{xy}(t) \ge 2q_{xy}-(T\psi)(y)-2p(y)/\Delta .
\]
Multiply by $j\pi_x(y)$ and add \eqref{as:failuregain}. We require
\begin{equation}\label{as:sign}
    t\longmapsto\Phi_x(t)+2jt \quad\text{to be nonincreasing}.
\end{equation}
Thus $\Phi_x(t)+2j\pi_x(y)t$ is nonincreasing whether $y$ is chosen or not. Since its slope is bounded, \eqref{as:qerror} allows us to replace $q_{xy}$ in the sum by $q$, losing at most $O(e_x)+o(1)$ per blank.

Now multiply by $\ell(x)/\Delta$ and sum over $y\sim x$ and over the roots. Inactive blanks and the errors above cost $o(n)$ by \eqref{as:qerror}. The term with $p(y)/\Delta$ costs $O(\ell(x)/\Delta)$ per root by \eqref{new:destination-first}. Using \eqref{as:cross} and $\sum_y\pi_x(y)=\Delta q$ gives
\begin{equation}\label{as:walkgain}
    \mathcal E(W-E/2-Q,P')+\langle W,E\rangle \ge\sum_x\left[\ell(x)(s\Phi_x(q)+2jq^2)-j\langle M_x,T\psi\rangle\right]-o(n).
\end{equation}

\medskip
\noindent\emph{The remaining square at the ends.} We claim that
\begin{equation}\label{as:middle}
    \|E/2+Q\|^2 \le \rho^2\|TR\|^2+ \sum_x\left\langle M_x,\tfrac14j^2qT\ell+\rho jqTR\right\rangle+o(n).
\end{equation}
Indeed, write $(E/2+Q)(t)$ as the sum over $y\sim t$, divided by $\Delta$, of
\[
    \rho(TR)(y)+\sum_x(j_x/2)M_x(y)T_{xy}(t).
\]
Take $T_{xy}=0$ for nonedges. By Cauchy's inequality it suffices to average the squares. The square of the inner sum is at most $(T\ell)(y)\sum_x(j_x^2/4)M_x(y)T_{xy}(t)$ by \eqref{as:three}. Now sum over $t$, using $\sum_t T_{xy}(t)\le\Delta q_{xy}$. Replacing $q_{xy}$ by $q$ costs at most $O(e_x+o(1))\langle M_x,TL_0\rangle$ at each root. This sums to $o(n)$ by \eqref{as:qerror}, since Lemma~\ref{new:joint} with $g=K=1$ gives $\langle M_x,TL_0\rangle=O(\ell(x))$ including the return to $x$.

\subsection{Adding the contributions}\label{as:add}

We now apply Lemma~\ref{new:joint} at the chosen destinations of each vertex. Only the weights in the lemma will change.

\medskip
\noindent\emph{Roots.} Expand $\mathcal E(D'-\lambda N,M_\mu)$ using \eqref{eq:weightedM} and $N\le TR$. Adding this to \eqref{as:walkgain} and subtracting the sum over roots in \eqref{as:middle} gives at least
\[
    \sum_x\left[\ell(x)(s\Phi_x(q)+2jq^2)+ \langle M_x,2\mu D_1-Tb_x\rangle\right]
\]
up to errors summing to $o(n)$, where
\begin{equation}\label{as:bx}
    K=\mu^2+j^2q/4,\qquad b_x=K\ell+\rho jqR+2\lambda\mu(R+I_+)+j\psi .
\end{equation}
Here $R$ in the third term comes from the product with $N$, and $I_+$ from the shift in $D'$.

Choose a bounded $g\ge K$ with $b_x\le gL_0$. Since $b_x\le KL_0+O(1)$ and $D_1\ge d_0-bp$, apply \eqref{new:destination-convex} with $\widehat q=q$ and $h=2b\mu$. Adding the return to $x$, which costs at most $q\ell(x)(Ku_s+o(1))$, gives
\begin{equation}\label{as:primary}
    \frac{\langle M_x,2\mu D_1-Tb_x\rangle}{\ell(x)} \ge (2d_0\mu-Ku_s)q-s\max\{2K/3,qg+2b\mu\}-o(1).
\end{equation}
The contribution per unit of $\ell(x)$ is therefore at least
\begin{equation}\label{as:growA}
    A_x(q)=s\Phi_x(q)+2jq^2+(2d_0\mu-Ku_s)q-s\max\{2K/3,qg+2b\mu\}.
\end{equation}
In this formula we take $s=1$ and $u_s=0$ at fixed roots, since the resulting error is $O(m_0/\Delta)$ per unit.

\medskip
\noindent\emph{Vertices of deficiency from three to twelve.} It remains to count $Q$ and $N$ together. Put
\[
    b_0=\min\{p,12\},\qquad F=2\rho\psi+\rho^2R,\qquad F\le\min\{\sigma b_0,H\},
\]
where $\sigma,H$ are upper bounds to be chosen. Since $\sum_x(1-T^2\mathbf1)(x)\le2\sum_xp(x)/\Delta=o(n)$ and $R$ is bounded, the terms with $Q$ left by \eqref{as:middle} give
\begin{equation}\label{as:auxq}
    2\langle W,Q\rangle-\rho^2\|TR\|^2 =\sum_{x\in\mathcal Y}R(x)[4\rho-(T^2F)(x)]+o(n).
\end{equation}

Fix $x\in\mathcal Y$. We estimate $(TF)(y)$ in two ways. At any good neighbor $y$, vertices corresponding to destinations cost at most $H|V|$ before normalization. The marks and $x$ cost $O(1)$, and all other failures together have expected deficiency at most $\Delta+o(\Delta)$ by Lemma~\ref{as:failure} with $\beta_0=1$. Hence by \eqref{as:qerror},
\begin{equation}\label{as:auxdest}
    (TF)(y)\le\sigma+Hq_{xy}+o(1)\le\sigma+H(q+e_x)+o(1).
\end{equation}
On the chosen set $V'$ we can do better on average. Apply Lemma~\ref{new:joint} with $g=1$, $K=0$ and weight $b_0$. The return to $x$ costs $o(1)$, giving
\begin{equation}\label{as:auxterminal}
    \Delta^{-1}\sum_{v\in V'}(Tb_0)(v)\le q+o(1),\qquad \Delta^{-1}\sum_{v\in V'}p(v)\le1+o(1).
\end{equation}
Using $TF\le\sigma Tb_0$ on $V'$ and \eqref{as:auxdest} on the other good neighbors, we obtain
\[
    (T^2F)(x)\le (1-q)(\sigma+Hq)+\sigma q+O(e_x)+o(1) =\sigma+Hq(1-q)+O(e_x)+o(1).
\]
Here $H e_x$ also covers all neighbors that are not good. The estimate holds with $q=0$ if there is no active blank.

In $\mathcal E(D',\lambda N)$ use $D'\ge d_0-\lambda-bp$ and $N\le TR\le(11/12)Tb_0$. By \eqref{as:auxterminal}, the contribution per unit of $R(x)$ is at least $2\lambda[(d_0-\lambda)q-b]-(11/12)\lambda^2 q-o(1)$. Adding \eqref{as:auxq} and using \eqref{as:qerror} gives
\begin{equation}\label{as:aux}
    2\langle W,Q\rangle-\rho^2\|TR\|^2+\mathcal E(D',\lambda N) \ge\sum_{x\in\mathcal Y}R(x)G(q_x)-o(n),
\end{equation}
where
\[
    G(q)=4\rho-\sigma-Hq(1-q)+2\lambda[(d_0-\lambda)q-b] -\tfrac{11}{12}\lambda^2 q .
\]

\medskip
\noindent\emph{Comparison at a vertex.} For each vertex put
\begin{equation}\label{as:twosquares}
    S_x=R(x)G(q_x)+\ell(x)A_x(q_x)+(\Delta-3d(x))_+ Z_0(s_x),
\end{equation}
omitting terms with zero multiplier. The preceding calculation gives the lower bound $\sum_x S_x-o(n)$ for \eqref{eq:frontlarge}. Indeed, the first two terms of $S_x$ count the walks from $\mathcal Y$ and $\mathcal X$, respectively, and the last is the contribution of the marks in \eqref{as:markend}.

The following lemma is proved in Appendix~\ref{num:all}.

\begin{lemma}\label{as:parameterbound}%
\resultbookmark{Lemma}{Weights for Theorem 2}%
The weights and constants above can be chosen so that for some constant $C<5$, at every vertex $x$ and for every $0\le q_x\le s_x$,
\begin{equation}\label{app:smallcost}
    p(x)+W(x)^2+D_c(x)^2\le C+S_x .
\end{equation}
\end{lemma}

\begin{proof}[Proof of Theorem~\ref{thm:asym}]
With this choice of weights, the upper and lower bounds for \eqref{eq:frontlarge} give $\sum_xS_x\le\|W\|^2+\|D_c\|^2+o(n)$. Summing \eqref{app:smallcost} cancels both squares and yields $\sum_xp(x)\le Cn+o(n)<5n$ for sufficiently large $\Delta$. Thus $\overline d(G)>\Delta-5$.
\end{proof}

\section{Proof of Lemma~\ref{new:joint}}\label{as:jointproof}

At a destination $v\in V'$ we count missing colors at $v$ and at the ends of directed edges $vt$ with $t\ne x$. Usually an outside color contributes at most once at the destinations and at most $|V'|$ times at the terminals. When many absences at $t$ can be changed to inside absences, the color of $vt$ contributes nothing at the destinations and pays for just one such edge. The fraction of these exceptional colors will be $z$ in Lemma~\ref{new:joint}.

\subsection{Two recolorings at destinations}\label{as:recolor}

Suppose every admissible move to $v$ uses a given color. To count such occurrences we look at the neighbor $u$ of $y$ for which $yu,xv$ have the same color.

\begin{lemma}\label{as:masks}%
\resultbookmark{Lemma}{A completion at a destination}%
Suppose $yu,xv$ have the same color $a$ and $i,j\in A$ are distinct. If $u$ misses $i$, then $v$ sees $i$ and the $i$-edge $vt$ cannot end at a vertex missing $j$.
\end{lemma}
\begin{proof}
Suppose the conclusion fails. If $v$ misses $i$, add a pendant edge $vt$ of color $i$. Thus in either case $vt$ has color $i$ and $t$ misses $j$. In particular $t\notin\{x,y,u\}$ since $x,u$ miss $i$ and $y$ sees $j$.

Put $e=\eta$ and erase $xv,yu,vt$. Restrict missing sets to $a,i,j,e$, writing $ai$ for $\{a,i\}$ and so on. In the order $x,y,v,u,t$ these sets contain, respectively,
\[
    (aij,ae,ai,ai,ij).
\]
Add colored pendant edges to make these equalities. We discard all added edges once we have colored the erased edges and $xy$.

For any two colors, the listed vertices missing just one are partitioned by their alternating paths into pairs and singletons, called blocks. An interchange on one path changes the missing sets precisely on its block among the listed vertices.

Start with $a,e$, whose listed ends are $x,v,u$. If $u$ is a singleton, interchange there. Now for $a,j$ the listed ends are $y,v,t$, so at least one is a singleton. Interchange at such a singleton, then give $(xv,xy,yu,vt)$ the colors $(a,j,e,i)$, $(j,a,e,i)$ or $(i,a,e,a)$, respectively.

Otherwise interchange $a,e$ at the singleton $v$ or on the path pairing $v$ with $u$. The sets become $(aij,ae,ie,U,ij)$ with $U\in\{ai,ie\}$. If $U=ie$, consider $j,e$. Some block lies entirely in $\{x,v,t\}$ since only $y,u$ are left. Interchange on this block. The three vertices $x,v,t$ still miss $i$, and $v$ now has a second missing color in common with $x$ or $t$. Use this color on the corresponding edge and $i$ on the other. Give $xy,yu$ colors $a,e$.

If $U=ai$, the listed ends for $j,e$ are $x,y,v,t$. Unless $x,y$ or $v,t$ are paired, interchange on a crossing pair or two singletons, one from each side. Give $yu,xv$ colors $a,i$. Each of $xy,vt$ now has a common absence among $j,e$.

Otherwise no pair crosses, so interchange at $v,t$ together, obtaining $(aij,ae,ij,ai,ie)$. For $i,e$ the listed ends are $x,y,v,u$. Interchange on a block within $\{x,y,u\}$. Now $y$ shares an absence among $i,e$ with $x$ or $u$. Use it on that edge and $a$ on the other. Give $xv$ color $j$ and $vt$ the color among $i,e$ missing at $v$.
\end{proof}

\medskip
\noindent\emph{Two moves from the same blank.} If two moves avoid the same four colors, a single alternating path in $G-x$ will tell us which move to undo first.

\begin{lemma}\label{new:twomove}%
\resultbookmark{Lemma}{Two moves from the same blank}%
Fix a coloring of $G-xy$ as in Section~\ref{sec:partition}. Let $K_1,K_2,L$ be distinct colors in $A$, and let $c\notin A$. Suppose $w_1t_1$ and $w_2t_2$ are distinct edges of color $c$ in $G-\{x,y\}$, where $w_i\in N(x)$ and $K_i\in M(t_i)$ for $i=1,2$. Then for some $i\in\{1,2\}$ every move to $w_i$ uses at least one of $c,K_1,K_2,L$.
\end{lemma}

\begin{proof}
\emph{Assignments at $x$.} Delete $x$ and assign the color of each colored edge $xv$ to $v$. These assignments use distinct colors, each missing at its assigned neighbor in $G-x$. One neighbor is uncovered. We call an unassigned color spare. Covering all of $N(x)$ would give a $\Delta$-edge-coloring of $G$.

Let $r$ be uncovered, $b$ missing at $r$ and $k$ spare. Then $b$ is assigned to some $h$, and the $(b,k)$-path from $r$ ends at $h$. Otherwise we could assign $b$ to $r$ directly, or interchange $b,k$ at $r$ and assign $k$ to $r$. Interchanging on the path and assigning $k$ to $h$ makes $b$ spare and leaves $r$ uncovered and missing $k$. We call this an exchange.

\medskip
\noindent\emph{Finding the common path.} Suppose there are moves to $w_1,w_2$, both avoiding $c,K_1,K_2,L$. Let $q$ be the neighbor assigned $c$ under $\varphi$. For each $i$, separately, make the move to $w_i$ and delete $x$. Now $w_i$ is uncovered and misses a color $e_i$ of the palette, since the number of incident edges at $w_i$ in $G$ colored from the palette has dropped by one. In particular $e_i$ is distinct from $c,K_1,K_2,L$. Exchange $e_i,K_i$ at $w_i$, and let $h_i$ be the neighbor whose assignment changes from $e_i$ to $K_i$. The path avoids $t_i$, since $t_i$ misses $K_i$ and could not be its other end $h_i$. Recolor $w_it_i$ with $K_i$ and transfer $c$ from $q$ to $w_i$.

Since $q$ is uncovered and $L$ is spare, the $(c,L)$-path from $q$ ends at $w_i$. The only change in the subgraph of $G-x$ on these two colors was the removal of $w_it_i$. Hence the original $(c,L)$-path from $q$ traverses $w_it_i$ from $w_i$ to $t_i$. In particular both edges lie on this one path. By symmetry suppose it meets $w_2t_2$ first.

\medskip
\noindent\emph{Undoing the first move.} We free $c$ while preserving the second edge. Perform the construction for $i=1$, leaving $q$ uncovered. Interchange $c,L$ on the tail of the original path starting at $t_1$. This tail may be trivial. It avoids $w_2t_2$ and leaves $t_1$ missing $L$.

Exchange $c,K_2$ at $q$ with $w_1$, then transfer $K_2$ back to $q$. Now exchange $K_2,L$ at the uncovered $w_1$ with $q$. Thus $q$ is assigned $L$, $c$ is spare and $w_1$ misses $L$. The first path avoids $t_2$ and the second avoids $t_1,t_2$, by their missing colors. Hence $w_2t_2$ still has color $c$ and $t_2$ still misses $K_2$.

Recolor $w_1t_1$ with $L$. The subgraph of $G-x$ on $e_1,K_1$ is now exactly as it was just after the exchange at $w_1$ with $h_1$. Reverse that exchange, restoring the assignment $e_1$ at $h_1$. Relative to the coloring just after the move to $w_1$, all remaining changes use only $c,K_2,L$. Keeping these changes, undo the move to $w_1$ and make the move to $w_2$. Both moves avoid all three colors. In particular $q$ is assigned $L$ in place of $c$, and $c$ is spare. As before, exchange $e_2,K_2$ at $w_2$, recolor $w_2t_2$ with $K_2$, and assign $c$ to $w_2$. This covers $N(x)$, a contradiction.
\end{proof}

\subsection{Counting missing colors}

\begin{proof}[Proof of Lemma~\ref{new:joint}]
Recall that $A=M(x)$, $B=M(y)$, $k=|A|=m+1$ and $\eta\in B$. Put $d=d(x)=s\Delta$. We normalize the two counts by $d$ and $d\Delta$, respectively. For fixed $m\ge3$ put $D=P$, the three reserved colors, so $I=A\setminus P\ne\varnothing$. For $m\to\infty$ put $D=A$.

For an outside color $\delta$ missing at $t$, the sweep $\delta,i$ makes $i\in D$ missing there whenever $a_x(\delta,i)\ne t$. Call the absence \emph{eligible} if this holds for more than $|D|/3$ targets $i$. An ineligible absence determines its terminal, since at least two thirds of the paths for $\delta$ end there. Every absence at $y$ is ineligible. For $m\to\infty$ we count inside absences as eligible, since two inside colors can be interchanged off $x$. For fixed $m$ we omit them.

At $v\in V'$ call a missing color, or an edge $vt$ with $t\ne x$, \emph{regular} if some admissible move to $v$ avoids the color in question. A regular outside absence at $v$ is ineligible. Otherwise we could choose an available target avoided by the move, sweep and then make the move, giving a common missing color at $x,v$. Indeed, a move avoids all of $P$ for fixed $m$ and uses only $O(l+1)=o(k)$ colors for $m\to\infty$. In the latter range no destination misses an inside color, since each such color can be avoided.

\medskip
\noindent\emph{The omissions.} Omit $\eta$ and, for fixed $m$, all of $A$, both as missing colors at $v,t$ and as colors of $vt$. For each regular edge fix a move avoiding its color and omit the move palette from the missing colors at $t$. For a nonregular edge omit $a=\varphi(xv)$ from these missing colors. When $m\to\infty$ all remaining incidences are regular, since $a$ is present at $v$ and cannot occur on $vt$.

We estimate omitted absences now and omitted edge colors at the end.

For absences at destinations the expected cost before division is $O_m(D_0)=o(d)$ for fixed $m$, by Lemma~\ref{as:concentration} at $x$, since $p(v)\le\log\Delta<D_0$. For $m\to\infty$ only $\eta$ is omitted. At any given neighbor of $x$ other than $y$, conditional on missing exactly one color of $A\cup\{\eta\}$, this color is uniform in the set. Indeed, the sweeps $i,\eta$ permute the two absences for every $i\in A$. Since destinations see all of $A$, the expected cost is at most $d/(k+1)=o(d)$.

At each $v$ choose one move and, for each avoidable color in its palette, one alternative avoiding that color. These moves suffice for all regular edges at $v$. Their palettes together have size $O((l+1)^2)$. Thus for each possible $v$ the expected number of omissions at small $t$ is $O((l+1)^2 D_0)=o(\Delta)$ by Lemma~\ref{as:concentration}, including at most $D_0$ for $t=y$. At large $t$ the cost per edge is $O(l+1)=o(D_0)$. Since $L_0(t)\ge D_0$ there, the normalized cost is at most $o(1)Y$, where
\[
    Y=\frac1{d\Delta}\sum_{v\in V'}\sum_{t\in N(v)\setminus\{x\}} L_0(t).
\]
Throughout the proof, Markov's inequality shows that normalized costs of expectation $o(1)$ are $o(1)$ with probability $1-o(1)$.

\medskip
\noindent\emph{Nonregular incidences.} Suppose $m$ is fixed and $\gamma$ is nonregular at $v$. By the rule in Section~\ref{as:rules}, $v$ is nondirect, $yu$ has color $a$, $u$ misses $\gamma$, and $a_x(\gamma,i)\ne u$ for some $i\in I$. Choose such an $i$ deterministically. Sweep $\gamma,i$. Now $u$ misses exactly $i$ in $I$ by the choice of $V_0$, and $v$ sees $i$ by Lemma~\ref{as:masks}. Thus if $v$ missed $\gamma$, it still does.

For an edge $vt$ of color $\gamma$ suppose that some sweeps using only a color $j\in P$ and outside colors other than $\gamma,a$ can make $j$ missing at $t$. Then the $\gamma,i$ sweep leaves $vt$ colored $\gamma$. Indeed perform the other sweeps first. They preserve the missing colors in $I$ at $u$, the two edges of color $a$ and the entire subgraph in $\gamma,i$. If $vt$ changed to $i$, then $t$ would miss $j$ on the $i$-edge at $v$, contrary to Lemma~\ref{as:masks}.

In the image of the $\gamma,i$ sweep alone, $u$ determines $i,a$ and hence $v$. Each missing $\gamma$ at $v$, or retained $\gamma$-edge there, now determines the inverse sweep. The expected number of possible $u$ is $O_m(\sqrt\Delta)$ by Lemma~\ref{as:concentration} at the good center $y$. Each resulting $v$ satisfies
\[
    p(v)\le\log\Delta,\qquad \sum_{t\sim v}L_0(t)\le\Delta\log\Delta
\]
by the degree restrictions defining $V'$. Since $d=\Delta-m$, the expected normalized cost in either sum is $O_m(\log\Delta/\sqrt\Delta)=o(1)$. Thus we may omit nonregular absences at $v$ and all nonregular edges admitting the indicated sweeps, irrespective of the number of such sweeps.

\medskip
\noindent\emph{Successive changes of missing colors.} Each edge carries the labels still missing at its terminal after the omissions. We first count eligible labels, then use the edge colors to enlarge the set of labels we can count. Work throughout in the initial coloring. Set $C_0=\varnothing$. At step $j\ge1$ count the eligible labels and those in $C_{j-1}$ on each regular edge. Let
\[
    C_j=\{c:\text{some regular $c$-edge has more than $D_0$ counted labels}\}.
\]
These sets increase. We use only $l+1=o(D_0)$ and $(l+1)D_0=o(\Delta)$.

We claim that $C_j\cap(A\cup B)=\varnothing$ and that each $c\in C_j$ has at least two targets in $P$ for fixed $m$, or a positive fraction of $A$ for $m\to\infty$, with the following property. For each such target $i$ we can make $i$ missing at any specified vertex missing $c$, preserving $A,B$. The sweeps use $c,i$ and at most $j$ further colors. The further colors are outside for fixed $m$ and can avoid any prescribed $O(l+1)$ colors in either range. We prove this for each fixed $j$ as $\Delta$ tends to infinity.

By eligibility or induction each counted label $\delta$ has at least two targets in $P$ or at least $\varepsilon k$ in $A$ for some $\varepsilon>0$, with at most $j-1$ further colors. For inside $\delta$ we may exclude $\delta$ itself. In particular $t\ne y$. No label can be counted on an inside edge. Indeed, this could occur only for $m\to\infty$. Make a second inside color missing at $t$ while avoiding the edge color and the chosen move palette. After the move the fan $vx,vt$ contradicts Lemma~\ref{lem:fan}.

Consider a regular edge $vt$ of outside color $c$ with $N>D_0$ counted labels. For fixed $m$ two of the three targets each work for at least $N/2$ labels, since the total number of choices is at least $2N$. For $m\to\infty$, counting the same pairs gives at least $\varepsilon k/2$ targets each working for at least $\varepsilon N/2$ labels. Discard targets in the move palette, which misses $P$ for fixed $m$ and has size $o(k)$ otherwise.

Fix one of the remaining targets $i$ with the stated number of labels, and choose another such target $i'$. Choose distinct labels $\delta,\delta'$ supporting $i,i'$, respectively, avoiding both targets and the prescribed extra colors. This is possible since $l+1=o(D_0)$. Choose the further colors of the two changes in turn, keeping the two sets of colors disjoint and avoiding $c$, the move palette and the prescribed extra colors.

After both changes make the move to $v$. The $(c,i)$-path from $x$ must end at $t$. Otherwise interchanging $c,i$ at $t$ puts $i$ on $vt$ while $i'$ is missing at $x,t$, contradicting Lemma~\ref{lem:fan} for $vx,vt$. Undo the move and the second change. Neither affects $c,i$, so this path already ends at $t$ after the first change. In particular $c\notin B$, since otherwise it would end at $y$. Every vertex originally missing $c$ still misses it and lies off the path. Sweeping $c,i$ now makes $i$ missing there. Besides $c,i$ we have used only $\delta$ and at most $j-1$ further colors, proving the claim.

In particular no regular absence at a destination can belong to $C_j$. Choose a move avoiding that color, then a target and further colors avoiding the move, to obtain a common absence at the new blank. For a nonregular edge $vt$ of color $\gamma$, any counted absence at $t$ would admit the sweeps in the nonregular incidence count, since we have omitted $\gamma,a$ from consideration as missing labels there and the further colors can avoid both. Thus the same omissions suffice at every step.

\medskip
\noindent\emph{Edges of one color.} Fix an outside color $c$. Orient each regular $c$-edge carrying a counted label in one such direction and choose one such label. We apply Lemma~\ref{new:twomove} twice.

First, each label $\delta$ occurs at most three times. Otherwise take $i,i',L\in D$ distinct, with $i\ne\delta$, avoided by the four moves. Interchange $\delta,i$ off the chain through $x$. At least three of the four distinct terminals now miss $i$, since at most one can be the other end of a protected path. This also holds for inside $\delta$. Two of these terminals lie in different $(i,i')$-chains. Interchange on one of them if necessary to leave one terminal missing $i$ and the other missing $i'$. The chain avoids $x$, which misses both colors. The two moves and the two $c$-edges are preserved, contrary to Lemma~\ref{new:twomove}.

Second, for two distinct labels one belongs to the opposite move palette. Otherwise choose distinct available targets outside both labels and palettes, leaving a third color of $D$ outside the palettes. For fixed $m$ the labels are outside, both moves avoid $P$, and each label has two choices. For $m\to\infty$ we exclude only $O(l+1)=o(k)$ colors. Choose further colors as in the induction, keeping the changes disjoint and avoiding $c$, both palettes and the third color. Again Lemma~\ref{new:twomove} gives a contradiction.

Take one edge per distinct label. If there are $n$ labels, their $n$ palettes therefore cover all $\binom n2$ pairs, each covering only $O(l+1)$. Thus $n=O(l+1)$, and even counting both orientations we have at most $6n$ edges.

At most one directed edge of color $c$ has more than $D_0$ counted labels. On two distinct edges we could choose different labels avoiding the opposite palettes. For opposite orientations both ends are in $V'$. At fixed $m$ their deficiencies are less than $D_0$, and for $m\to\infty$ their remaining absences are regular, ineligible and outside $C_{j-1}$.

\medskip
\noindent\emph{Summing.} Fix a positive integer $H$. Since $|C_H|\le\Delta-k<d$, some $1\le j\le H$ satisfies $|C_j\setminus C_{j-1}|\le d/H$. Put $z=|C_j|/d$. Each remaining absence at a destination is ineligible and outside $C_j$. Each identifies a single vertex, so there are at most $d-|C_j|$ such absences. This gives \eqref{new:destination-first}.

For each $c\in C_j$ charge the full weight of the unique directed edge with more than $D_0$ counted labels. This costs at most $2K\Delta/3+O(1)$ per color. All other counted labels together cost $O_H(gd(l+1)D_0)=o(d\Delta)$, since only outside edge colors occur. Every uncounted label is ineligible and lies outside $C_{j-1}$. It identifies a unique terminal and thus occurs at most $|V'|$ times. As $b(t)\le gp(t)$, the normalized cost of these labels is at most
\[
    g\widehat q(1-|C_{j-1}|/d)\le g\widehat q(1-z+1/H).
\]

It remains to pay for the omitted edge colors. Applying the count just made to $b=L_0$ and paying $\Delta$ for each omitted edge gives $Y\le O(1)+o(1)Y$, so $Y=O(1)$ on the event considered. Thus only $O(d/\sqrt{D_0})$ vertices of $V'$ have more than $\Delta/\sqrt{D_0}$ large neighbors. Omitted edges there cost $o(d\Delta)$, as do those to small terminals.

For the other vertices drop membership in $V'$ and keep only $v\in N(x)\setminus\{y\}$ with at most $\Delta/\sqrt{D_0}$ large neighbors. Fix an omitted color $h$ on $vt$ with $t$ large.

For each $\delta\in M(t)$ interchange $h,\delta$ at $t$ unless the path has an endpoint in $\{x,y\}$. Internal visits preserve $A,B$. In the image the edge $vt$ gives $\delta$ by its new color, so there are at most $d\Delta/\sqrt{D_0}$ successful choices in expectation. For fixed $m$ at most four exceptional endpoints per $\delta$ determine their edges $vt$. For unbounded $m$ only $h=\eta$ is omitted, so $t\ne y$. If $\delta\in A$ the path joining $x,y$ avoids $t$. Otherwise $x$ sees both colors and only the endpoint paired with $y$ can interfere, at most once per outside color. Thus exceptions cost $O(d)$ in both ranges. This proves the required $o(d\Delta)$ bound.

Taking $H$ to infinity sufficiently slowly gives \eqref{new:destination-second}. The exceptional events depend only on the incidence counts, so the bounds hold simultaneously. Maximizing the resulting affine expression in $z$ gives \eqref{new:destination-convex}.
\end{proof}

\section{Walks through failures for Theorem~\ref{thm:asym}}\label{as:failuresection}

Fix an active blank $xy$ at a root $x$, so $m\ge13$. For Proposition~\ref{as:walkbound} take $S=Z$. For Lemma~\ref{as:marks} take $S=\mathcal M$ and $L'=L$. We count the walks $uwt$ in $J'(u)$ for $u\in S$. Put
\[
    z=|S|/\Delta,\qquad T'=C_I/\Delta,\qquad T_f=\frac{\#\{\text{forced colors}\}}{\Delta}.
\]
In both cases count all forced colors in $T_f$, so $\mathbb E T'=t'$ and $\mathbb E T_f=t_f$. For $S=Z$ we have $\mathbb E z=1-q'+o(1)$, since the fixed range omits only $k$ marks. For $S=\mathcal M$ we have $z=k/\Delta$ and no witness cost, so take $B_1=0$ in this count.

In both counts we set aside at most two last edges per first edge $uw$. We pay their full weight at fixed $m$. For $m\to\infty$ we use a further recoloring on four paths.

As in Lemma~\ref{lem:row}, the walks with first edge $uw$ form a row. Write $\beta,\gamma$ for the colors of $uw,wt$ when defined. A test uses a color $\delta$ missing at $t$. Count its first loss in $F_1$ if the initial conversion of an outside absence to an inside absence fails, in $A_1$ if the rest of the preparation fails, and in $A_2$ if the two further sweeps fail to open the row. The letters denote expected counts divided by $\Delta^3$ per blank. We skip a stage if its conclusion already holds.

\subsection{The choice of tests and the preliminary count}

We first bound the weight discarded before testing. Recall that $\Delta^2 J'(u)$ counts each walk $uwt$ with weight $L'(t)\le\min\{p(t),\alpha\Delta\}$. Discard rows whose first edge has the witness color. Indeed, if $b=\max_{t\sim w}p(t)/\Delta>0$, the adjacency lemma gives at most $(1-b)\Delta$ deficient neighbors of $w$. Each such row therefore has weight at most
\[
    \Delta^2(1-b)\min\{b,\alpha\}\le c_\alpha\Delta^2 .
\]
Here we put $c_\alpha=\alpha(1-\alpha)$ for $\alpha\le1/2$ at fixed $m$, and $c_\alpha=1/4$ suffices for all $\alpha$. Thus these rows cost at most $c_\alpha B_1$. Returns to $x$ cost at most $su_s\mathbb E z$, negligible at fixed $m$. Returns to $u$ cost at most $\Delta p(u)$ per failure, negligible by Lemma~\ref{as:failure}. Omit the blank at $w=x$ for $O(\Delta)$ per failure.

Temporarily omit rows with $\beta\in P$ and last colors $\gamma$ in $C_u$ or, at fixed $m$, in $A$. Exclude the same last colors from missing labels $\delta$. At small terminals, boundedly many missing labels common to a row cost $o(\Delta)$ in expectation by Lemma~\ref{as:concentration}, including $O(D_0)$ for $t=y$. At large terminals even $c$ exclusions depending on the edge cost relative error $O(1/D_0)$ for fixed $c$, since $\min\{L'(t),p(t)-c\}\ge(1-c/D_0)L'(t)$.

Draw free entries from $I$, excluding $C_u$ at unbounded $m$. For $w=x$, $w=y$ or $t=y$, test every remaining missing label directly. Each test fails in the table. Indeed a success would change the fixed star at $x$, contradict the fan at $y$, or give a common absence at the ends of $xy$, respectively. Include these losses in the counts below and remove these walks before opening any row. The remaining walks have $x,y,u,w,t$ distinct.

\medskip
\noindent\emph{When two last edges can be prepared together.} Use Lemma~\ref{lem:row} with $z=u$ and forbidden set $P\cup(C_u\setminus\{a,\eta\})$, using only sweeps for openings. In a row not already open, exclude $\delta=\beta$ and apply Lemma~\ref{lem:row}(i). For a given edge $wt$ fix an opening avoiding $\gamma$ if one exists. Exclude its palette from $\delta$.

At each of two terminals we need two missing colors. One label supplies a single inside absence by the first conversion (no sweep for an inside label). The other supplies the full preparation. All four operations must have disjoint palettes.

For $m\to\infty$ call a label $\delta$ \emph{flexible} if preparation can succeed avoiding $C_u$ and the opening even when we forbid any ten additional inside colors other than $\gamma,\delta$.

At fixed $m$ both $\gamma,\delta$ are outside. For each opening, including unchanged rows, pad its inside palette to two members of $I$ throughout. On the $n_0=M-2$ remaining colors let $D_1$ comprise first entries giving the single absence, and join pairs giving full success in at least one order. Call $\delta$ flexible if $|D_1|\ge5$, the graph has at least $n_0$ edges and, when $|D_1|=5$, some edge meets the complement of $D_1$.

\begin{claim}\label{as:samerow}%
\resultbookmark{Claim}{Disjoint preparations}%
Two edges of a row under the same opening cannot each admit two flexible labels with all four distinct and avoiding both edge colors.
\end{claim}
\begin{proof}

For unbounded $m$, reserve the two edge colors and the four labels. At each terminal use one label to obtain a single inside absence and the other for a full preparation. Choose the free colors so that the two preparations at each terminal and those at the other terminal have disjoint palettes. There are at most three inside colors to avoid at the other end and one additional inside color at the same end. These choices are allowed by the ten extra bans. All outside colors are prescribed. Lemma~\ref{lem:row}(ii) now gives a contradiction.

For fixed $m$ choose one label at each end for a single absence and the other for the full table. We need a pair from each graph and an entry from each single list, all disjoint.

Each graph has at least $n_0\ge9$ edges on $n_0$ vertices, hence a matching of size two, since an intersecting family lies in a star or triangle. At most four opposite edges meet both matching edges, so we can choose disjoint pairs. Deleting their four colors leaves distinct representatives for the two lists unless the lists coincide and have size five. We can first choose the two single labels to avoid this exception unless all four lists are the same five-set $D$.

In that case choose an edge meeting the complement of $D$. If no opposite edge avoids it, at most four opposite edges lie in $D$. At least $n_0-4\ge5$ opposite edges meet the complement. Three therefore share an endpoint of the chosen edge. Some edge of the first graph misses that endpoint, so it avoids one of the three. Either way we obtain disjoint pairs using a color outside $D$, leaving two distinct single entries. Lemma~\ref{lem:row}(ii) now contradicts the mark or gives a move at the chosen level avoiding $P$ and the witness.
\end{proof}

\medskip
\noindent\emph{Selecting at most two edges per row.} Retain an edge to a large terminal if every opening avoiding its color admits at least five flexible labels there. If no opening avoids the color this condition holds vacuously. For every other edge choose an opening witnessing the failure of this condition and count all its nonflexible labels. This covers the weight up to boundedly many absences. No opening can avoid two retained colors. Indeed, after excluding the opposite edge color, four labels remain at each end, so we can choose four distinct labels contrary to Claim~\ref{as:samerow}.

Select two retained edges per row, or all if fewer. Inside and $\eta$ rows have at most one, costing $O(\Delta)$ per failure for the $\eta$ row. For any remaining retained edge prepare and use both further sweeps, avoiding the selected colors in missing labels and, for unbounded $m$, in free entries. Exclude $\delta=\beta$. Success would open the row avoiding both selected colors.

For small terminals fix one opening per row, omitting its palette from last colors and missing labels. The former cost $O(D_0)$ per row. Charge all nonflexible tests, covering $p(t)-1$ up to omissions unless two flexible labels exist. Fix one such pair. By Claim~\ref{as:samerow} every other such edge uses a chosen label or ends at a terminal missing one or the first edge color. These exceptions cost $O(D_0^2)=o(\Delta)$ in expectation per possible row by Lemma~\ref{as:concentration}. If no opening exists, prepare and use both further sweeps excluding $\delta=\beta$. Success is impossible.

\medskip
\noindent\emph{The preliminary count.} Let $X_*$ count charged tests $(u,w,t,\delta)$ in expectation divided by $\Delta^3$, each at most once before choosing free entries. We add selected edges later. Average over all of $I$. At unbounded $m$ dropping boundedly many bans costs a factor $1+O(1/k)$, and nonflexible tests succeed only by hitting such a ban, with probability $O(1/k)$. At fixed $m$ nonflexible tests lose with probability bounded away from zero. A short list loses at least $M-6$ first entries. A failed graph condition leaves at most $\max\{M-3,10\}$ successful pairs among $\binom{M-2}2$.

At the last two stages we save a term proportional to $T'$. To use it for the first loss we will give outside labels extra weight. In the unbounded range allow a bounded nonnegative Lipschitz function $\theta=\theta(z)$, with uniform Lipschitz constant. Give a test weight $1+\theta$ when $\delta$ is outside and weight one otherwise. For fixed $m$ take $\theta=0$. Denote the resulting losses at the last two stages by $A_i(\theta)$, so $A_i(0)=A_i$.

At fixed $m$ let $t_e$ be the expected number, divided by $\Delta$, of outside colors $\xi$ for which some $u$ satisfies $a_x(\xi,i)=u$ for exactly $M-1$ entries $i\in I$. Put $\varepsilon_0=2t_e/M$ in this range and $\varepsilon_0=0$ otherwise. We claim
\begin{align}
 F_1&\le s\mathbb E z+o(1),\qquad
 A_2(\theta)\le\mathbb E[(1+s\theta)(s-T')]+o(1),\label{as:loss1}\\
 A_1(\theta)&\le\mathbb E[z(1+s\theta)(s-T')]+\varepsilon_0+o(1).
 \label{as:loss2}
\end{align}
The factors $z$ and $1$ reflect the number of choices left for $u$ when a terminal is lost. There are at most $s\Delta$ outside colors among the $\Delta$ choices of $\delta$, which accounts for $1+s\theta$.

For $F_1$ the first loss probability for outside $\delta$ is $f_{\delta t}$ on $I$. There are at most $z\Delta^2$ tests per $\delta,t$ and $\sum_t f_{\delta t}\le1$.

For $A_1$ fix $\gamma,\delta$ and the entries. The lost terminal recovers $w$ by the $\gamma$-edge or $\lambda$-edge according to stage, leaving at most one inverse per $u$. For marks take $H=k$ in Lemma~\ref{as:sweeps}. For all failures the prefix observation in Section~\ref{as:rules} allows $H$ to be the preceding level's failure count, apart from missing witnesses treated below. In either case $H=z\Delta$ up to expected error $o(\Delta)$. Sum over $\delta$ for each outside $\gamma$, using the fact that inside $\delta=\lambda$ supplies a uniform first entry.

For $A_2$ fix $\beta,\gamma,\delta$ and the entries. The lost terminal recovers $w$ by $\lambda$ and $u$ by $\beta$. Take $H=1$ with at most $\Delta^2$ pairs $\gamma,\delta$ per outside $\beta$. Within each membership pattern, summing the labels makes $(\mu,\lambda)$ uniform over ordered distinct pairs even for prescribed entries. In both counts we bound inverses before dropping restrictions. Thus the intermediate law is uniform and Lemma~\ref{as:sweeps} supplies the factor $s-T'$ up to $o(1)$.

At fixed $m$ a prefix for $A_1$ uses only $\lambda$ inside. If a missing witness $\xi$ ceases to be required, then in the image $a_x(\xi,i)=u$ for $i\in I\setminus\{\lambda\}$ but $a_x(\xi,\lambda)\ne u$. Thus $\xi$ is counted in $t_e$ and determines $u,\lambda$. Bounding each of the two endpoint indicators by one and averaging $\lambda$ gives $\varepsilon_0$.

It remains to justify evaluating $\theta$ just before the sweep being counted, so we can include the weight in $H$. Only $S=Z$ in the unbounded range needs attention. In a uniform inside-outside sweep each failure persists at the preceding level unless the sweep hits $C_u$. By invariance and the choice of level, the mean absolute change in $z$ is at most
\[
    2\left(2/l+3/k+3/(\Delta-k)\right).
\]
It is also at most $s$, since $1-s\le z\le1$. The smaller bound is $o(1)$ uniformly, and the same holds for the change in $\theta$. For prescribed labels every intermediate coloring is uniform. Bound inverse multiplicities by $\Delta$ for $A_1$ and by one for $A_2$ and extend the absolute errors to all labels within each membership pattern. Each sweep then uses a uniform pair, so the bounded number of sweeps costs $o(1)$ after normalization.

\medskip
\noindent\emph{Omitted colors.} We justify two omissions made before testing. First we need only a rough bound. Take $L'=L$ and $\theta=0$, allowing $\Delta$ per selected edge and $\Delta^2$ per omitted last color or reserved row per failure. Every test counted in $X_*$ has loss probability bounded away from zero. Thus \eqref{as:loss1} and \eqref{as:loss2} give $X_*=O(1)$. Absorbing relative errors at large terminals gives $\mathbb E\sum_{u\in S}J(u)=O(\Delta)$. For fixed $m$ this holds even conditional on $P$ with constants depending on $m$, by allowing $\Delta$ choices of $u$ in $A_1$ and dropping all savings from linkage.

We may omit any bounded number of last colors at each failure, even if they depend on the coloring. To see this, let $M_u$ count oriented edges $wt$ with $w\sim u$ and $t$ large. Each contributes at least $D_0-1$ to $\Delta^2 J(u)$, so $M_u\le\Delta^2J(u)/(D_0-1)$. Let $Y_{ij}$ count these edges of color $i$ with $t$ missing $j$. The proof of Lemma~\ref{as:concentration} gives, for a fixed $u$,
\[
    Y_{ij}\le Y_{ji}+\Delta^{2/3} \quad\text{for all }i\ne j
\]
except with probability $O(\Delta^{-6})$. Indeed a terminal is counted only as a chain endpoint and $Y_{ij}+Y_{ji}\le2\Delta$. Summing over $j$ and using $\sum_jY_{ji}\le M_u$, we see that any one last color costs at most $M_u+\Delta^{5/3}+\Delta D_0$, including small terminals. On the exceptional event use $\Delta^2$. Summing over failures gives $o(\Delta^3)$ as required.

For fixed $m$ we must also omit rows with $\beta\in P$. Fix such a $\beta$ and put $l=\lfloor\log\Delta\rfloor$. There are $O_m(\Delta/l)$ failures with $J(u)>l$ in expectation. Their rows of color $\beta$, and those with $(TL)(w)<\Delta/l$, cost $O_m(\Delta^3/l)$ altogether. The remaining rows lie in the deterministic list
\[
    u\in N(y),\quad J(u)\le l,\quad w\sim u,\quad (TL)(w)\ge\Delta/l,
\]
of size at most $\Delta l^2$, since $\sum_{w\sim u}(TL)(w)=\Delta J(u)$. By Lemma~\ref{as:concentration}, with probability $1-o(1)$ each listed $w$ has at least $\Delta/(2l)$ neighbors $t\ne x,y$ missing $\beta$. Indeed the mean over colors is at least $(TL)(w)-2$, and a union bound suffices.

If $uw$ has color $\beta$, interchange $\beta,\gamma=\varphi(wt)$ on the path starting $t,w,u$ unless it ends at $x$ or $y$. Each exceptional endpoint determines $w,u$ for fixed $\gamma$. In the image $uw$ gives $\gamma$ by its new color and $w$ gives $t$ by $\beta$. Thus there are at most $\Delta l^2+4\Delta$ triples in expectation, giving $O(l^3)+o(\Delta)$ rows as required.

\subsection{Selected edges and the final count}

The following consequence of Lemma~\ref{lem:forkcommon} allows us to use four rows at once when $m\to\infty$.

\begin{lemma}\label{lem:arms}%
\resultbookmark{Lemma}{Four paths with common missing colors}%
In a partial coloring with $xy$ blank, suppose that $x$ sees just one color $e$ of a set $D$ and that $e$ is the only color of $D$ missing at $y$. Suppose $yu,uw_i,w_it_i$ for $1\le i\le4$ are colored in $D$, with all nine edge colors distinct. The four middle vertices $w_i$ are distinct and no $t_i$ is a middle vertex. All $w_i,t_i$ are outside $\{x,y,u\}$. If six colors in $D$ are missing at all the terminals and are different from the nine edge colors and $e$, then one can color $xy$ using only colors of $D$ and leaving all other blanks in place.
\end{lemma}
\begin{proof}
Suppose no such coloring exists. Write $c_i=\varphi(w_it_i)$. By Lemma~\ref{lem:forkcommon} all terminals are distinct. Fix two of the six colors, $\lambda,\mu$. For each $i$ the $(c_i,\lambda)$-path from $t_i$ contains at most one other terminal, since it would be an endpoint. The same holds for $\mu$. Thus at most eight of the twelve ordered pairs $i,j$ are excluded by requiring the $(c_i,\lambda)$-chain at $t_j$ to avoid $t_i$ and the $(c_j,\mu)$-chain at $t_i$ to avoid $t_j$. Interchange on these two disjoint color pairs. The two paths and $yu$ retain their colors. The missing sets at $x,y$ stay fixed since every pair involving $e$ links $x$ to $y$, and $x$ misses both colors of any other pair. The two terminals now miss one another's last colors and still share at least four absences, contrary to Lemma~\ref{lem:forkcommon}.
\end{proof}

We now include the tests on selected edges in $X_*$ and their first losses in $F_1,A_1,A_2$ in the unbounded range only. The bounds \eqref{as:loss1} and \eqref{as:loss2} still hold, since the inverse counts used all available labels and each test is charged at most once. At fixed $m$ we continue to pay for these edges directly.

\medskip
\noindent\emph{Restoring the last edge.} For $m\to\infty$ test the selected edges with $\beta\ne\eta$ by the table, adding the two further sweeps if $\beta\notin A$. Omit $\delta=\beta$ and avoid $\beta$ in free entries in inside rows, costing $O(1+\Delta/k)$ per edge over at most $2\Delta^2$ edges per blank.

There is one difficulty in applying Lemma~\ref{lem:arms}. When the second further sweep opens the row, \eqref{as:opened} puts the outside color $\beta$ on $wt$. We must replace it by an inside color while preserving the new color of $uw$. Fix $\varepsilon>0$ and consider $p(t)\ge\varepsilon\Delta$. For fixed $\beta$ consider pairs $(t,\lambda)$ with $t$ seeing $\beta$, missing $\lambda$ and off the protected $(\beta,\lambda)$-component. Given a set $D$ of at most 100 colors containing $\lambda$ but excluding $\beta$, choose inside $\nu\notin D$. Obtain an absence of $\nu$ at $t$ directly or by sweeping $\xi,\nu$ for a missing outside $\xi\notin D\cup\{\beta\}$, even if both are missing. Then sweep $\beta,\nu$ to put $\nu$ on $wt$. Call the pair exceptional if some such $D$ blocks every restoration.

There are $O_\varepsilon(1)$ exceptional pairs for fixed $\beta$ and coloring. A terminal occurs with at most 100 labels, since another label outside a witnessing $D$ could be used directly. Keep one pair and its witness per terminal. A terminal missing at least $\varepsilon\Delta/2$ inside colors has at least $\varepsilon\Delta/3$ available choices, each blocked by a protected path and therefore common to at most one terminal. There are at most $3/\varepsilon$ such terminals. Each other terminal has at least $\varepsilon\Delta/3$ available outside absences and $k/2$ available inside entries. A pair $(\xi,\nu)$ cannot occur on three lists. The common first sweep supplies the absence at all but at most one terminal, preserving the $\beta$-edges, and the second succeeds at all but at most one survivor. Counting pairs gives at most $12/\varepsilon$ further terminals.

Let $H_\beta(\lambda)$ count exceptional terminals for this label. For fixed entries run the full sequence, including both further sweeps, under the uniform law. The image terminal recovers $w$ by $\beta$ and $u$ by $\lambda$, giving at most $\mathbb E H_\beta(\lambda)$ after restrictions are dropped. By invariance for each fixed sequence, summing labels and averaging free entries within each membership pattern of $\gamma,\delta$ makes $\lambda$ uniform on $A$, even when prescribed. The total cost is $O_\varepsilon(\Delta^3/k) =o(\Delta^3)$.

\medskip
\noindent\emph{Finding four paths.} Call a successful table usable in an inside row, and an opening usable in an outside row if it occurs on the first further sweep or gives a nonexceptional pair on the second. At one failure consider selected paths with $p(t)\ge\varepsilon\Delta$ and at least $\varepsilon\Delta$ expected usable successes, summing over $\delta$ and averaging only free entries. We claim that any such family with disjoint sets $\{\beta,\gamma\}$ has size $O_\varepsilon(1)$.

Otherwise take arbitrarily many paths of the same membership pattern of $\beta,\gamma$ and with at least $\varepsilon\Delta/2$ expected successes from the same type of $\delta$. For inside $\delta$ each path offers at least that many inside absences. For outside $\delta$ it offers at least $(\varepsilon\Delta/2)(k-O(1))$ pairs of an outside absence and a first free inside entry giving an inside absence. Sample six distinct inside colors in the first case, or six pairs without repetition on either side in the second. The probability of accepting all six is bounded below in terms of $\varepsilon$, since each preceding pair removes at most $\Delta+k$ choices. Thus a common list works on arbitrarily many paths. Delete those meeting the list in their fixed colors, at most twelve. Take four paths with no terminal an opposite middle vertex. Indeed each terminal conflicts with at most one middle vertex, so some middle vertex is hit by at most one terminal. Select its path, discard it and its at most two neighbors, and repeat.

For outside absences perform the six common first sweeps to create six common inside absences. Choose usable tests on all four paths in the original coloring avoiding the list, other fixed colors and earlier tests. Each extra ban removes at most one $\delta$ and $O(\Delta/k)$ expected successes through free entries. For each second-sweep opening choose a restoration in its own image, banning $C_u$, the list, all four test palettes and earlier restorations except its own $\beta$. These fewer than 100 colors include $\lambda$. Operations on different paths and the common sweeps have disjoint palettes and commute even at repeated terminals. The eight path colors are distinct inside colors other than $a$, with all six common absences preserved.

Erase $xv$ if unmarked. Among these fourteen inside colors and $a,\eta$, $x$ sees only $\eta$ and $y$ misses only $\eta$. Lemma~\ref{lem:arms} completes a mark or gives a move avoiding the witness. This contradicts failure since the palette size is bounded and both level bounds diverge.

Take a maximal family as in the claim. Its bounded union of colors hits every such path. A hit in the spoke costs $O_\varepsilon(\Delta)$ per failure for the selected edges, and a hit in the last color costs $o(\Delta^3)$ in total by the adaptive omission estimate. For the other selected edges the successes and the omitted weights below $\varepsilon\Delta$ cost $O(\varepsilon\Delta^3)$ apart from the exceptional pairs already counted. Let $\varepsilon$ tend to zero after the limit. We obtain in the unbounded range
\begin{equation}\label{as:unboundedtests}
    X_*\le F_1+A_1+A_2+o(1),\qquad \Delta^{-1}\mathbb E\sum_{u\in S}J'(u) \le X_*+su_s\mathbb E z+B_1/4+o(1).
\end{equation}
Here we absorb the $O(1/k)$ fraction at nonflexible tests on the left using the rough loss bounds. At fixed $m$ charge at most $2\alpha\Delta$ per row over at most $\Delta$ rows per failure, giving
\begin{equation}\label{as:fixedselected}
    \Delta^{-1}\mathbb E\sum_{u\in Z}J'(u) \le X_*+2\alpha(1-q')+\alpha(1-\alpha)B_1+o(1).
\end{equation}

\begin{proof}[Proof of Proposition~\ref{as:walkbound}]
\emph{Unbounded deficiency.} The identity \eqref{as:pairidentity} suggests choosing the extra weight so that we can convert the first loss probability $f_{\delta t}$ to its square. Put
\[
    h=\frac4{11+3s},\qquad \theta=\frac{hz}{1+z},\qquad B(z)=(1+z)(1+s\theta)=1+(1+sh)z .
\]
This choice keeps $B$ affine in $z$ and gives
\begin{equation}\label{as:theta}
    z(1+\theta)^2\le4\theta B(z).
\end{equation}
Indeed, $4h(1+s\theta)-(1+\theta)^2$ is concave in $\theta$. It is nonnegative at $0$ and equals $(1-s)(7+9s)/(11+3s)^2$ at $h/2$, the upper bound on $\theta$. By \eqref{as:loss1} and \eqref{as:loss2},
\begin{equation}\label{as:twoX}
    A_1(\theta)+A_2(\theta)\le\mathbb E[B(z)(s-T')]+o(1).
\end{equation}

To recover $X_*$ we must add the weighted first losses and subtract $\theta$ per outside test. This incurs only $o(1)$ error since $\theta$ is bounded and the unweighted successes have total normalized cost $o(1)$ by \eqref{as:unboundedtests}. For a nonforced $\delta$ with first loss probability $f=f_{\delta t}$ after dropping the bans, \eqref{as:theta} gives
\[
    z\big((1+\theta)f-\theta\big)\le B(z)f^2 .
\]
Indeed the quadratic obtained by transposing has nonpositive discriminant. For a forced color use $(1+\theta)f-\theta\le f$. For each $\delta,t$ there are at most $z\Delta^2$ tests. Use this bound on the positive part of the net charge. Since $\sum_t f_{\delta t}\le1$ and each forced color is linked with probability $1-O(1/k)$, \eqref{as:pairidentity} bounds the net first loss by
\[
    \mathbb E[B(z)(T'-T_f)+zT_f]+o(1).
\]
All previous errors remain negligible since the weights are bounded. Adding \eqref{as:twoX} cancels the terms in $T'$. Since $B(z)-z\ge1$ and $sh=c(s)$, we obtain
\begin{equation}\label{as:Fout}
    X_*\le s\big[1+(1+c(s))\mathbb E z\big]-t_f+o(1).
\end{equation}
For $S=Z$ we have $\mathbb E z=1-q'$. By \eqref{as:unboundedtests} the walk count is at most $X(s,q')+B_1/4-t_f+o(1)$. By Lemma~\ref{as:failure}, adding the contribution of $p_{\beta_0}$ cancels $-t_f$ and leaves at most
\[
    B_1/4+\beta_0(s-q'-B_1)\le \max\{1/4,\beta_0\}(s-q'),
\]
since $0\le B_1\le s-q'$. This proves the unbounded case.

\medskip
\noindent\emph{Fixed deficiency.} Recall that $M=m-2\ge11$. For each test we need a common lower bound $R_0$ on the weighted sum of its losses and the saving from linked pairs. The three inequalities below correspond to a compulsory loss, too few successful pairs, and a short list of first entries. The extra condition $2B\le3\omega$ will also cover a list of size five containing every successful pair.

Choose $0\le\omega\le1$ and $2/(M-2)\le B\le1$ with $2B\le3\omega$. Put
\[
    \gamma=1+B,\qquad C_M=\frac{(M-3)(M-4)}{M(M-1)}.
\]
For $0\le f\le M$ integral let $y_f=f/M$ and $w_f=(1-\omega)y_f+\gamma f(f-1)/[M(M-1)]$. Choose a positive $R_0$ bounded away from zero and satisfying
\begin{equation}\label{as:pairtests}
\begin{aligned}
 R_0&\le w_f+B(1-y_f),\\
 R_0&\le w_f+C_M+\left(\frac2{M-1}-1\right)y_f,\\
 R_0&\le w_f &&(f\ge M-6).
\end{aligned}
\end{equation}

For a charged test put $\xi=\delta$, $f=Mf_{\xi t}$ and $h_f=f(f-1)/[M(M-1)]$. Write $y_f,a_1,a_2$ for the loss probabilities at the three stages with a uniform ordered pair of distinct entries of $I$. We credit the test with
\[
    D_{\xi t}=h_f+B h_f\mathbf1_{\{\xi\text{ nonforced}\}} -\tfrac2M\mathbf1_{\{f=M-1\}} .
\]
Here $D_{\xi t}\ge h_f$, since a forced color has only $f=0,M$ and $B(M-2)\ge2$. We claim that
\[
    R_0\le (1-\omega)y_f+a_1+B a_2+D_{\xi t}.
\]
Indeed $R_0\le B\le1$ by the first test at zero. For $f=M$ we have $D_{\xi t}\ge1$, and for $f=M-1$ we have $D_{\xi t}=[(1+B)(M-2)-2]/M\ge B$. Otherwise the right side equals $w_f+a_1+B a_2$.

If loss is compulsory, $a_1+a_2=1-y_f$ and the first line of \eqref{as:pairtests} applies. Otherwise the test is nonflexible. A list of at most four first entries after padding gives $f\ge M-6$, so use the third line. In the remaining cases let $e$ count edges in the graph of successful pairs. Then
\[
    M(M-1)(y_f+a_1)\ge(M-2)(M-3)-2e+2f .
\]
Indeed at most $2e$ ordered pairs avoiding the two padded colors succeed in the table. Each losing first entry has at least two additional partners giving a pair containing a padded color. For $e\le M-3$ this gives the second line of \eqref{as:pairtests}. Otherwise all edges lie in a list of size five, so $e\le10$ and $f\ge M-7$. Only $f=M-7$ remains, since the third line covers larger $f$. Now the count gives $M(M-1)a_1\ge5f$, while
\[
    M(M-1)(w_{f+1}-w_f) =(1-\omega)(M-1)+2(1+B)f\le5f
\]
by $M-1\le3f$ and $2B\le3\omega$. Hence $w_f+a_1\ge w_{M-6}$, and the third line applies again.

For fixed $\xi,t$ there are at most $\Delta|Z|$ tests. In summing $D_{\xi t}$ use this bound for $h_f$ and the coarser $\Delta^2$ for $D_{\xi t}-h_f\ge0$. Since $\sum_{\xi,t}h_f=C_I$ and each forced color contributes one to $C_I$, the normalized sum is at most
\[
    \mathbb E[zT']+B(t'-t_f)-2t_e/M.
\]
Thus the corrections in \eqref{as:loss2} cancel, and \eqref{as:loss1} gives
\[
    R_0 X_*\le (2-\omega)(1-q')+B-Bt_f+o(1).
\]
Divide by $R_0$ and use \eqref{as:fixedselected} with $B_1\le1-q'$. The two allowances per row and the witness cost together give $[2\alpha+\alpha(1-\alpha)](1-q')=\alpha(3-\alpha)(1-q')$. Since $p_{\beta_0}\le p$, Lemma~\ref{as:failure} adds at most $t_f+o(1)$, which is covered by $Bt_f/R_0$.
\end{proof}

\begin{proof}[Proof of Lemma~\ref{as:marks}]
For $r=s\le1/3$, Lemma~\ref{as:failure} gives $\langle p\rangle_{xy}\le t_f/(1-r)+o(1)$. Take $S=\mathcal M$ in the preceding count. Since $z=k/\Delta=1-r+1/\Delta$ is deterministic, the bound before \eqref{as:Fout} gives $X_*\le rB(z)-t_f+o(1)$. There is no witness charge and returns to $x$ cost at most $2rz/3$. Add this cost and divide by $z$. Using $B(z)=1+(1+rh)z$, the part independent of $t_f$ is at most
\[
    \frac{2r}3+r\left(1+\frac1{1-r}+rh\right) =\frac83r+\left(\frac1{1-r}+\frac4{11+3r}\right)r^2 \le J_0(r)
\]
up to $o(1)$. The coefficient of $r^2$ increases to $11/6$ at $r=1/3$. The remaining term $-t_f/z$ cancels the bound for $\langle p\rangle_{xy}$ up to $o(1)$.
\end{proof}

\appendix

\section{Choice of the weights for Theorem~\ref{thm:uniform}}\label{sec:numbers}

To prove Lemma~\ref{lem:num} take
\[
    W_0=\frac{29}{10},\quad Y_0=\frac74,\quad a=\frac2{11},\quad c=\frac{11}{40},\quad c_0=\frac12,\quad v_{\max}=\frac{11}{12}.
\]
For $m\le11$ only $b_m$ contributes. The function $B_{\mathrm u}(m)-3(m-2)_+/8$ is convex on $[0,2]$ and $[2,11]$, and is negative at $0,2,11$. For $m\le2$ we have $b_m=0$. For $3\le m\le11$, $s\ge2/3$ and Lemma~\ref{lem:short} gives
\[
    b_m\ge (m-2)\tfrac23(2cY_0-5c^2)>\tfrac38(m-2).
\]
This proves the inequality for $m\le11$.

For $m\ge12$ put
\[
    \Phi=P_x+Q_x,\qquad M=b_m-\tfrac{41}{16}-(W_0-am)_+^2 .
\]
Using \eqref{eq:split} and $11+Y_0^2-23/2=41/16$, the difference between the two sides of the lemma is
\[
    M+\ell(x)(\Phi-1)+(\Delta-3d(x))_+\big(\tfrac23-s\big).
\]
Thus, after multiplication by $u$ when $s<1/3$, our two targets are
\begin{align}
 (2/3-11u)(\Phi-1)+(1-3s)(2/3-s)+uM&>0
      &&(s<1/3),\label{eq:lowtarget}\\
 (m-11)(\Phi-1)+M&>0
      &&(s\ge1/3).\label{eq:hightarget}
\end{align}

\subsection{Choice of weights and the estimate at the marks}

Recall that $s=d(x)/\Delta$, $m=p(x)$ and $u=1/\Delta$. We take $\mu_x=2c\lambda$. Below $4/9$ we keep $v$ constant to use the estimate at the marks. Above $4/9$ we keep $sv$ constant, since this is the factor multiplying the contribution from failures in \eqref{eq:Qroot}. Specifically, put
\begin{equation}\label{eq:bands}
 (v,\alpha)=
 \begin{cases}
 (11/12,\,2/3)&s\le4/9,\\
 (2a/s,\,\min\{2/3,1-2s/3\})&s>4/9.
 \end{cases}
\end{equation}
Take $\lambda=3/5$ in the first case. In the second take $\lambda=1$ for $m\ge18$ and $\lambda=5/6$ otherwise. Since $1-5u\ge s$ and $1-5u\ge31/36$, we have $v(1-5u)\ge2a$ in either case.

It remains to check the second inequality of \eqref{eq:rootcap}. Only $s>1/2$ needs attention. Put $b=1-11u\ge s$ and $w=s_t$. For $w\ge s$ we have $u\ell(t)=b-w\le b-2s/3$. For $4/9<w<s$ we may assume $s/w<2$, since otherwise $a_{xt}=0$. Completing the square in $1/w$ gives
\[
    a_{xt}u\ell(t)=(b-w)\big[1-(s/w-1)^2\big] \le b-s+\frac{s^2}{4b}\le b-\frac{2s}3 .
\]
Finally, for $w\le4/9$ we have $v_t/v_x\ge5s/2$. Since $2/3-11u\ge1/3$ and $(5s/2-1)^2\ge2s-1$, we obtain
\[
    (1-a_{xt})(2/3-11u)\ge (2s-1)/3 .
\]
This proves \eqref{eq:rootcap}.

\medskip
\noindent\emph{The estimate at the marks.} Here $s\le1/3$. We separate the limiting value of the bound on $J_M$ from the correction needed for finite $\Delta$. We show
\begin{equation}\label{eq:jmupper}
    J_M\le j(s)-11u,\qquad j(s)=\tfrac23(1+2s)+\tfrac87\left(s+\frac{s}{1-s}\right).
\end{equation}
The reason for retaining $11u$ is that $4v_{\max}\cdot11>40$, so it absorbs the term $40/\Delta$ in Lemma~\ref{lem:low}.

Write $x_0=1-s$, $t=1/m$, $u=x_0t$ and $Q=\tfrac87(1+1/x_0)$. Here $x_0\ge2/3$, $t\le1/24$ and $H=x_0(1+t)$. In \eqref{eq:failN} we have $n_0=m$, $T_1=1$ and may replace $T_2$ by $4$ since $r(s-3u)\ge0$. We have $\epsilon_1\le29ru$, since
\[
    \frac{HF_1}{u}\le14+36t,\qquad \frac{(s-3u)F_2}{u}\le(1/2-3t)(30+7t)\le15-36t,
\]
by $24/(1-t)+8/(1-3t)\le36$ and $6/(1-t)\le6+7t$. We also have
\[
    \omega(1-2u)\le1+u,\qquad \omega'f/H\le 1/x_0-2u,\qquad (1-\sigma)^{-1}\le\tfrac87+2u .
\]
The first follows from $3u\ge2t$. For the second use $(1-3t)(1+t)-f\ge t(5x_0-2-9/24)\ge2x_0^2t$. For the third, the chord of the convex function $(1-\sigma)^{-1}$ on $[0,1/24]$ lies below $8/7+4t/3$. Thus
\[
    N_1\le r(1+1/x_0+28u)(8/7+2u)\le r(Q+37u+56u^2).
\]
Substitute in $J_M=A_1+ru/H+N_1$, using $2k/(m-6)\le2+28u$ and $r/H\le3s/2$. We obtain
\[
    \frac{j(s)-11u-J_M}{u}\ge 2Q+\tfrac23-\tfrac{37}2s+(52-84s)u>0 ,
\]
since the first three terms decrease with $s$ and are positive at $1/3$. This proves \eqref{eq:jmupper}.

Put $z=s/(1-2s)$. By Lemma~\ref{lem:low} and \eqref{eq:jmupper}, to prove \eqref{eq:marktarget} it suffices to show
\[
    W_0-v_{\max}j(s)- \frac14\left[3-z-2z^3+\frac1{16}+\frac98(1-6s)_+^2\right] \ge 1-s.
\]
For $s\le1/6$ omit the positive contribution of $z+2z^3$. The remaining left side is concave. Substitution at $0$ and $1/6$ gives the inequality.

For $s\ge1/6$ let $F(z)$ be the difference of the two sides, where $s=z/(1+2z)$. Then $F$ is convex on $[1/4,1]$. Indeed, the terms in $z/(1+2z)$ and $z/(1+z)$ have negative coefficients and the cubic has positive coefficient. Direct substitution gives $F(4/7)>1/30$ and $0<F'(4/7)<1/20$. The tangent there is positive on the whole interval. This proves \eqref{eq:marktarget}.

\subsection{The comparison at a root}\label{num:aroots}

Put $\beta=\min\{1-s,2/3\}$ and $t=1/m$, so that $u=(1-s)t$. Since $w_x=b+\lambda\ell$, \eqref{eq:destcost} gives
\[
    D_{w_x}\le D:=r(H+e_ku)+\frac{k}{k-8}r\big((s-3u)D_k+\theta_k q\big) +q\big[20u+\lambda(\beta+2/3-22u)\big].
\]
We use $\widehat\alpha=1-2s/3$ when $s>4/9$, keeping $2/3$ otherwise. Replacing $\alpha$ by $\widehat\alpha$ in $X(q)$ can only increase it, since its coefficient $(1+s-u)(1-q)+2(s-q-u)$ is nonnegative even at $q=s$. Call the result $\widehat X$. For $m\ge18$ use $T_1=1$ and replace $T_2$ by $4$ in $\widehat X$. Since $n_0=m-1\ge17$ gives $T_2\le4$ and $r(s-3u)\ge0$, we have $\widehat X\ge X(q)$. By \eqref{eq:BM} and \eqref{eq:Qroot},
\begin{equation}\label{num:phi}
    \Phi\ge\widehat\Phi =4c\lambda(Y_0q-cD)+sv\big[2W_0(1-q)-2ah-v\widehat X\big].
\end{equation}
The lower bound is affine in $q$. It therefore suffices to use $q=0,s$, since $[u,s-u]\subseteq[0,s]$.

We use the same elementary observation in the two ranges of $m$. A cubic $F$ on $[0,1]$ is determined by its endpoint values and slopes. Put
\[
    A=F(0),\quad C=F(1),\quad B_0=A+\tfrac12 F'(0),\quad B_1=C-\tfrac12 F'(1).
\]
Then
\begin{equation}\label{num:bern}
    F(y)=A(1-y)^2+2y(1-y)\big[(1-y)B_0+yB_1\big]+Cy^2.
\end{equation}
In particular $F>0$ if $A,C>0$ and $B_0,B_1>-\sqrt{AC}$.

\medskip
\noindent\emph{Deficiency from twelve to seventeen.} Since $\Delta\ge36$, write $s=1-(1-y)m/36$, $0\le y\le1$. Here $s>4/9$, so $sv=2a$ and $\lambda=5/6$. We apply \eqref{num:bern} to
\[
    F(y)=s\big[M+(m-11)(\widehat\Phi-1)\big].
\]
Indeed $M,D$ are quadratic or less in $s$, and $\widehat X$ has degree at most three. Thus $F$ is at most cubic. For $m=12,\ldots,17$, substituting $q=0,s$ gives $A,C,B_0,B_1>1/20$. To check these substitutions one can use $\nu_k=3$ at $m=12$ and $2$ otherwise, and the successive pairs $(T_1,T_2)$ for $n_0=m-1$ are $(2,8),(2,8),(2,7),(1,5),(1,5),(1,4)$. This proves \eqref{eq:hightarget} in this range.

\medskip
\noindent\emph{Deficiency at least eighteen.} Here $0<t\le1/18$. The bounds on walks contain several denominators. We keep the constant and linear terms in $t$ and bound the rest using just the denominator $1-7t$. This will let us apply \eqref{num:bern} in $18t$.

Write $w=1-s$, $u=wt$, $z=t^2/(1-7t)$, and let $[D],[U]$ denote the linear approximations at $t=0$ of $D$ and $U=\widehat X-N_2$. Here $N_2$ is given by \eqref{eq:failN} with $T_1=1$, $T_2=4$. Using $e_k=16$, $D_k=1$, $\theta_k=9/k$ and \eqref{eq:fcost}, we get
\begin{align*}
 {[D]}&=s+\lambda q(\beta+2/3)+st(8s+9q)+u[14s-2+(20-22\lambda)q],\\
 {[U]}&=[\widehat\alpha(1+s-u)+s\beta-(11+20s)u](1-q)
     +(2\widehat\alpha+1/4)h-20(s-q)u+su .
\end{align*}
We first show that
\begin{align*}
 M&\ge M(0)-9t/4,\\
 D&\le [D]+\big[(8s+9q)(7s-2w)-24sw-14w^2\big]z,\\
 U&\le [U]+\big[(40-22q)w^2+16sw(1-q)\big]z .
\end{align*}
The first bound follows directly from \eqref{eq:shortcost}, since $9c^2(13/4)<9/4$. For the other two, expand $D,U$ after multiplying by $1-7t$. The exact factors of $z$ have $(-28+244t)w^2$ in place of $-14w^2$ in the second line and $(1-7t)(40-22q)w^2$ in place of $(40-22q)w^2$ in the third.

To bound $N_2$, write $N_2=rGL$, with
\[
    G=\frac1{1-\sigma},\qquad L=\omega'f+\omega(1-2u)+(1-q)[HF_1+(s-3u)F_2].
\]
Put $b=8-7w+(14w+30s)(1-q)$ and $d=26s+4w+36s(1-q)$. We have
\[
    G\le\frac87+\frac{t}{1-4t},\qquad L\le 2+bt+\frac{dt^2}{1-4t}.
\]
The first inequality reduces to $(1-11t)^2\ge0$. For the second, subtract the constant and linear terms and multiply by $(1-4t)/t^2$. The first two terms of $L$ give at most $26-28w+6w^2\le26s+4w$, since $\omega=(1+t)/[(1-t)(1-2t)]$ and $\omega'=1/(1-4t)$. The bracket gives at most $36s$ since the coefficient of $w$ is $18(1-4t)/(1-2t)+10-72(1-4t)/(1-t)<0$.

Put $K=2+8b/7$ and $R=48+72s(1-q)$. Multiplication gives
\[
    GL\le16/7+Kt+Rz ,
\]
since $8+b+8d/7\le R$ and $G(1-7t)/(1-4t)\le 8/7$. Using $0\le r=s-2wt\le s$ and $1-7t\ge1/2$, we obtain
\[
    N_2\le 16r/7+sKt+(sR-wK)z .
\]

In \eqref{num:phi} replace $D$ and $\widehat X=U+N_2$ by these upper bounds and denote the resulting lower bound by $\Phi_0$. Let $\widetilde M=M(0)-9t/4$. For $s\ge1/3$ divide \eqref{eq:hightarget} by $m$. It remains to show that
\[
 F=(1-7t)\begin{cases}
 (2/3-11u)(\Phi_0-1)+(1-3s)(2/3-s)+u\widetilde M,&s\le1/3,\\
 (1-11t)(\Phi_0-1)+t\widetilde M,&1/3<s\le4/9,\\
 s[(1-11t)(\Phi_0-1)+t\widetilde M],&4/9<s\le1
 \end{cases}
\]
is positive. The factor $s$ in the last line clears the denominator in $v$. Each expression has degree at most three in $y=18t$.

\medskip
\noindent\emph{The endpoint comparisons.} We show that it suffices to check $s=1/3,4/9,1$. For each choice $q=0,s$, let $f_i$ be the coefficient of $t^i$ in the displayed formula for $F$. To apply \eqref{num:bern} with $y=18t$ we need only
\[
    A=f_0,\qquad B_0=A+f_1/36,\qquad B_1=B_0-f_3/(2\cdot18^3), \qquad C=F\big|_{t=1/18}.
\]
In particular the quadratic term cancels from both slope expressions. On each interval use its own formula at both ends.

For $0<s\le1/3$ put $\xi=1-3s$. Since $A$ vanishes at $s=0$, each of $A/s,B_0,B_1,C$ is a polynomial $H$ in $\xi$ of degree at most five. We claim that each is increasing. For example, at $q=0$ the first is linear, given by
\[
    \frac As=\frac23\left[-4c^2\lambda+ v\left(2W_0-2as-v\left(\frac23+ \left(\frac83+\frac14+\frac{16}7\right)s\right)\right)\right]-3+3s.
\]
For both $q=0,s$, substitution in the four formulas gives
\[
    H(0)>\frac1{1000},\qquad H'(0),\ H'(0)+H''(0)>\frac1{25},\qquad H'''(0),\ H'''(1)\ge0,\quad H^{(5)}\le0 .
\]
Thus $H'''$ is concave and nonnegative. Consequently $H'$ lies above its tangent at zero, which is positive on $[0,1]$. This proves the claim and gives $F>0$ by \eqref{num:bern}.

On $[1/3,4/9]$ and $[4/9,1]$ we show that $F$ is concave in $s$ for fixed $y$. Take $H=A,B_0,B_1,C$ in turn, now as functions of $s$. At the endpoints of the respective intervals we get
\[
    H''<-3\quad\text{and}\quad H''<-1/100.
\]
These inequalities hold throughout. Indeed, $H$ is at most cubic except on the first of these intervals with $q=s$. In that case $H$ has degree at most four and $H'''>2$ at both ends, so $H''$ is increasing. This proves concavity by \eqref{num:bern}, since the four multipliers there are nonnegative.

At $s=1/3,4/9$ the adjacent formulas give $A,B_0,B_1,C>1/1000$. At $s=1$, $w=0$, so the bounds on $D$ and $\widehat X$ reduce to
\[
    1+\tfrac23q+(8+9q)\frac{t}{1-7t},\qquad \tfrac{19}{12}(1-q)+\tfrac{16}7+Kt+Rz ,
\]
respectively. For $q=0$ these give $A>4/25$, $C>3/200$ and $B_0,B_1>-9/200$. For $q=1$ they give $A>1/10$, $C>3/200$ and $B_0,B_1>-1/50$. In both cases $B_0,B_1>-\sqrt{AC}$. This proves \eqref{eq:lowtarget} and \eqref{eq:hightarget}.

\section{Choice of the weights for Theorem~\ref{thm:asym}}\label{num:all}

We prove Lemma~\ref{as:parameterbound}. Recall that $W=2-\psi$, $D_c=\max\{\lambda,d_0-bp\}-\lambda I_+$ and $v_f=2\rho$. Take
\[
    a=\frac2{15},\quad b=\frac1{20},\quad \lambda=\frac6{25}, \quad d_0=\lambda+\frac34,\quad \rho=\frac{11}{40}, \quad \alpha_f=\frac16,\quad c_0=\frac38.
\]
The only exceptional value of $\psi$ below the cutoff is at $m=2$. Put
\[
 \psi(m)=\begin{cases}
 3a&m=2,\\
 \min\{am,5/4\}&0\le m\le12,\ m\ne2,\\
 5/3&m\ge13.
 \end{cases}
 \qquad
 C=\frac{39}{8}+W(13)^2+D_c(13)^2
   =\frac{39}{8}+\frac19+\frac1{100}<5 .
\]
Since $4a\le v_f$, we have \eqref{as:psi}, even at $m=2$. Write $B_{\mathrm a}(m)=m+W(m)^2+D_c(m)^2-C$. Our aim is $S_x\ge B_{\mathrm a}(m)$. At $m=0,1,2$ we have $B_{\mathrm a}(m)<0$ by substitution. At $m\ge13$ we have $B_{\mathrm a}(m)\le m-39/8$ since $W,D_c$ are nonincreasing there.

For later use we specify the bound $g$ on $b_x/L_0$ in Section~\ref{as:add}. For all the choices below $\mu\ge2/5$ and $j\le v_f$. With $K=\mu^2+j^2q/4$ take
\begin{equation}\label{as:gbound}
    g=\max\left\{K,\ \frac{12K+2\lambda\mu+5j/3}{13},\ 2\lambda\mu+(\rho q+a)j\right\}.
\end{equation}
Indeed for $p\le12$, $R+I_+\le p$ and $\psi\le ap$ except at $p=2$, where $R=0$ and $2\lambda\mu+3aj\le2(2\lambda\mu+aj)$. Thus the last term bounds the ratio for $1\le p\le12$. For $p\ge13$ use $\ell=L_0-1$ and $L_0\ge13$ in \eqref{as:bx}.

\subsection{Vertices in the fixed range}\label{num:fixed}

\noindent\emph{Deficiency from three to twelve.} To bound $F=2\rho\psi+\rho^2R$ in Section~\ref{as:add}, take
\begin{equation}\label{as:FH}
    \sigma=2\rho a+\tfrac{11}{12}\rho^2,\qquad H=2\rho\cdot\tfrac54+11\rho^2 .
\end{equation}
Then $F\le\min\{\sigma b_0,H\}$ since $R\le(11/12)b_0$, $6\rho a\le2\sigma$ and $10\rho/3\le\min\{12\sigma,H\}$. Completing the square in $G(q)$ gives
\[
    G(q)\ge 4\rho-\sigma-2\lambda b- \frac{\big[H+\tfrac{11}{12}\lambda^2-2\lambda(d_0-\lambda)\big]^2}{4H} >\frac{69}{100}> \max\left\{\frac{B_{\mathrm a}(3)}2,\frac{B_{\mathrm a}(12)}{11}\right\}.
\]
On $[3,12]$ the functions $W,D_c$ are nonnegative and convex. Thus $B_{\mathrm a}(m)\le(m-1)G(q)=S_x$ throughout this interval.

\medskip
\noindent\emph{Deficiency at least thirteen.} Here $M=m-2\ge11$ and $v=j=v_f$. The bound $X_f(q)$ in Proposition~\ref{as:walkbound} is affine in the three ratios
\[
    \xi=1/R_0,\qquad \eta=B/R_0,\qquad \zeta=(1-\omega)/R_0 .
\]
Put $t=1/(M-1)$. Choose $\xi,\eta,\zeta,\mu$ by linear interpolation in $t$ between the two endpoints specified by
\begin{equation}\label{num:fixedrows}
\begin{array}{c|cccc}
 t&R_0&B&\omega&\mu\\ \hline
 0&5/6&1&1&1/2\\
 1/10&8/17&10/21&11/20&2/5
\end{array}
\end{equation}
We recover $R_0=1/\xi$, $B=\eta/\xi$ and $\omega=1-\zeta/\xi$. In particular $2/(M-2)\le B\le1$ and $0\le\omega\le1$.

Also $2B\le3\omega$, since $2\eta\le3(\xi-\zeta)$ holds at both endpoints. We verify \eqref{as:pairtests}. Write $S=\xi+\eta$, $u=f/(M-1)$ and put
\[
    P=\eta-\zeta+St,\qquad Q=\xi-\zeta-(\xi-\eta)t .
\]
After multiplication by $\xi(1+t)$ the first two right sides are quadratics in $u$, with leading coefficient $S$ and linear coefficients $-P,-Q$, respectively. Completing the square, it suffices to show
\[
    \frac{P^2}{4S}\le(\eta-1)(1+t),\qquad \frac{Q^2}{4S}\le \xi(1-2t)(1-3t)-(1+t).
\]
Both right sides are concave in $t$, as is seen by differentiation. Since $S$ is increasing, $P$ is positive and convex. The function $Q$ is positive and concave, since $\xi-\eta$ is increasing. Replace $Q$ on the left by its tangent at $t=1/10$. Now both left sides are convex, by the convexity of $x^2/y$ for $y>0$ and its monotonicity in $x\ge0$. Substitution of the two endpoints in \eqref{num:fixedrows} proves both inequalities.

For the third test the minimum occurs at $f=M-6$. The scaled right side there is $(1-5t)[\zeta+S(1-6t)]$. The bracket is concave and at least $11/5$ at both endpoints. Hence the product is at least $1+t$. This proves all three tests.

At these roots \eqref{as:growA} uses $s=1$, so
\begin{equation}\label{as:fixedA}
    A_x(q)=U_m(1-q)-V_m+2jq^2+2d_0\mu q-\max\{2K/3,qg+2b\mu\},
\end{equation}
where $U_m=4j-j^2[\alpha_f(3-\alpha_f)+\xi+\zeta]$ and $V_m=j^2\eta$ are affine in $t$. For fixed $q$ both $K$ and $g$ are convex in $\mu$, so $A_x(q)$ is concave in $t$. The required lower bound
\[
    \frac{m-39/8}{m-1}=1-\frac{31t}{8(1+2t)}
\]
is convex. Thus it suffices to check the two endpoints once more. Put $h=j^2/4$. Using $K=\mu^2+hq$ and $g(q)\le g(0)+\rho jq$, and completing the square in $q$, gives
\[
    A_x(q)\ge U_m-V_m-\max\left\{ \frac{2\mu^2}3+\frac{(2d_0\mu-U_m-2h/3)^2}{8j},\ 2b\mu+\frac{(2d_0\mu-U_m-g(0))^2}{4j(2-\rho)} \right\}.
\]
Substituting the two rows of \eqref{num:fixedrows} gives $U_m>2j$ and a lower bound greater than $1-31t/[8(1+2t)]$ in each case. Hence \eqref{as:sign} holds and $S_x=(m-1)A_x(q)\ge m-39/8$.

\subsection{Roots in the unbounded range}\label{num:tail}

Recall that \eqref{as:growA} includes the factor $s$ on $\Phi_x$. By Proposition~\ref{as:walkbound} with $\beta_0=2a/v$,
\[
    \Phi_x(q)=4v(1-q)-v^2 X(s,q)-b_v(s-q),\qquad b_v=\max\{2av,v^2/4\}.
\]
In particular \eqref{as:sign} requires $4v-v^2s(u_s+1+c(s))-b_v\ge2j$.

\medskip
\noindent\emph{Degree at least a third of the maximum.} Suppose $m>m_0$ and $s\ge1/3$. Set $\mu=4/5$ and $v=\nu/s$. Choose $\nu$ and $j$ from the following table. The last column will be used when we complete the square. At $s=5/8$ either choice is possible.
\begin{equation}\label{num:intervals}
\begin{array}{c|ccc}
 [l,h]&\nu&j/v_f&\delta_0\\ \hline
 {}[1/3,5/8]&3/5&2s/3&1/10\\
 {}[5/8,1]&2/3&(3s-1)/2&0
\end{array}
\end{equation}
In particular $v_f\le v\le9/5<2$ and $0<j\le v_f$. The two expressions for $j/v_f$ are the tangents to $1/[6(1-s)]$ at $1/2$ and $2/3$, respectively. Thus $(1-s)j/v_f\le1/6$. For the other term in \eqref{as:cap}, put $r=\nu/v_f$. Then
\[
    (1-s)\left[1-\left(\frac rs-1\right)^2\right] =\frac{(2-r)^2}4-\left(\frac rs-\frac{2+r}2\right)^2.
\]
In the first row the maximum is at $5/8$, where the left side is $\tfrac38[1-(41/55)^2]<1/6$. In the second row $(2-r)^2/4<1/6$. This verifies \eqref{as:cap}.

Use $c(s)=4s/(11+3s)\le1/24+s/4$, since $18s^2-27s+11>0$. Put
\[
    C_1=4\nu-\nu^2(2-s+1/24+s/4),\qquad R_1=\max\{2a\nu s,\nu^2/4\}=s^2b_v .
\]
Here $C_1$ is affine in $s$ on each interval. We first check \eqref{as:sign}. Since $s\ge1/3$ and $2a\le\nu$,
\[
    sb_v=\max\{2a\nu,\nu^2/(4s)\}\le\nu^2 .
\]
Now $c(s)\le s$ and $u_s=1-s$. Thus
\[
    s\big[4v-v^2s(u_s+1+c(s))-b_v\big] \ge 4\nu-3\nu^2\ge\tfrac54>2v_f\ge2sj,
\]
where the second inequality holds for $1/2\le\nu\le5/6$. In the estimate for $s\Phi_x(q)$ the term from $b_v$ is $-s(s-q)b_v=-R_1+sb_vq$. Since $sb_v\ge2a\nu$, we obtain
\[
    s\Phi_x(q)\ge C_1(1-q)-\nu^2-R_1+2a\nu q .
\]

Write $k=\mu^2$ and $w=j^2/4$. Then $K=k+wq$ and $g\le K+j/10$ by \eqref{as:gbound}, since
\[
    \max\{5/3-13/10,\,\rho+a\}v_f\le k-2\lambda\mu .
\]
In \eqref{as:growA} the two possible costs involving $K$ or $g$ are therefore bounded by
\begin{align*}
 K[(1-s)q+2s/3]&\le k[(1-s)q+2s/3]+wq,\\
 K(1-s)q+s(qg+2b\mu)&\le kq+wq^2+sjq/10+2sb\mu .
\end{align*}
Here we used $(1-s)q+2s/3\le1$ in the first line. Put
\[
    D=C_1-\nu^2-R_1-1,\qquad P=2a\nu+2d_0\mu-C_1-k,\qquad \delta_1=2/9 .
\]
Since $q\le s$, we may subtract $\delta_e(s-q)$ from the corresponding lower bound for $A_x(q)-1$, with $e=0,1$ in the first and second cases, respectively. This gives
\[
    A_x(q)-1\ge\min_{e=0,1}\{A_e+B_eq+H_eq^2\},
\]
where the coefficients are given by
\[
\begin{array}{c|ccc}
 e&A_e&B_e&H_e\\ \hline
 0&D-s(2k/3+\delta_0)&P+ks-w+\delta_0&2j\\
 1&D-s(2b\mu+\delta_1)&P-sj/10+\delta_1&2j-w
\end{array}
\]
For fixed $q\ge0$ both quadratics are concave in $s$ on each interval, since $R_1,w$ and $sj$ are convex. It suffices to prove positivity at both endpoints for all $q\ge0$. Substituting $s=l,h$ in each row of \eqref{num:intervals} gives $H_e>0$ and $4A_eH_e>B_e^2$ for $e=0,1$. Hence $A_x(q)>1$ and $S_x=(m-1)A_x(q)>m-39/8$.

\medskip
\noindent\emph{Degree less than a third of the maximum.} Take $v=2$, $j=1/8$ and $\mu=2/3$ throughout this range. Since $u_s=2/3$, we have $u_sj<v_f\alpha_f$ and $v>2v_f$. This gives \eqref{as:cap}. Also $b_v=1$ and $c(s)\le1/8$, so \eqref{as:sign} holds. By \eqref{as:bx} and \eqref{as:gbound},
\[
    \tfrac49\le K\le\tfrac9{20},\qquad g\le\tfrac12,\qquad qg+2b\mu<2K/3\le\tfrac3{10}.
\]

We compare the gain at the root with the loss at its marks. With $c_0=3/8$ we have
\[
    D_*(s):=1-Z_0(s)=-\tfrac12+\tfrac32 J_0(s)+\tfrac9{64}L_*(s) \le \max\{3s,5s-1/3\}.
\]
Indeed $J_0(s)=8s/3+11s^2/6$ is convex and $L_*$ is linear on each side of $1/6$. It suffices to substitute $0,1/6,1/3$.

Here $\ell(x)=2\Delta/3-1$ and $A_x(q)\le 4vs+2jq^2+2d_0\mu q<4$ since $q\le s\le1/3$. Thus
\[
    S_x=m-A_x(q)+\Delta\big[\tfrac23(A_x(q)-3s)-(1-3s)D_*(s)\big].
\]
It suffices to prove
\begin{equation}\label{as:burden}
    \tfrac23(A_x(q)-3s)\ge(1-3s)D_*(s).
\end{equation}
Put $z=q/s$. Using $2d_0\mu-2K/3\ge1$ and $5/3+c(s)\le43/24$ in \eqref{as:growA}, we have
\[
    A_x(q)/s-3\ge\tfrac{47}{10}-\tfrac{73}6s +(1-7s+7s^2)z+\tfrac14sz^2 .
\]
Replace $z^2$ by $2z-1$. At $z=0$ the resulting bound is $47/10-149s/12$, which is at least $\tfrac92(1-3s)$ throughout and at least $5-29s/2$ for $s\ge1/6$. At $z=1$ it exceeds $5-29s/2$ by $7s^2-53s/12+7/10>0$, a quadratic with negative discriminant. By linearity,
\begin{equation}\label{num:Alow}
 A_x(q)/s-3\ge
 \begin{cases}
  \tfrac92(1-3s)&0<s<1/6,\\
  5-\tfrac{29}2s&1/6\le s\le1/3 .
 \end{cases}
\end{equation}
Both bounds are positive. Multiplication by $2s/3$ gives $3s(1-3s)$ in the first case. In the second case
\[
    \frac{2s}3\left(5-\frac{29}2s\right) -(1-3s)(5s-1/3)=\frac{(1-4s)^2}3\ge0.
\]
This proves \eqref{as:burden} and completes the proof of Lemma~\ref{as:parameterbound}.

\section*{Formal verification}
Both main theorems and all lemmas and claims in this paper have been formally verified in Lean~4. The formalization and verification report are available at \url{https://github.com/emosu/Average-Degree-Lean/releases/tag/v1.0.0}.

\pdfbookmark[1]{References}{ref.list}

\end{document}